\documentclass[a4paper,11pt]{article}
\usepackage{amsmath,amssymb,amsthm,booktabs}
\usepackage[a4paper,top=20mm,bottom=20mm,left=19mm,right=19mm]{geometry}
\usepackage[unicode,hidelinks,bookmarksdepth=2]{hyperref}
\newcommand{\R}{\mathbb R}
\newcommand{\E}{\mathbb E}
\newcommand{\law}{\mathcal L}
\newcommand{\one}{\mathbf 1}
\newtheorem{theorem}{Theorem}[section]
\newtheorem{thm}[theorem]{Theorem}
\newtheorem{lem}[theorem]{Lemma}
\newtheorem{lemma}[theorem]{Lemma}
\newtheorem{prop}[theorem]{Proposition}
\newtheorem{cor}[theorem]{Corollary}
\theoremstyle{definition}
\newtheorem{setting}[theorem]{Setting}
\newtheorem{assumption}[theorem]{Assumption}
\newtheorem{internalfact}[theorem]{Lemma}
\newtheorem{externalresult}[theorem]{Literature Result}
\newtheorem{factsetting}[theorem]{Setting}
\newtheorem{factassumption}[theorem]{Assumption}
\newtheorem{example}[theorem]{Example}
\numberwithin{equation}{section}
\begin{document}
\title{Stochastic Differential Equations for Conditioned Diffusions and Diffusion Bridges: Weak Solutions in Time-Varying Domains}
\author{Kensuke Ishitani\\{\small Department of Mathematical Sciences, Tokyo Metropolitan University}}
\date{}
\maketitle

\begin{abstract}
We study diffusion processes and diffusion bridges conditioned to remain in a time-varying domain. We investigate which law among the weak solutions of the associated stochastic differential equation is selected by approaching a prescribed boundary endpoint from the interior. The coefficients are bounded, Borel measurable in time and uniformly Lipschitz in space, and the covariance matrix is uniformly elliptic. Under a common local graph condition at each prescribed boundary endpoint, with Lipschitz regularity in space and $1/2$-H\"older regularity in time, we construct weak solutions on the entire closed time interval by approaching the endpoints independently. We establish uniqueness in law for admissible weak solutions when the initial endpoint permits unrestricted interior space-time approaches.

At the initial endpoint, it is also possible to impose a Lipschitz graph condition only on the initial cross-section. If the local variation of the signed distance function over a time interval of length $h$ is $o(\sqrt h)$, interior approximations at the fixed initial time select a particular weak solution law. We identify the mass of this law within any admissible weak solution law through the growth of the time integral of the squared conditioning drift. At the critical scale $O(\sqrt h)$, we establish sufficient conditions for construction and selection and present examples exhibiting nonuniqueness and nonexistence. We also exhibit mutually singular weak solution laws for which the expected time integral of the $q$th power of the conditioning drift is finite for every $1\le q<2$.
\end{abstract}

\section{Introduction}

Let $T\in(0,\infty)$, and let $G(t)\subsetneq\mathbb R^d$ be a nonempty connected open set for each $t\in[0,T]$. We study diffusions and diffusion bridges conditioned to remain in $G(t)$, allowing prescribed endpoints on the boundary. A boundary endpoint poses two distinct questions: do conditional laws obtained from interior approximations converge on the space of continuous paths, and is the resulting law the unique weak solution law of the associated stochastic differential equation? The second conclusion does not follow from the first. We address both questions without assuming a family of maps that moves either the entire domain or its boundary. The time-independent case $G(t)=D$ is included.

\paragraph{The conditioned equation.}
We assume that both the space-time interior and the space-time exterior of the closure are relatively open, as specified in Setting~\ref{bm65:side}. Let $W$ be an $m$-dimensional Brownian motion, and let
\[
 b(t,x)\in\mathbb R^d,\qquad
 \sigma(t,x)\in\mathbb R^{d\times m},\qquad
 A(t,x)=\sigma(t,x)\sigma(t,x)^\top.
\]
The coefficients $b$ and $\sigma$ are bounded, Borel measurable in time and uniformly Lipschitz in space, and $\lambda I_d\le A\le\Lambda I_d$ for constants $0<\lambda\le\Lambda<\infty$. Let $P_{s,x}$ denote the law of the free diffusion starting at $(s,x)$. Its killed transition density $k_G$ is characterized by
\[
 \int_B k_G(s,x;t,y)\,dy
 =P_{s,x}\{X_t\in B,\ X_v\in G(v)\text{ for all }v\in[s,t]\}
\]
for Borel sets $B\subset\mathbb R^d$. For a free terminal endpoint, set
\[
 H_G(s,x)=\int_{G(T)} k_G(s,x;T,y)\,dy.
\]
For a fixed interior terminal endpoint $e$, the future function can be taken to be $k_G(s,x;T,e)$; at a boundary endpoint we instead use a normalized limit described below. For $a\in\overline{G(0)}$, with the terminal endpoint either free or fixed at $e\in\overline{G(T)}$, the equation of interest is
\[
 dX_t=\{b(t,X_t)+c_G(t,X_t)\}\,dt+\sigma(t,X_t)\,dW_t,
 \qquad c_G(t,x)=A(t,x)\nabla_x\log H_G(t,x).
\]
Here $c_G$ is the conditioning drift.

\paragraph{Joining the two endpoints.}
Write $i=-$ for the forward direction from the initial endpoint and $i=+$ for the reverse direction from a fixed terminal endpoint. Fix a reference time $r_i\in(0,T)$ measured from the corresponding endpoint and write $w_{G,i}(s,x)$ for the probability of survival until $r_i$ when the process starts at $(s,x)$ in that direction (Setting~\ref{bm81:data}). The reverse transition density is specified in Section~\ref{bm87:base}. For a fixed terminal endpoint, with $s<u<v<t$, consider
\[
 \frac{k_G(s,x;u,z)}{w_{G,-}(s,x)}\,dz,
 \qquad
 \frac{k_G(v,z;t,y)}{w_{G,+}(T-t,y)}\,dz.
\]
We take the limits as $(s,x)\to(0,a)$ and $(t,y)\to(T,e)$ separately and join the limiting measures using the killed path kernel on $[u,v]$. Normalizing the resulting measure removes the constants associated with $r_-$ and $r_+$. The density of the second limiting measure is $H_G(v,\cdot)$. In particular, if $R_{G,a}$ denotes the first limiting density, the marginal density at an intermediate time $u$ is
\[
 \frac{R_{G,a}(u,z)H_G(u,z)}
 {\int_{G(u)}R_{G,a}(u,y)H_G(u,y)\,dy},\qquad z\in G(u).
\]
The positivity and finiteness of the denominator are part of Theorem~\ref{bm81:main}. We also obtain local uniform convergence of the conditioning drift as the terminal endpoint is approached (Corollary~\ref{bm93:column}).

\paragraph{Three main results.}
Set $d(x,F)=\inf_{y\in F}|x-y|$ and let
\[
 \delta_G(t,x)=d(x,G(t)^c)-d(x,G(t))
\]
be the signed distance, positive in the interior. The following conditions are expressed directly in terms of the sets $G(t)$.

\emph{(i) Construction and uniqueness in law under a common graph condition.}
Near each prescribed boundary endpoint, assume that in one local coordinate system the domain is given by $x_d>g(t,x')$, where
\[
 |g(t,z)-g(s,z')|\le L|z-z'|+K\sqrt{|t-s|}.
\]
No graph condition is imposed at an interior endpoint. Interior space-time approaches to the prescribed endpoints yield a common law $Q_G$; no comparison of the rates at the two endpoints is required. Convergence holds in total variation on every $[h,T-h]$, $0<h<T/2$, and in $\mathsf W_p$ on $[0,T]$ for every finite $p\ge1$ (Theorem~\ref{bm81:main} and Corollary~\ref{bm95:joint}). An admissible weak solution reaches the prescribed endpoints, stays in the domain at all interior times simultaneously and has an absolutely time-integrable drift (Setting~\ref{bm82:data}). When the initial endpoint permits all interior space-time approaches, the joint law of $(X,W)$ is unique among admissible weak solutions, even if the terminal endpoint requires a restricted approach (Theorem~\ref{bm82:unique} and Corollary~\ref{bm92:mixed}).

\emph{(ii) Construction from a single cross-section and selection and decomposition of laws.}
Suppose $a\in\partial G(0)$ and that near $a$ only the initial cross-section has a Lipschitz graph representation, with $x_d>g(0,x')$ and $|g(0,z)-g(0,z')|\le L|z-z'|$. Write $B_-=B(a,R_-)$ for a sufficiently small ball and set
\[
 M_{G,-}(h)=\sup_{0\le t\le h,\ x\in B_-}|\delta_G(t,x)-\delta_G(0,x)|.
\]
If $M_{G,-}(h)=o(\sqrt h)$, interior approximations at time zero select $Q_G$ (Theorem~\ref{bm83:exist}). Approaches from positive times are also allowed subject to the restriction
$\delta_G(0,x)>K_-M_{G,-}(2s)$ for a suitable constant $K_-$ and interior points $(s,x)$.
A power bound for the total variation error of the normalized entrance measures is given in Corollary~\ref{bm99:rate}. At the other endpoint the conditions may be chosen independently, as in Corollary~\ref{bm92:mixed}.

For $0<b_0<T$, define the path event
\[
 F_G=\left\{\liminf_{s\downarrow0}
 \frac{\int_s^{b_0}|c_G(v,X_v)|^2\,dv}{\log(b_0/s)}<\infty\right\}.
\]
For the coordinate law $P$ of any admissible weak solution, Corollaries~\ref{bm88:split} and \ref{bm92:rate} yield
\[
 P(\,\cdot\,\cap F_G)=P(F_G)Q_G,\qquad
 d_{\rm TV}(P,Q_G)=1-P(F_G).
\]
Thus $Q_G(F_G)=1$, the remaining measure is concentrated on $F_G^c$, and $P(F_G)$ is the largest coefficient with which $Q_G$ can occur as a component of $P$. This coefficient may also be determined by inspecting $H_G$ along the path at the dyadic times $h_j=2^{-j}b_0$. A positive residual measure, when normalized, is again an admissible weak solution law (Corollary~\ref{bm98:residual}). An expectation criterion is obtained by setting
\[
 J_{G,P}(q;b_0)=\mathbb E_P\int_0^{b_0}|c_G(v,X_v)|^q\,dv.
\]
Then
\[
 P=Q_G\quad\Longleftrightarrow\quad
 \liminf_{q\uparrow2}(2-q)J_{G,P}(q;b_0)<\infty.
\]
Under the additional local square-integrability condition on the boundary speed, the factor $2-q$ may be replaced by $(2-q)^2$. Over this class the criterion fails in general for powers greater than two (Theorem~\ref{bm84:select} and Corollary~\ref{bm84:limit}).

\emph{(iii) The square-root scale: construction, selection and limitations.}
If $M_{G,-}(h)\le\kappa\sqrt h$, a common entrance law under the restricted approaches of (ii), including interior approaches at time zero, can still be constructed for sufficiently small $\kappa$. For a smaller range of constants, comparison of the above lower limit with a predetermined finite bound selects $Q_G$ (Theorems~\ref{bm85:small} and \ref{bm86:select}); the corresponding decomposition also holds (Corollary~\ref{bm98:critical}). If the coefficient in the logarithmic bound is allowed to depend on the candidate law, two distinct laws may satisfy such a bound (Proposition~\ref{bm86:second}). Without a smallness restriction on $\kappa$, examples driven by Brownian motion show that two interior approximation sequences at the same initial time can have mutually singular limits, and that an admissible weak solution need not exist (Theorems~\ref{bm85:split} and \ref{bm86:none}). In contrast, (i) permits any finite $K$. The distinction lies in whether a common graph representation is required on a neighborhood in space and time.

\paragraph{Relation to three earlier studies.}
For $d=1$ and $G(t)=(g^-(t),g^+(t))$, where $g^\pm\in C^2([0,T])$ and $g^-<g^+$, Ishitani, Hatakenaka and Suzuki~\cite{BHM} constructed Brownian house-moving, a conditioned Brownian bridge joining the lower boundary to the upper boundary, through weak limits of conditioned Brownian laws. Ishitani and Nishino~\cite{DHM} subsequently constructed diffusion meanders, conditioned diffusion bridges and diffusion house-moving in this setting, and represented their transition densities as Doob $h$-transforms of a killed diffusion (Literature Result~\ref{bm97:moving}).

The house-moving constructions in these papers keep the endpoints $a=g^-(0)$ and $e=g^+(T)$ fixed while approximating the domain from outside. For example, for a Brownian bridge $B^{a\to e}$ the approximating laws have the form
\[
 \mathcal L\bigl(B^{a\to e}\mid
 g^-(t)-\varepsilon\le B^{a\to e}_t\le g^+(t)+\varepsilon
 \text{ for all }t\in[0,T]\bigr)
 \qquad(\varepsilon\downarrow0).
\]
Here we instead keep $G$ unchanged and approach the two endpoints from its space-time interior. Result (i) addresses this construction in arbitrary finite dimension for time-varying domains and identifies the limiting law as a weak solution on the entire closed time interval. The two approximation procedures are distinct: their equality in law for general domains is neither assumed nor asserted here.

Riabov~\cite{Ria88} studied conditioned Brownian motion in a fixed open convex set $D\subset\mathbb R^d$. For a boundary starting point $a$ near which the boundary is $C^2$, define
\[
 h_D(t,x)=P_{t,x}\{X_v\in D\text{ for all }v\in[t,T]\}
\]
using free Brownian motion. Riabov proved existence and uniqueness of a strong solution to
\[
 dX_t=dW_t+\nabla_x\log h_D(t,X_t)\,dt,\qquad X_0=a,
\]
and identified its law with the limiting conditioned Brownian law (Literature Result~\ref{bm88:lit}). Result (i) treats the corresponding weak-solution question for uniformly elliptic general diffusions in time-varying domains, without global convexity, and includes both free and prescribed terminal endpoints. It does not claim strong existence or pathwise uniqueness in this broader setting.

Results (ii) and (iii) go beyond the construction and uniqueness questions under a common local graph condition. They identify the component selected by interior approximation even when the same equation admits other weak solutions, by means of the growth of the integrated squared conditioning drift, and determine sufficient conditions and limitations at the square-root scale. In particular, their conclusions concern the distinction between uniqueness of the limit under a prescribed approximation procedure and uniqueness among all admissible weak solution laws.

\paragraph{Other related work.}
Garbit established weak convergence for Brownian motion conditioned to remain in smooth convex cones when the starting point approaches the vertex (Literature Result~\ref{bm97:free}). Weak continuity with respect to both endpoints occurs in the theory of Markov bridges of Chaumont and Uribe Bravo. Uribe Bravo also established weak continuity including zero endpoints for L\'evy processes conditioned to stay positive (Literature Result~\ref{bm97:bridges}). On the positive half-line, the $y/x$ factors in the transform of the killed Brownian transition kernel cancel in the bridge construction; this overlaps with our construction (Example~\ref{bm97:half}). The bridge equation with a transition density as future function is studied by \c{C}etin and Danilova (Literature Result~\ref{bm88:lit}). A boundary terminal endpoint requires a different formulation here: we use a limit normalized by reverse survival probabilities rather than evaluating the killed density directly at that endpoint.

The parabolic boundary Harnack inequality of De Silva and Savin concerns ratios of positive solutions near a common graph (Literature Result~\ref{bm88:lit}). Under our single-cross-section condition, the later boundaries need not be graphs at all. The relevant path property is then repeated visits to the interior of the initial cross-section arbitrarily close to the initial time, and its relation to the conditioning drift along the path.

The phenomenon of multiple kernels at a single point of a thin boundary has precedents. Petrosyan and Shi constructed two independent heat-equation kernels away from the edge of a thin complement and described normalized kernels by convex combinations of them (Literature Result~\ref{bm102:prior}). Our example in Theorem~\ref{bm85:split} starts from a half-plane and introduces an interior wall with openings at positive times. Two sequences of points in the same initial cross-section converge to the same boundary point and give mutually singular weak solution laws. We do not claim that all solutions in that example are mixtures of these two laws. The relation between square-root boundaries and logarithmic time also occurs in work of Breiman. Here the problem includes survival probability asymptotics incorporating passages through the openings, and logarithmic asymptotics of conditional probabilities in alternately disappearing passages.

Dynkin studied the convex structure of entrance laws. Criens characterized absolute continuity and singularity of diffusion laws with different drifts by an integral involving the squared drift difference (Literature Result~\ref{bm98:prior}). In our problem the candidate weak solutions have the same drift $b+c_G$ at interior points, so their pointwise drift difference is zero. We compare instead the growth of the integral of the common conditioning drift squared along the respective paths near the initial endpoint. The decomposition identifies both the mass of the law selected by interior approximation and the path event detecting that component.

\paragraph{Use of the assumptions.}
Our free-density estimates are proved directly in Lemma~\ref{fact109:pde:free-kernel}; the related fundamental-solution estimates in Literature Result~\ref{bm102:prior} are for comparison. The weaker covariance condition in Lemma~\ref{fact109:pde:free-kernel} alone does not give the pathwise-uniqueness argument used in our interior restart proof for the prescribed factor $\sigma$. The speed condition in Assumption~\ref{bm72:B} is one sufficient means of estimating the local variation of the signed distance. The two inputs to the joining theorem are stated in Setting~\ref{bm92:input}; Corollary~\ref{bm92:mixed} specifies the independent choices at the two endpoints. To pass from interior restart to uniqueness among admissible weak solutions, one must separately verify unrestricted initial approaches or the appropriate repeated-visit property of the candidate law.

\section{Notation}\label{bm87:base}
\begin{setting}[Interiors of the time sections]\label{bm65:side}
Let $0<T<\infty$, $d\ge1$, and let $G(t)\subsetneq\R^d$ be nonempty and open, with $K_{G,t}=\partial G(t)$. Write $d(x,F)=\inf_{y\in F}|x-y|$ and set
\[
 \delta_G(t,x)=d(x,G(t)^c)-d(x,G(t)),\qquad
 \mathcal D_G=\{(t,x):0\le t\le T,\ \delta_G(t,x)>0\}.
\]
Then $|\delta_G(t,x)|=d(x,K_{G,t})$. For points with the same sign, distance to a fixed closed set is $1$-Lipschitz; for opposite signs, a segment joining the points intersects the boundary. Thus $\delta_G(t,\cdot)$ is $1$-Lipschitz.
Assume that both $\mathcal D_G$ and $\{(t,x):0\le t\le T,\ x\notin\overline{G(t)}\}$ are relatively open in $[0,T]\times\R^d$. We call this the interior-exterior condition.
\end{setting}

Assume that each cross-section in Setting~\ref{bm65:side} is connected. On the whole space take time-Borel coefficients $b:[0,T]\times\R^d\to\R^d$, $\sigma:[0,T]\times\R^d\to\R^{d\times m}$ satisfying
\[
 \sup_t(\|b(t,\cdot)\|_\infty+\|\sigma(t,\cdot)\|_\infty+
 \operatorname{Lip}_x b(t,\cdot)+\operatorname{Lip}_x\sigma(t,\cdot))<\infty,\quad
 0<\lambda I_d\le A=\sigma\sigma^\top\le\Lambda I_d.
\]
Here $m\ge d$ is arbitrary. The free law $P_{s,x}$ is that of $dX_v=b(v,X_v)dv+\sigma(v,X_v)dW_v$, $X_s=x$. The spatial Lipschitz constant of $A$ is at most $2\|\sigma\|_\infty\sup_t\operatorname{Lip}_x\sigma(t,\cdot)$, and boundedness gives spatial H\"older regularity of every order $0<\alpha<1$. Use the continuous density $p$ from Lemma~\ref{fact109:pde:free-kernel}. The square root in that lemma and the prescribed factor give the same generator; uniqueness of the martingale problem identifies their densities.

Set $(t_-,o_-)=(0,a)$ with $a\in\overline{G(0)}$ and, for a fixed terminal endpoint, $(t_+,o_+)=(T,e)$ with $e\in\overline{G(T)}$. Denote a free terminal endpoint by $\star$. Write $\vartheta_-(v)=v$ and $\vartheta_+(v)=T-v$. For $B_i=B(o_i,R_i)$, set
\[
 M_{G,i}(h)=\sup_{0\le v\le h,\,y\in B_i}
 |\delta_G(\vartheta_i(v),y)-\delta_G(t_i,y)|.
\]
Use $p$ in the forward direction and
\[
 \widehat p(s,x;t,y)=p(T-t,y;T-s,x)\frac{\rho_{T-t}(y)}{\rho_{T-s}(x)},
 \qquad \rho_v(y)=\int_{\R^d}p(0,z;v,y)\,dz,\quad \rho_0=1
\]
in the reverse direction. Integrating~\eqref{eq:REFC_free_gaussian} gives $0<c\le\rho\le C$, and kernel composition gives mass one for the reverse kernel. Continuity of $\rho$ needed below for $v>0$ follows by dominated convergence. Write $p_-=p$, $p_+=\widehat p$. By the free Gaussian bounds and the bounds on $\rho$, choose constants $0<a_0\le1\le A_0'$ such that, for both directions and $0\le s<s+l\le T$,
\begin{equation}\label{bm89:gauss}
 a_0 l^{-d/2}e^{-A_0'|x-y|^2/l}
 \le p_i(s,x;s+l,y)\le A_0' l^{-d/2}e^{-a_0|x-y|^2/l}
\end{equation}

The notation for the two directions is summarized as follows:
\begin{center}
\begin{tabular}{@{}lll@{}}
\toprule
 & Initial ($i=-$) & Terminal ($i=+$)\\
\midrule
Endpoint $(t_i,o_i)$ & $(0,a)$ & $(T,e)$\\
Physical time $\vartheta_i(v)$ & $v$ & $T-v$\\
Cross-section $G_i(v)$ & $G(v)$ & $G(T-v)$\\
Free transition density $p_i$ & $p$ & $\widehat p$\\
Reference time for $w_{G,i}$ & $r_-$ & $r_+$\\
\bottomrule
\end{tabular}
\end{center}
For a free terminal endpoint only the first column is used. On a measurable space $E$, for a finite signed measure $\nu$ and probability measures $P,Q$, we use
\[
 \|\nu\|_{\rm TV}=\sup_{|f|\le1}\left|\int_E f\,d\nu\right|,
 \qquad d_{\rm TV}(P,Q)=\sup_B|P(B)-Q(B)|
 =\tfrac12\|P-Q\|_{\rm TV},
\]
where the suprema range over measurable functions and measurable sets, respectively. On $\mathcal W=C([0,T];\mathbb R^d)$, let $\|\omega\|_\infty=\sup_{0\le t\le T}|\omega(t)|$. For $1\le p<\infty$ we write
\[
 \mathsf W_p(P,Q)=\inf_{\pi\in\Pi(P,Q)}
 \left(\int_{\mathcal W^2}\|\omega-\zeta\|_\infty^p\,\pi(d\omega,d\zeta)\right)^{1/p},
\]
where $\Pi(P,Q)$ is the set of couplings of $P$ and $Q$.

For interior endpoints, the killed density is denoted by $k_G(s,x;t,y)$ in physical time, and by $k_{G,i}$ in direction $i$. We take the version obtained by multiplying the free transition density by the survival probability under the free bridge with the indicated endpoints (see Auxiliary Lemma~\ref{bm94:free} and the finite path kernel in \eqref{bm94:path}).

\section{Main results}
The endpoint assumptions below are local. The same free coefficients and killed kernels are used in all three cases. For an admissible weak solution (defined in Setting~\ref{bm82:data}), write $P=\mathcal L(X)$ for its coordinate law. We will use the following path quantities, whenever a positive future function $H_G$ has been specified. For $0<b_0<T$, let $h_j=2^{-j}b_0$ ($j\ge1$) and $U=\sup_{G(b_0)}H_G(b_0,\cdot)$, and put
\begin{equation}\label{bm98:costdef}
 D_{G,j}=\log\frac{U}{H_G(h_j,X_{h_j})},\qquad
 V_{G,j}=\int_{h_j}^{b_0}(c_G^\top A^{-1}c_G)(v,X_v)\,dv,
 \qquad c_G=A\nabla_x\log H_G.
\end{equation}
These quantities depend on $b_0$; the latter is fixed in each assertion. We also use the germ event of visits to a Borel set $\mathcal A\subset(0,T)\times\R^d$,
\[
 \mathcal E(\mathcal A)=\bigcap_{n\ge1}\ \bigcup_{s\in\mathbb Q,\ 0<s<T/n}\{(s,X_s)\in\mathcal A\}.
\]
\subsection{Common local graphs: existence and uniqueness in law}
\begin{setting}[Cross-sections and survival probabilities in both directions]\label{bm81:data}
Use the connected cross-sections, physical coefficients, free laws in both directions, killed kernels and specified endpoints of Section~\ref{bm87:base}. Write $G_i(v)=G(\vartheta_i(v))$. Near every specified boundary endpoint $o_i$, take a single orthonormal coordinate system and open box $C_i$, centered at $o_i=0$, and assume
\begin{equation}\label{bm81:chart}
 \begin{aligned}
 G_i(v)\cap C_i&=\{(z,u)\in C_i:u>g_{G,i}(v,z)\},\\
 |g_{G,i}(v,z)-g_{G,i}(w,z')|
 &\le L|z-z'|+K\sqrt{|v-w|},\\
 &\hspace{-20mm}0\le v,w\le r_0,\quad z,z'\in\operatorname{pr}_{\R^{d-1}}C_i,\quad g_{G,i}(0,0)=0
 \end{aligned}
\end{equation}
Here $L,K$ are finite and may differ between endpoints. In dimension one omit the horizontal variable. This condition is not imposed at interior endpoints, and no endpoint is specified at a free terminal time.

In each direction fix a reference time $0<r_i<T$ for computing survival probabilities. Define the events for $0\le s\le t\le T$ and use $s<r_i$ for survival probabilities. For $x\in G_i(s)$, let $P^i_{s,x}$ be the free law starting at time $s$ measured from the endpoint and set
\begin{equation}\label{bm81:norm}
 E^i_G(s,t)=\{X_v\in G_i(v)\ (s\le v\le t)\},\qquad
 w_{G,i}(s,x)=P^i_{s,x}(E^i_G(s,r_i))
\end{equation}
Below, division by the survival probability $w_{G,i}(s,x)$ is called normalization. We distinguish it from rescaling a measure by its total mass to obtain a probability measure. Use the same normalization at interior endpoints. In the backward direction use $\widehat p$ from Section~\ref{bm87:base}; we do not solve the forward equation afresh from the terminal point.
\end{setting}

\begin{setting}[Conditions for joining the two ends]\label{bm92:input}
Temporarily drop only \eqref{bm81:chart} from Setting~\ref{bm81:data}. Measuring time from each specified endpoint, let the set of admissible approaches be
\[
 \mathcal A_{G,i}\subset\{(s,x):0\le s<r_i,\ x\in G_i(s)\}
\]
and assume that it contains all interior points at time $s=0$ near $(0,o_i)$. The following two conditions suffice, to be checked separately at each endpoint.
\begin{enumerate}
\item For every $0<l<u<T$, as $(s,x)\to(0,o_i)$ within $\mathcal A_{G,i}$,
\begin{equation}\label{bm81:mu}
 \frac{P^i_{s,x}\{X_{[l,u]}\in\cdot,\ E^i_G(s,u)\}}{w_{G,i}(s,x)}
 \longrightarrow \mu^i_{G,l,u}\qquad\text{in total variation},
\end{equation}
with a nonzero finite limit independent of the approach.
\item There exist constants $C_i',N_i>0$ common to points of this set sufficiently near the endpoint such that
\begin{equation}\label{bm92:mass}
 P^i_{s,x}(E^i_G(s,u))\le C_i'(u-s)^{-N_i}w_{G,i}(s,x)
 \qquad(s<u<T).
\end{equation}
\end{enumerate}
Neither condition is imposed at a free terminal time.
\end{setting}

For an interior endpoint or a boundary endpoint satisfying \eqref{bm81:chart}, Auxiliary Lemma~\ref{bm81:one} will verify these two conditions for all approaches. Its proof uses the box only at the endpoint considered and positivity along interior tubes.

\begin{thm}[Joining the two ends by survival probabilities and a weak solution on the whole interval]\label{bm81:main}
Under Setting~\ref{bm81:data}, take $\mathcal A_{G,i}=\{(s,x):0\le s<r_i,\ x\in G_i(s)\}$ at each prescribed endpoint. More generally, when \eqref{bm81:chart} is replaced by the two conditions in Setting~\ref{bm92:input}, the following hold for approaches within $\mathcal A_{G,i}$ at each endpoint. The first condition can also be checked by the position-measure criterion of Auxiliary Lemma~\ref{bm96:cut}. Require $(s_n,x_n)\in\mathcal A_{G,-}$ and, for a fixed terminal endpoint, $(T-t_n,y_n)\in\mathcal A_{G,+}$ for all sufficiently large $n$. Let $s_n\to0$, $x_n\in G(s_n)$, $x_n\to a$, and for a fixed terminal endpoint, $t_n\to T$, $y_n\in G(t_n)$, $y_n\to e$. Assume $0\le s_n<t_n\le T$ and put $t_n=T$ for a free terminal time.
\[
 w_{G,n}^-=w_{G,-}(s_n,x_n),\qquad
 w_{G,n}^+=w_{G,+}(T-t_n,y_n)\quad\text{(fixed terminal endpoint)}
\]
All of $R_{G,a},H_G,Z_G$ below refer to this normalization.

\noindent (i) At interior points $(v,z)$ with $0<v<T$, the limits
\begin{equation}\label{bm81:poles}
 \begin{aligned}
 R_{G,a}(v,z)&=\lim_n k_G(s_n,x_n;v,z)/w_{G,n}^-,\\
 H_{G,e}(v,z)&=\lim_n k_G(v,z;t_n,y_n)/w_{G,n}^+
 \end{aligned}
\end{equation}
are positive and finite, and the convergence is uniform over interior positions on closed central time intervals. Use the second formula for a fixed terminal endpoint, and for a free terminal time put $H_{G,\star}(v,z)=P_{v,z}(E^-_G(v,T))$. Denote the corresponding function by $H_G$.
\begin{equation}\label{bm81:Z}
\begin{aligned}
 0<Z_G&=\int_{G(v)} R_{G,a}(v,z)H_G(v,z)dz\\
 &=\lim_n\begin{cases}
 k_G(s_n,x_n;t_n,y_n)/(w_{G,n}^-w_{G,n}^+)&\text{fixed terminal endpoint},\\
 H_{G,\star}(s_n,x_n)/w_{G,n}^-&\text{free terminal time}
 \end{cases}<\infty .
\end{aligned}
\end{equation}

\noindent (ii) The law of the free process or specified free bridge conditioned on remaining in the interior over $[s_n,t_n]$ and extended constantly outside that interval converges weakly to $Q_G$ on $C([0,T];\R^d)$. Convergence also holds in $\mathsf W_p$ for the uniform norm, for every $1\le p<\infty$. The restrictions to each closed central time interval converge in total variation, and at a free terminal time the right endpoint can be taken as $T$. The limit connects the specified endpoints and stays in the interior simultaneously at every $0<v<T$, also at $T$ when the terminal time is free. It is independent of the approaching sequences and reference times.

\noindent (iii) $Q_G$ is the law of a weak solution on the whole interval, driven by an $m$-dimensional Brownian motion $W$,
\begin{equation}\label{bm81:sde}
 X_t=a+\int_0^t(b+c_G)(v,X_v)dv+\int_0^t\sigma(v,X_v)dW_v,\qquad
 c_G=A\nabla_x\log H_G
\end{equation}
and satisfies
\[
 \E_{Q_G}\int_0^T|c_G(v,X_v)|^q\,dv<\infty
 \qquad(1\le q<2)
\]
For a fixed terminal endpoint, $\int_s^T |c_G(v,X_v)|^2dv=\infty$ almost surely for each $0<s<T$. With an interior initial endpoint and a free terminal time, $q=2$ is also admissible.
\end{thm}

\begin{cor}[Independent endpoint approaches and convergence on the whole path space]\label{bm95:joint}
In the fixed-terminal case of Theorem~\ref{bm81:main}, index the initial and terminal approximations by $n$ and $m$, respectively, and write $Q_{G,n,m}$ for the law conditioned on survival over $[s_n,t_m]$ and extended constantly outside it. For every $1\le p<\infty$ and fixed $0<h<T/2$,
\begin{equation}\label{bm95:independent}
 \lim_{k\to\infty}\sup_{n,m\ge k}
 \left(\mathsf W_p(Q_{G,n,m},Q_G)
 +\|Q_{G,n,m}^{I_h}-Q_G^{I_h}\|_{\rm TV}\right)=0,
 \qquad I_h=[h,T-h].
\end{equation}
\end{cor}

\begin{cor}[Logarithmic gradient of the killed kernel approaching a fixed terminal endpoint]\label{bm93:column}
For an admissible approach to a fixed terminal endpoint in Theorem~\ref{bm81:main},
put $H_{G,n}(s,x)=k_G(s,x;t_n,y_n)/w_{G,n}^+$.
For $K\Subset\mathcal D_G\cap((0,T)\times\R^d)$,
\begin{equation}\label{bm93:columnlimit}
 \sup_K\big(
 |\nabla_xH_{G,n}-\nabla_xH_G|
 +|\nabla_x\log H_{G,n}-\nabla_x\log H_G|
 \big)\longrightarrow0 .
\end{equation}
\end{cor}

\begin{setting}[Solutions to be compared and the interior path kernel]\label{bm82:data}
We usually use $H_G$ from Theorem~\ref{bm81:main}. The definition of an admissible weak solution and the following restart argument, however, do not require an endpoint approximation limit. Under Section~\ref{bm87:base}, we allow any positive function $H_G$ such that $H_G,\nabla_xH_G$ are continuous in the interior, $\sup_{G(t)}H_G(t,\cdot)<\infty$ for every $0<t<T$, and
\[
 H_G(s,x)=\int_{G(t)} k_G(s,x;t,y)H_G(t,y)\,dy
 \quad(0<s<t<T,\ x\in G(s)).
\]
Let $c_G=A\nabla_x\log H_G$. On a filtration $(\mathcal F_v)$ satisfying the usual conditions, let $W$ be an $m$-dimensional Brownian motion and $X$ a continuous adapted process satisfying \eqref{bm81:sde} over the entire time interval. Assume $X_0=a$ and, at a prescribed terminal endpoint, $X_T=e$, and require
\[
 \mathbb P\{X_v\in G(v)\ (0<v<T)\}=1,\qquad
 \int_0^T|(b+c_G)(v,X_v)|\,dv<\infty\quad\text{a.s.}
\]
At a free terminal endpoint we also require $X_T\in G(T)$. Such a solution is called an admissible weak solution. We assume neither the Markov property, a particular departure from the initial endpoint, nor an expected integral bound for the drift.

Let $0<s<t<T$, $x\in G(s)$, and let $Y$ solve the free equation from $Y_s=x$, driven by a Brownian motion $B$. Set $D=\{(v,y):0<v<T,\ y\in G(v)\}$ and
\[
 \begin{aligned}
 E_G(s,t;Y)&=\{(v,Y_v)\in D\ (s\le v\le t)\},\\
 \theta_G(v,y)&=\sigma(v,y)^\top\nabla_y\log H_G(v,y),\\
 L_{G;s,t}(Y)&=\mathbf1_{E_G(s,t;Y)}H_G(t,Y_t)/H_G(s,x),\\
 B^G_v&=B_v-B_s-\int_s^v\theta_G(r,Y_r)dr\qquad(s\le v\le t).
 \end{aligned}
\]
The last formula is used only on $E_G(s,t;Y)$; off this event set $B^G$ equal to the zero path and $L_{G;s,t}=0$. On the survival event the space-time graph is a compact subset of $D$, so the integral is finite. For any bounded Borel function $F$, set
\begin{equation}\label{bm82:kernel}
 \mathcal K_{G;s,t}F(x)=
 \mathbb E_{s,x}\!\left[L_{G;s,t}(Y)F(Y_{[s,t]},B^G_{[s,t]})\right].
\end{equation}
The expectation is taken over the pair of the free solution and its driving noise. The kernel composition identity gives $\mathcal K_{G;s,t}1=1$. For free solutions from different initial values driven by the same noise, spatial Lipschitz continuity and the standard square-integral estimate give
$\mathbb E\sup_{s\le v\le t}|Y^x_v-Y^{x'}_v|^2\le C|x-x'|^2$.
Hence the joint law of the free solution and the noise is weakly continuous in the initial value. The survival condition is open, and the time integral is Borel measurable by componentwise truncation and passage to the limit. Thus \eqref{bm82:kernel} defines a Borel probability kernel.
\end{setting}

\begin{thm}[Uniqueness in law for unrestricted space-time approaches to the initial endpoint]\label{bm82:unique}
In Theorem~\ref{bm81:main}, suppose that the set $\mathcal A_{G,-}$ contains all interior space-time points near $(0,a)$. In particular, this holds at an interior initial point or an initial endpoint satisfying the common graph condition. Unrestricted approaches are not required of $\mathcal A_{G,+}$ at a prescribed terminal endpoint. Then an admissible weak solution of \eqref{bm81:sde} exists, and the law of its coordinate process is necessarily $Q_G$. For a given $\sigma$, the joint law of $(X,W)$ on
$C([0,T];\R^d)\times C([0,T];\R^m)$ is unique as well. Moreover, $(X,W)$ is independent of $\mathcal F_{0+}=\bigcap_{s>0}\mathcal F_s$ of the solution's filtration.
\end{thm}

\subsection{A single endpoint cross-section: construction and selection}
\begin{setting}[Graph in a single cross-section and variation width]\label{bm83:data}
Use the original coefficients, relative openness of the interior and exterior, connectedness of the cross-sections, prescribed endpoints, free laws in both directions, and \eqref{bm81:norm} from Setting~\ref{bm81:data}. At each prescribed boundary endpoint, replace \eqref{bm81:chart} by the following assumptions. In orthogonal coordinates based at $o_i$, $G_i(0)$ coincides near the origin with $u>g_{G,i}(z)$, where $g_{G,i}(0)=0$ and $\operatorname{Lip}(g_{G,i})\le L$. For a ball $B_i=B(o_i,R_i)$ with closure contained in this neighborhood, require
\begin{equation}\label{bm83:width}
 M_{G,i}(h)=\sup_{0\le v\le h,\ y\in B_i}
 |\delta_G(\vartheta_i(v),y)-\delta_G(t_i,y)|=o(\sqrt h).
\end{equation}
This condition is unnecessary at an interior endpoint. For each endpoint, a constant $K_i\ge1$ will be specified below. For approaches $(s,x)\to(0,o_i)$, $s\ge0$, $x\in G_i(s)$, impose at boundary endpoints
\begin{equation}\label{bm83:approach}
 \delta_G(t_i,x)>K_i M_{G,i}(2s).
\end{equation}
In particular, this allows every interior approach with $s=0$.
\end{setting}

\begin{thm}[Joining both ends and weak existence under the single-cross-section condition]\label{bm83:exist}
Under Setting~\ref{bm83:data}, if the approach at each prescribed boundary endpoint satisfies \eqref{bm83:approach}, then (i)--(iii) of Theorem~\ref{bm81:main} hold. In particular, for fixed-time approaches to an endpoint, no restriction on the direction of approach is needed. At each endpoint one may independently use the common graph condition of Setting~\ref{bm81:data} instead, permitting all space-time approaches at that endpoint.
\end{thm}

\begin{thm}[Criterion on short intervals and growth of the square integral]\label{bm83:unique}
Suppose that in Theorem~\ref{bm83:exist} the initial endpoint is on the boundary and the single-cross-section condition of Setting~\ref{bm83:data} is used. Let $M=M_{G,-}$. Use the definition of an admissible weak solution in Setting~\ref{bm82:data} with $H_G$ from this theorem. Fix any $0<b_0<T$. The following are equivalent.
\begin{enumerate}
\renewcommand{\labelenumi}{(\roman{enumi})}
\item The law of $X$ is $Q_G$ constructed in Theorem~\ref{bm83:exist}.
\item For some constant $C$,
\begin{equation}\label{bm83:log}
 \mathbb E\int_s^{b_0} |c_G(v,X_v)|^2dv\le C(1+\log(b_0/s))\qquad(0<s<b_0).
\end{equation}
\item Along some deterministic sequence $h\downarrow0$,
\begin{equation}\label{bm83:test}
 \frac{M(2h)}h\int_{h/2}^h |c_G(v,X_v)|dv\longrightarrow0
 \qquad\text{in probability}.
\end{equation}
\end{enumerate}
The joint law with the specified driving noise is consequently unique among solutions satisfying (ii) or (iii). In particular, if $M(h)=O(h)$, uniqueness holds among all admissible weak solutions. If the initial endpoint is interior or satisfies \eqref{bm81:chart}, uniqueness holds among all admissible weak solutions even when the single-cross-section condition is used at the terminal endpoint.
\end{thm}

\begin{cor}[Mass of the constructed law under the single-cross-section condition]\label{bm88:split}
Under the initial boundary-endpoint assumptions of Theorem~\ref{bm83:unique}, let $K_-$ be as in \eqref{bm83:approach} and set
\[
 \mathcal A_G=\{(s,x)\in\mathcal D_G:0<s<T/2,\ 
       \delta_G(0,x)>K_- M_{G,-}(2s)\},\qquad
 \mathcal E_G=\mathcal E(\mathcal A_G).
\]
For the law $P$ of any admissible weak solution,
\[
 Q_G(\mathcal E_G)=1,\quad
 P=P(\mathcal E_G)Q_G+P(\,\cdot\,\cap\mathcal E_G^c),\qquad
 d_{\rm TV}(P,Q_G)=1-P(\mathcal E_G).
\]
In particular, the three conditions in Theorem~\ref{bm83:unique} are also equivalent to $P(\mathcal E_G)=1$.
\end{cor}

\begin{setting}[Integration at the initial endpoint and dyadic intervals]\label{bm84:data}
Impose the single-cross-section condition at the initial endpoint as in Theorem~\ref{bm83:unique}. Let $X$ be an admissible weak solution under comparison in that theorem, with law $P$. Fix $0<b_0<T$, and for $1\le q<2$ define
\begin{equation}\label{bm84:J}
 \begin{aligned}
 J_{G,P}(q;b_0)&=\mathbb E_P\int_0^{b_0}|c_G(v,X_v)|^q\,dv,\qquad
 c_G=A\nabla_x\log H_G,\\
 h_j&=2^{-j}b_0,\quad I_j=[h_j/2,h_j],\quad
 a_j=\frac{M_{G,-}(2h_j)}{\sqrt{h_j}}
 \end{aligned}
\end{equation}
We allow $J_{G,P}=+\infty$. We use $a_j$ only for sufficiently large $j$ such that $2h_j$ lies in the domain of the width function.
\end{setting}

\begin{thm}[Characterization of the law by the integration exponent]\label{bm84:select}
Under Setting~\ref{bm84:data}, the following are equivalent:
\begin{enumerate}
\renewcommand{\labelenumi}{(\roman{enumi})}
\item $P=Q_G$.
\item $\displaystyle\sup_{1\le q<2}(2-q)J_{G,P}(q;b_0)<\infty$.
\item $\displaystyle\liminf_{q\uparrow2}(2-q)J_{G,P}(q;b_0)<\infty$.
\end{enumerate}
Furthermore, if $\sum_{j\ge j_0}a_j^2<\infty$, these are also equivalent to
\begin{equation}\label{bm84:quadratic}
 \liminf_{q\uparrow2}(2-q)^2 J_{G,P}(q;b_0)<\infty .
\end{equation}
In particular, this criterion applies when the local minimal speed is square-integrable in time, by Corollary~\ref{bm80:actual}.
\end{thm}

\begin{cor}[Total variation error at a single-cross-section boundary endpoint]\label{bm99:rate}
At a boundary endpoint $i$ of Setting~\ref{bm83:data}, assume \eqref{bm83:width} or the small square-root width of Theorem~\ref{bm85:small}. Fix $0<\tau<T$. For $(s,x)$ sufficiently close to the endpoint and satisfying \eqref{bm83:approach}, write $w^r_{G,i}(s,x)=P^i_{s,x}(E^i_G(s,r))$ and $\mu^{i,r}_{s,x;l,u}=P^i_{s,x}\{X_{[l,u]}\in\cdot,E^i_G(s,u)\}/w^r_{G,i}(s,x)$; let $\mu^{i,r}_{G;l,u}$ denote its limit. Then
\begin{equation}\label{bm99:tv}
 \sup_{\substack{\tau\le r<T\\ \tau\le l<u<T}}
 \|\mu^{i,r}_{s,x;l,u}-\mu^{i,r}_{G;l,u}\|_{\rm TV}
 \le C_{G,i,\tau}\left(\frac{s+|x-o_i|^2}{\tau}\right)^{\gamma_{G,i,\tau}}
\end{equation}
for some $C_{G,i,\tau}<\infty$ and $\gamma_{G,i,\tau}>0$. The coefficients are fixed as well. In the reverse direction the estimate concerns measures defined by the reverse kernel.
\end{cor}

\begin{cor}[Pathwise criterion at sub-square-root widths]\label{bm92:rate}
Use the second row of Corollary~\ref{bm92:mixed} at the initial endpoint and let $0<b_0<T$. For the law $P$ of an arbitrary admissible weak solution, define
\[
 \mathcal R_{G,b_0}(s)=\frac{\int_s^{b_0}|c_G(v,X_v)|^2dv}{\log(b_0/s)}
 \qquad(0<s<b_0)
\]
Then, up to a $P$-null set, the event $\mathcal E_G$ of Corollary~\ref{bm88:split} satisfies
\begin{equation}\label{bm92:events}
 \mathcal E_G
 =\{\limsup_{s\downarrow0}\mathcal R_{G,b_0}(s)<\infty\}
 =\{\liminf_{s\downarrow0}\mathcal R_{G,b_0}(s)<\infty\}.
\end{equation}
Thus the lower limit is almost surely finite if and only if $P=Q_G$.
\end{cor}

\begin{cor}[Weight of the constructed law and the residual weak solution]\label{bm98:residual}
Under Corollary~\ref{bm92:rate}, consider the two events
\[
 F_G=\{\liminf_{s\downarrow0}\mathcal R_{G,b_0}(s)<\infty\},\qquad
 F_G^H=\{\liminf_j D_{G,j}/(j\log2)<\infty\}.
\]
We may define $F_G$ using rational times, extending the integrand by zero outside the domain and setting $D_{G,j}$ there to zero. For the law $P$ of any admissible weak solution,
\begin{equation}\label{bm98:weight}
 p_G(P):=P(F_G)=P(F_G^H)=\max\{p\in[0,1]:P\ge pQ_G\}
 =1-d_{\rm TV}(P,Q_G).
\end{equation}
If $p_G(P)<1$, then $P=p_G(P)Q_G+(1-p_G(P))P^\perp$, where, for this $P$, $P^\perp$ is uniquely determined and is the law of an admissible weak solution mutually singular with $Q_G$. The same holds in Corollary~\ref{bm98:critical} when $F_G,F_G^H$ are replaced by the events determined by its two respective upper bounds.
\end{cor}

\subsection{Critical square-root widths}
\begin{thm}[Square-root widths with small constants]\label{bm85:small}
In Setting~\ref{bm83:data}, replace \eqref{bm83:width} at each prescribed boundary endpoint by
\begin{equation}\label{bm85:width}
 M_{G,i}(h)\le\kappa_i\sqrt h\qquad(0<h\le h_i)
\end{equation}
The constants in the two-sided Gaussian estimates for the free densities in both directions, the dimension and a common upper bound on the spatial Lipschitz constants of the endpoint charts suffice to choose $\kappa_{\rm ent}>0$ and $K_i\ge1$. If $0<\kappa_i\le\kappa_{\rm ent}$ at each endpoint, the conclusions of Auxiliary Lemma~\ref{bm83:one} and Theorem~\ref{bm83:exist} hold within the range \eqref{bm83:approach}. Thus all interior approaches at the fixed endpoint time give the same kernel limit normalized by survival probabilities, the same continuous-path law and an entire-interval weak solution. The conditions in Setting~\ref{bm81:data} may be used independently at the other endpoint.
\end{thm}

\begin{cor}[Different conditions at the two endpoints and uniqueness at the initial endpoint]\label{bm92:mixed}
Under the assumptions of Section~\ref{bm87:base}, choose one of the following conditions independently at each prescribed endpoint. The last two rows impose a graph representation at a single cross-section in the sense of Setting~\ref{bm83:data}.
\begin{center}
\small
\begin{tabular}{lll}
\hline
Endpoint condition & Admissible approaches & One-endpoint estimate\\ \hline
Interior or \eqref{bm81:chart} & All space-time approaches & Lemma~\ref{bm81:one}\\
$M_{G,i}(h)=o(\sqrt h)$ & \eqref{bm83:approach} & Lemma~\ref{bm83:one}\\
$M_{G,i}(h)\le\kappa_i\sqrt h$, $0<\kappa_i\le\kappa_{\rm ent}$
 & \eqref{bm83:approach} & Theorem~\ref{bm85:small}\\ \hline
\end{tabular}
\end{center}
Theorem~\ref{bm81:main} holds for every combination. For a free terminal endpoint, select a condition only at the initial endpoint. If the initial endpoint satisfies the first row, all conclusions of Theorem~\ref{bm82:unique} hold; under the second row, the criteria of Theorem~\ref{bm83:unique}, Corollary~\ref{bm88:split} and Theorem~\ref{bm84:select} hold with their respective additional conditions.
\end{cor}

\begin{thm}[Interior visits and the coefficient of the squared integral]\label{bm86:select}
In Theorem~\ref{bm85:small}, let the initial endpoint be a boundary point, with $M_{G,-}(h)\le\kappa\sqrt h$. Let $K_-$ be the constant in \eqref{bm83:approach} and fix $K>\max(1,\sqrt2 K_-)$. Fix $0<b_0<T$ and write $c_G=A\nabla\log H_G$. Apply the definition of admissible weak solution in Setting~\ref{bm82:data} to this $H_G$. We may choose $B<\infty$ depending only on the constants in \eqref{bm89:gauss}, the dimension, an upper bound on the Lipschitz constant of the initial chart and the ellipticity bounds, and $0<\kappa_*\le\kappa_{\rm ent}$ depending also on $K$. If $0<\kappa\le\kappa_*$, the following are equivalent for the law $P$ of an admissible weak solution.
\begin{enumerate}
\renewcommand{\labelenumi}{(\roman{enumi})}
\item $P=Q_G$.
\item The event $E$ defined below has probability one under $P$:
\[
 E=\bigcap_{n\ge1}\ \bigcup_{v\in\mathbb Q,\ 0<v<b_0/n}
       \{\delta_G(0,X_v)>K\kappa\sqrt v\}.
\]
\item The following inequality holds almost surely under $P$:
\begin{equation}\label{bm86:rate}
 \liminf_{s\downarrow0}\frac{\int_s^{b_0}|c_G(v,X_v)|^2dv}{\log(b_0/s)}\le B .
\end{equation}
\end{enumerate}
Under (i), the lower limit in \eqref{bm86:rate} can be replaced by the upper limit. The constant $B$ is not chosen separately for each candidate solution.
\end{thm}

\begin{cor}[Decomposition of laws for small square-root widths]\label{bm98:critical}
Under Theorem~\ref{bm86:select}, for the law $P$ of any admissible weak solution,
\[
 P(\,\cdot\,\cap E)=P(E)Q_G,\qquad d_{\rm TV}(P,Q_G)=1-P(E).
\]
Up to a $P$-null set, $E$ coincides with the event in \eqref{bm86:rate} and with
$\{\limsup_j D_{G,j}/(j\log2)\le N\}$, where $N$ is the exponent fixed in the proof of that theorem.
\end{cor}

The critical scale also permits nonuniqueness and nonexistence: Theorems~\ref{bm85:split} and \ref{bm86:none} in Section~\ref{sec:examples} give precise counterexamples. Theorem~\ref{bm84:sharp} establishes the limitation of separate integrability tests below exponent two.

\section{Auxiliary lemmas}\label{sec:aux}
We prove the estimates needed for the three groups of main results, beginning with common geometric and probabilistic facts.
\paragraph{Observation of the domain and the free process.}

\begin{assumption}[Temporal variation of signed distance]\label{bm72:B}
Use the signed distance in Setting~\ref{bm65:side}. Let $1\le p\le\infty$.
The local condition requires, for each $R>0$, a nonnegative $m_{G,R}\in L^p(0,T)$ such that
\begin{equation}\label{bm72:loc}
 \sup_{|x|\le R}|\delta_G(t,x)-\delta_G(s,x)|
 \le\int_s^t m_{G,R}(r)\,dr\qquad(0\le s\le t\le T).
\end{equation}
The global condition requires a nonnegative $m_G\in L^p(0,T)$ such that
\begin{equation}\label{bm72:global}
 \sup_{x\in\R^d}|\delta_G(t,x)-\delta_G(s,x)|
 \le\int_s^t m_G(r)\,dr\qquad(0\le s\le t\le T).
\end{equation}
In either case the inequality holds for all indicated $s,t$.
\end{assumption}
The global condition implies the local one. Neither specifies a correspondence of boundary points.

\begin{setting}[Closed sets including the edge of an observation domain]\label{bm73:obs}
Use $G(t),K_{G,t},\delta_G$ from Setting~\ref{bm65:side}, without imposing a bound on temporal variation yet. For a nonempty bounded open set $U\subset\R^d$, put
\begin{equation}\label{bm73:edge}
\begin{aligned}
 b_U(x)&=d(x,U^c),\qquad F_{G,t}^U=(K_{G,t}\cap\overline U)\cup\partial U,\\
 \delta_{G,U}(t,x)&=\max\{-b_U(x),\min\{\delta_G(t,x),b_U(x)\}\},\\
 \mathsf h_{G,U}(s,t)&=d_H(F_{G,s}^U,F_{G,t}^U),\qquad
 \mathsf d_{G,U}(s,t)=\sup_{x\in\overline U}|\delta_{G,U}(t,x)-\delta_{G,U}(s,x)|.
\end{aligned}
\end{equation}
Here $d_H(E,F)=\max\{\sup_{x\in E}d(x,F),\sup_{y\in F}d(y,E)\}$, allowing infinity for nonempty unbounded closed sets. For bounded $U$, each $F_{G,t}^U$ is nonempty and compact. The truncated function $\delta_{G,U}$ is used for observation and is generally not the signed distance of $G(t)\cap U$. For the global version, write $U=\R^d$ and set $F_{G,t}^U=K_{G,t}$ and $\delta_{G,U}=\delta_G$.
\end{setting}

\par\smallskip\noindent\refstepcounter{theorem}\label{bm73:pair}\textbf{General Lemma~\thetheorem\quad Boundary distance and truncated signed distance}\par\nobreak
Under Setting~\ref{bm73:obs}, including the global version,
\begin{equation}\label{bm73:unsigned}
 \mathsf h_{G,U}(s,t)=\sup_{x\in\overline U}
 \big||\delta_{G,U}(t,x)|-|\delta_{G,U}(s,x)|\big|\le \mathsf d_{G,U}(s,t).
\end{equation}
Further assume the interior-exterior condition of Setting~\ref{bm65:side} within $U$. For all $0\le s<t\le T$,
\begin{equation}\label{bm73:split}
 \mathsf d_{G,U}(s,t)\le\sup_{s\le u\le t}\{\mathsf h_{G,U}(s,u)+\mathsf h_{G,U}(u,t)\}.
\end{equation}
Thus, for each nonnegative $m_{G,U}\in L^1(0,T)$, the following conditions, imposed for all $s<t$, are equivalent:
\[
 \mathsf h_{G,U}(s,t)\le\int_s^t m_{G,U}(r)dr,\qquad
 \mathsf d_{G,U}(s,t)\le\int_s^t m_{G,U}(r)dr .
\]
On any subinterval $[a,b]$, the suprema of partition sums of $\mathsf h_{G,U}$ and $\mathsf d_{G,U}$ coincide.
\begin{proof}
For $x\in\overline U$,
\[
 d(x,F_{G,t}^U)=\min\{d(x,K_{G,t}),b_U(x)\}=|\delta_{G,U}(t,x)|.
\]
Indeed, a segment from $x\in U$ to a boundary point outside $\overline U$ first meets $\partial U$; on $\partial U$ both sides vanish. For the global version use $d(x,K_{G,t})=|\delta_G(t,x)|$. The absolute difference of distance functions is at most $\mathsf h_{G,U}(s,t)$ by the triangle inequality. Evaluating on $F_{G,s}^U$ and $F_{G,t}^U$ proves the equality in~\eqref{bm73:unsigned}.

If the signs agree or one value vanishes, \eqref{bm73:unsigned} suffices. Otherwise $x\in U$. Connectedness of the time interval and the interior-exterior condition give $u\in(s,t)$ with $x\in K_{G,u}$. Since $\delta_{G,U}(u,x)=0$, apply~\eqref{bm73:unsigned} separately to the two absolute values to obtain~\eqref{bm73:split}. Additivity of the integral bound gives the equivalence. The global case is identical.

Finally let $L_{G,U}(a,b)=\sup_{\pi}\sum_i\mathsf h_{G,U}(t_{i-1},t_i)$, where $\pi$ ranges over finite partitions $a=t_0<\cdots<t_n=b$. By~\eqref{bm73:split}, $\mathsf d_{G,U}(s,t)\le L_{G,U}(s,t)$; concatenating partitions gives $\sum_i L_{G,U}(t_{i-1},t_i)\le L_{G,U}(a,b)$. The opposite inequality follows from~\eqref{bm73:unsigned}.
\end{proof}

\par\smallskip\noindent\refstepcounter{theorem}\label{bm77:scalar}\textbf{General Lemma~\thetheorem\quad Minimal speed from countably many real functions}\par\nobreak
Let $T>0$, $f_j:[0,T]\to\R$, $j\ge1$, and $D(s,t)=\sup_j|f_j(t)-f_j(s)|$. A nonnegative $m\in L^1(0,T)$ satisfying $D(s,t)\le\int_s^t m(r)dr$ for all $0\le s<t\le T$ exists if and only if all $f_j$ are absolutely continuous and
\[
 v(t)=\sup_{j\ge1}|f'_j(t)|\in L^1(0,T).
\]
Derivatives are taken on the common differentiability set, and $v=0$ on the exceptional set. Then $v$ itself is an upper bound and $v\le m$ a.e. for every such $m$. Moreover,
\begin{equation}\label{bm77:length}
 \begin{aligned}
 v(t)&=\lim_{h\to0}\frac{D(t,t+h)}{|h|}\quad\text{a.e.},\\
 \int_a^b v(r)dr&=\sup_{a=t_0<\cdots<t_n=b}
             \sum_{i=1}^n D(t_{i-1},t_i)\quad(0\le a<b\le T).
 \end{aligned}
\end{equation}
\begin{proof}
If an integral bound exists, every $f_j$ is absolutely continuous. At Lebesgue points of $m$, each difference quotient is bounded in the limit, yielding $v\le m$ outside a countable union of null sets. Conversely, absolute continuity gives $|f_j(t)-f_j(s)|\le\int_s^t v(r)dr$; take the supremum. At Lebesgue points of $v$ the upper limit of the metric difference quotient is at most $v(t)$ and the lower limit is at least every $|f'_j(t)|$. This proves the first identity. Denote the right side of the second identity by $L(a,b)$ and put $L(a,a)=0$. Refinement increases partition sums, so $L(0,t)-L(0,s)=L(s,t)$. By $D(s,t)\le L(s,t)\le\int_s^t v(r)dr$, $L(0,\cdot)$ is absolutely continuous, with derivative $v$ a.e. by the first identity.
\end{proof}

\begin{prop}[Common minimal speed on an observation domain]\label{bm77:min}
Impose the interior-exterior condition in $U$ of Setting~\ref{bm73:obs} (including $\R^d$), and choose a countable dense set $\{x_j:j\ge1\}$ in $\overline U$. If there is a nonnegative $L^1$ bound satisfying $\mathsf h_{G,U}(s,t)\le\int_s^t m_{G,U}(r)dr$ for all $s<t$, define
\begin{equation}\label{bm77:speed}
 \begin{aligned}
 m_{G,U}^{\min}(t)
 &:=\sup_j|\partial_t\delta_{G,U}(t,x_j)|\\
 &=\lim_{h\to0}\frac{\mathsf d_{G,U}(t,t+h)}{|h|}
 =\lim_{h\to0}\frac{\mathsf h_{G,U}(t,t+h)}{|h|}\quad\text{a.e.}
 \end{aligned}
\end{equation}
Use the null-set convention of General Lemma~\ref{bm77:scalar}. Up to a null set, this function is independent of the dense set and is the minimal integral bound common to both distances. On each subinterval both metric lengths equal the integral of this function. In particular, for $1\le p\le\infty$ existence of an $L^p$ bound is equivalent to $m_{G,U}^{\min}\in L^p(0,T)$. Write $m_G^{\min}=m_{G,\R^d}^{\min}$ for the global version.
\end{prop}
\begin{proof}
Spatial continuity permits restricting the suprema for $\mathsf d_{G,U}$ and in~\eqref{bm73:unsigned} to the same countable dense set. Apply General Lemma~\ref{bm77:scalar} to $\delta_{G,U}(\cdot,x_j)$ and $|\delta_{G,U}(\cdot,x_j)|$. General Lemma~\ref{bm73:pair} gives equality of the sets of integral bounds, so each minimal bound is no greater than the other. This yields~\eqref{bm77:speed} and the length assertions. No simultaneous differentiation at uncountably many points is required. The existence of the metric derivative alone does not imply absolute continuity: for $G(t)=(C(t),\infty)$ with $C$ the Cantor function on $[0,1]$, the global metric derivative is zero a.e., but $\delta_G(t,0)=-C(t)$ is not absolutely continuous.
\end{proof}

\paragraph{Free diffusion bridges and interior tubes.}
\par\smallskip\noindent\refstepcounter{theorem}\label{bm94:free}\textbf{Auxiliary Lemma~\thetheorem\quad Time reversal and free bridges at all endpoints}\par\nobreak
We use only joint continuity of $p$ for positive time differences, \eqref{eq:REFC_free_gaussian}, mass one at every point and kernel composition. Equip $\mathcal W=C([0,T];\R^d)$ with the supremum norm, extending paths on subintervals constantly at their endpoints. Let $X$ be the coordinate process, $\mathfrak r\omega(v)=\omega(T-v)$, and $p_-=p$, $p_+=\widehat p$. For each $i\in\{-,+\}$, $0\le s<t\le T$, $x,y\in\R^d$, there is a unique probability measure $P^i_{s,x;t,y}$ on $\mathcal W$ with $X_s=x,X_t=y$ and intermediate density at $s=u_0<u_1<\cdots<u_j<u_{j+1}=t$
\begin{equation}\label{bm94:fdd}
 \frac{\prod_{\ell=0}^{j}p_i(u_\ell,z_\ell;u_{\ell+1},z_{\ell+1})}
      {p_i(s,x;t,y)},\qquad z_0=x,\quad z_{j+1}=y.
\end{equation}
Both directions give weakly continuous Borel probability kernels in $(s,x,t,y)$, and
\begin{equation}\label{bm94:reverse}
 P^+_{T-t,y;T-s,x}=\mathfrak r_\#P^-_{s,x;t,y}.
\end{equation}
Here $\#$ denotes pushforward. The superscript may be omitted in the forward direction.
\begin{proof}
The identity $\int_{\R^d}\rho_a(z)p(a,z;b,w)dz=\rho_b(w)$ holds by definition for $a=0$ and by Tonelli's theorem and kernel composition for $0<a<b$. Thus $p_+$ is a probability density at every point and composes by cancellation of intermediate ratios. The bounds on $\rho$ give two-sided Gaussian bounds in both directions. Free laws have continuous versions by consistency of kernel products and the increment estimate $\E|X_v-X_u|^q\le C_q|v-u|^{q/2}$ for $q>2$. On an interval of length $l$, the probability that the maximal displacement from the starting point exceeds $R\ge\sqrt l$ is at most
\begin{equation}\label{bm94:max}
 C\sum_{j\ge0}2^j\exp(-c\,2^{j/2}R^2/l)\le C'e^{-c'R^2/l}.
\end{equation}
Indeed, assign thresholds $c_0R2^{-j/4}$ to adjacent increments in dyadic subdivisions, with sum less than $R$.

The densities~\eqref{bm94:fdd} are consistent by composition. In the reverse bridge from $(T-t,y)$ to $(T-s,x)$, the product of the reverse-density ratios is $\rho_s(x)/\rho_t(y)$; the same factor in the denominator cancels. Hence~\eqref{bm94:reverse} holds for finite-dimensional distributions. Set $m_0=(s+t)/2$. The expectation of a cylinder function on the first half equals its free expectation weighted by
\[
 p_i(m_0,X_{m_0};t,y)/p_i(s,x;t,y).
\]
For the second half use the opposite direction. This ratio is uniformly bounded on compact subsets of the parameters with $s<t$, so the free $q$th-moment increment bound transfers to either half. Split increments crossing the midpoint and project times outside the interval onto $[s,t]$ to obtain the same order of bound on the whole time interval. Kolmogorov's continuity and tightness criteria give continuous versions and locally uniform tightness. Uniqueness on continuous paths follows from evaluation at countably many dense times.

When forward parameters converge, densities~\eqref{bm94:fdd} converge pointwise at fixed times strictly inside the limiting interval and in $L^1$ because all have integral one. The increment bounds give convergence in probability to the specified endpoints at the limiting endpoint times, with constant extensions outside. All weak subsequential limits are thus identified. Reversal is continuous, giving weak continuity also in reverse; in particular, continuity of $\rho$ at time zero is not needed. Lower semicontinuity of probabilities of open sets and the monotone class theorem give Borel kernels.
\end{proof}

\paragraph{Finite path kernels restricted to survival.}
Put $G_i(u)=G(\vartheta_i(u))$ and $E_G^i(s,t)=\{\omega:X_u(\omega)\in G_i(u),\ s\le u\le t\}$. Define
\begin{equation}\label{bm94:path}
 J^i_G(s,x;t,y;d\omega)
 =p_i(s,x;t,y)\mathbf1_{E_G^i(s,t)}(\omega)P^i_{s,x;t,y}(d\omega),
 \qquad k_{G,i}=J^i_G(\mathcal W).
\end{equation}
Write $J_G,k_G$ in the forward direction and $J^i_G(F)$ for integration of $F$. The complement of $\mathcal D_i=\{(u,z):z\in G_i(u),\ 0\le u\le T\}$ is relative to $[0,T]\times\R^d$. Survival is equivalent to
\[
 \min_{0\le a\le1}d\big((s+a(t-s),\omega(s+a(t-s))),\mathcal D_i^c\big)>0.
\]
The left side is continuous in $(s,t,\omega)$, so~\eqref{bm94:path} defines a finite Borel kernel in all variables. This uses relative space-time openness; survival at rational times is not identified with survival at all times.

\begin{lem}[Composition and positivity at all specified interior points]\label{bm87:tube}
Let $0\le s<u<t\le T$. Denote by $\omega\star_u\zeta$ the concatenation of $\omega$ until $u$ and $\zeta$ thereafter. For each bounded Borel $F:\mathcal W\to\R$ and all $x,y$,
\begin{align}
 J^i_G(s,x;t,y;F)
 &=\int_{G_i(u)}\!\!dz\iint F(\omega\star_u\zeta)
     J^i_G(s,x;u,z;d\omega)J^i_G(u,z;t,y;d\zeta),\label{bm94:join}\\
 J^+_G(T-t,y;T-s,x;\cdot)
 &=\frac{\rho_s(x)}{\rho_t(y)}\,\mathfrak r_\#J_G(s,x;t,y;\cdot).
 \label{bm94:revkill}
\end{align}
Writing $P^i_{s,x}$ for the free law and $X^{s,t}$ for the restriction to $[s,t]$ extended constantly,
\begin{equation}\label{bm94:integrate}
 \int_{\R^d}J^i_G(s,x;t,y;F)dy
 =\E^i_{s,x}[\mathbf1_{E_G^i(s,t)}F(X^{s,t})].
\end{equation}
If both endpoints lie in their respective open sections, then $k_{G,i}(s,x;t,y)>0$.
\end{lem}
\begin{proof}
Concatenation is continuous on the closed set $\omega(u)=\zeta(u)$, and is defined as the zero path outside it. First omit the survival indicators. Adding $u$ to the evaluation times of a cylinder function in~\eqref{bm94:fdd}, the two density factors on the right cancel the denominators of the bridges, and integration over $z$ gives the left side. Integrating the terminal position gives the free kernel product. Apply the monotone class theorem for each fixed pair of endpoints and then multiply $F$ by the survival indicator. On concatenation this indicator is the product of the two indicators, with zero contribution for $z\notin G_i(u)$. This proves~\eqref{bm94:join} and~\eqref{bm94:integrate}. Equation~\eqref{bm94:revkill} follows from~\eqref{bm94:reverse} and the density ratio. Taking $F=1$ gives killed kernel composition. Connectedness of sections is not required for these identities.

Let $l=t-s$, $|y-x|\le D\sqrt l$, and suppose the ball centered at $x$ of radius $R\sqrt l$ stays inside throughout the interval. For $R>2D+2$, an exit requires displacement at least $R\sqrt l/2$ from $x$ on the first half, or from $y$ on the reversed second half. Apply~\eqref{bm94:max} and the free density upper bound on the remaining interval for the first half, and also~\eqref{bm94:reverse} and the bounds on $\rho$ for the second:
\[
 0\le p_i(s,x;t,y)-k_{G,i}(s,x;t,y)
 \le C l^{-d/2}e^{-cR^2}.
\]
Fixing $D$ and choosing $R$ large enough leaves at least half the free lower bound.

General interior endpoints can be joined by a polygonal path in the space-time interior. At each time choose a ball that remains inside for a short interval, centered at the specified points at the two endpoints. A finite cover of the time interval gives a chain of successive overlaps; at distinct times within overlaps join the two centers by a polygonal path in the connected open section. Compactness permits traversing each polygonal path in a short positive time and waiting at the centers otherwise. This path has positive interior clearance and bounded speed. Divide the interval sufficiently finely into equal intervals of length $q$ and integrate the intermediate positions over balls of radius $\sqrt q$ centered at the corresponding path points. Adjacent distances are at most $3\sqrt q$ and the required balls of radius $R\sqrt q$ stay inside. Iterate~\eqref{bm94:join} and integrate over these balls to obtain positivity.
\end{proof}

\par\smallskip\noindent\refstepcounter{theorem}\label{bm99:dyad}\textbf{Auxiliary Lemma~\thetheorem\quad Doubling and distant visits from a single starting point}\par\nobreak
Suppose a continuous Markov process has free density $p(s,x;s+t,y)\le C t^{-d/2}e^{-c|y-x|^2/t}$. The terminal density $k\le p$ of paths remaining in a prescribed open set composes at every point; denote its mass by $S(t)$. Fix $(s,x)$ and assume $S(t/2)\le C_0S(t)$ for $0<t\le t_0$. Then
\begin{equation}\label{bm99:bound}
 k(s,x;s+t,y)\le C' S(t)t^{-d/2}e^{-c'|x-y|^2/t}\qquad(0<t\le t_0).
\end{equation}
Further assume $0\le s\le u/8$, $|x|\le\sqrt u$, $u-s\le t_0$, and $h_j=2^ju$. Let $P_*$ denote the law conditioned on survival up to $u$ ($S(u-s)>0$) and evolving freely thereafter. If $h_n$ belongs to the time interval, there are $a>0,D\ge1$ such that for all $R\ge0$,
\begin{equation}\label{bm99:far}
 P_*\!\left(\sum_{j=0}^{n-1}\mathbf1_{\{|X_{h_j}|>R\sqrt{h_j}\}}\ge n/8\right)
 \le (D e^{-aR^2/8})^n\qquad(n\ge1).
\end{equation}
The constants depend only on $d,C,c,C_0$.
\begin{proof}
Set $t_j=2^{-j}t$. Survival to $s+t$ with $|X_{s+t}-x|>R\sqrt t$ implies that on some $[s+t_{j+1},s+t_j]$ the displacement exceeds $(1-2^{-1/4})R\sqrt t\,2^{-j/4}$. By survival to the left endpoint and the subsequent free upper bound, for $R\ge1$ the probability of this union of events together with survival to $s+t$ is at most
\[
 C\sum_{j\ge0}S(t_{j+1})e^{-cR^2 2^{j/2}}
 \le C' S(t)e^{-c'R^2}.
\]
For $R<1$ the bound $S(t)$ suffices. In the kernel convolution with midpoint $z$ at time $s+t/2$, use this tail bound on the first half and the density upper bound on the second for $|z-x|\ge |y-x|/2$. Otherwise $|y-z|\ge |y-x|/2$, so exponential decay is retained in the second free density. By $S(t/2)\le C_0S(t)$ this proves~\eqref{bm99:bound}.

Let $Z_j=X_{h_j}/\sqrt{h_j}$, $Y_0=Z_0$, $Y_j=Z_j-2^{-1/2}Z_{j-1}$ ($j\ge1$). Dividing the first bound by $S(u-s)$ gives a density bound $C'e^{-c'|y|^2}$ for $Y_0$. The conditional density of $Y_j$ given the past has the same form by the free upper bound. Thus for small $b>0$ successive conditioning gives $E_*\exp(b\sum_{j<n}|Y_j|^2)\le D^n$. Applying weighted Cauchy--Schwarz to $Z_j=\sum_{k=0}^j2^{-(j-k)/2}Y_k$ and summing,
\[
 \sum_{j<n}|Z_j|^2\le(1-2^{-1/2})^{-2}\sum_{j<n}|Y_j|^2.
\]
If $|Z_j|>R$ for at least $n/8$ indices, the left side is at least $nR^2/8$; exponential Markov inequality with $a=b(1-2^{-1/2})^2$ gives the claim. Independence of increments is not used.
\end{proof}

\begin{cor}[Continuity of survival-conditioned bridges at interior endpoints]\label{bm94:continuity}
For $0\le s<t\le T$, $x\in G(s)$, $y\in G(t)$, the kernel $k_G$ is jointly continuous.
\[
 P^{G,i}_{s,x;t,y}=J^i_G(s,x;t,y;\cdot)/k_{G,i}(s,x;t,y)
 \quad(x\in G_i(s),\ y\in G_i(t))
\]
is a weakly continuous probability kernel in either direction, and its restriction to each fixed $[l,r]$, $s<l<r<t$, is continuous in total variation with respect to endpoint times and positions.
\end{cor}
\begin{proof}
Fix the limiting endpoints in the forward direction, with approaching parameters $(s',x';t',y')$. Choose $a=s+\epsilon<l<r<b=t-\epsilon$. The measure on $[a,b]$ obtained by multiplying the free bridge conditioned to survive only on $[a,b]$ by $p(s',x';t',y')$, where conditioning here means restriction rather than normalization, is
\begin{equation}\label{bm94:middle}
 \iint p(s',x';a,z)\,J_G(a,z;b,w;\cdot)\,p(b,w;t',y')\,dz\,dw.
\end{equation}
This is the argument of~\eqref{bm94:join} without survival indicators on the end intervals. For fixed $\epsilon$ the two free densities converge in $L^1(dz)$ and $L^1(dw)$ respectively, since the time differences are at least $\epsilon/2$ and the Gaussian upper bounds allow dominated convergence. The mass of the central kernel is at most $C(b-a)^{-d/2}$, so splitting the product difference into two terms yields total variation convergence.

Interior endpoint positions and relative openness give $d_0>0$ such that, for sufficiently small fixed $\epsilon$ and sufficiently close endpoints, $B(x',d_0)$ on $[s',a]$ and $B(y',d_0)$ on $[b,t']$ stay inside. Both intervals have length at most $2\epsilon$ and lie in the corresponding bridge halves. By~\eqref{bm94:max} and the density ratio estimates on these halves, imposing survival on the entire interval loses mass at most $Ce^{-cd_0^2/\epsilon}$, where $C$ may depend on the limiting time difference. Apply the same estimate to the limiting endpoints and let $\epsilon\downarrow0$. We obtain continuity of the full mass and total variation continuity of the finite measures on $[l,r]$.

Division by the positive mass yields the claims for conditional laws. Full path tightness follows from the locally bounded density $p/k_G$ dominating the conditional density relative to the free bridge. The interior closed intervals and constant extensions identify the limiting law. For the reverse direction divide~\eqref{bm94:revkill} by the full mass:
$P^{G,+}_{T-t,y;T-s,x}=\mathfrak r_\# P^{G,-}_{s,x;t,y}$.
\end{proof}

\paragraph{A version of conditioning on the terminal point.}
Define $P^{G,i}$ at interior endpoints and extend arbitrarily by a fixed probability elsewhere. Applying~\eqref{bm94:integrate} to $F(\omega)\mathbf1_{\{\omega(t)\in A\}}$, for Borel $A\subset\R^d$,
\[
 \E^i_{s,x}[\mathbf1_{E_G^i(s,t)}\mathbf1_{\{X_t\in A\}}F(X^{s,t})]
 =\int_{A\cap G_i(t)} k_{G,i}(s,x;t,y)P^{G,i}_{s,x;t,y}(F)\,dy
 \qquad(x\in G_i(s)).
\]
Thus this gives a version of the regular conditional law given the terminal point under the survival-conditioned free law. Since the terminal law charges every nonempty open subset of the open section, testing against bounded continuous $F$ shows that a version weakly continuous in the terminal point is unique at every interior point. Dividing~\eqref{bm94:join} by the full mass, the midpoint density of a prescribed bridge is
\[
 \frac{k_{G,i}(s,x;u,z)k_{G,i}(u,z;t,y)}
      {k_{G,i}(s,x;t,y)}\qquad(z\in G_i(u)).
\]
Given that position, the two bridge pieces use the product of their respective $P^{G,i}$. Boundary endpoints require separate survival normalization.

\paragraph{Stopped changes of measure.}
The following form suffices for interior restart and the endpoint squared-integral criteria. Let $W$ be an $m$-dimensional Brownian motion for $(\mathcal F_t)$, and let $\xi$ be predictable, zero before $s$, with $\int_s^T|\xi_v|^2dv\le n$. Set
\[
 Z_t=\exp\left(\int_0^t\xi_v\cdot dW_v-\tfrac12\int_0^t|\xi_v|^2dv\right),
 \qquad \widetilde W_t=W_t-\int_0^t\xi_vdv.
\]
For any stopping time $\tau\le T$, $\mathbb E Z_\tau^2\le e^n$: write the square as the product of the stochastic exponential of $2\xi$ and $\exp(\int_0^\tau|\xi_v|^2dv)$, and use the supermartingale property of nonnegative local martingales. Thus localization can be removed and $\mathbb E[Z_T\mid\mathcal F_s]=1$. The product formula cancels the drift of $Z\widetilde W^j$, also when $\widetilde W$ is stopped at a bounded level. The latter product is a true martingale by the square bound. Conditional expectation under the changed measure shows that $\widetilde W$ is a continuous local martingale under $Z_T\,d\mathbb P$. Its covariation is $tI_m$, so L\'evy's characterization gives Brownian motion. In particular the increments after $s$ are independent of $\mathcal F_s$. The Brownian motion $W$ itself is not stopped when $\xi$ is stopped.

\subsubsection{Square-integrable temporal speed and parabolic rescaling}\label{bm80:sec}
We measure boundary variations at the diffusion scale, distinguishing estimates on one observation domain containing a prescribed endpoint from the exponent obtained when summing errors across scales.

\paragraph{From speed to width.}
Consider $p=2$ in Assumption~\ref{bm72:B}. For~\eqref{bm72:loc} choose $m_{G,U}=m_{G,R}$ if $\overline U\subset B(0,R)$, and for~\eqref{bm72:global} choose $m_{G,U}=m_G$ with $U=\R^d$. These satisfy the following conditions because the truncation in~\eqref{bm73:edge} does not increase differences and~\eqref{bm73:unsigned} applies.

\begin{setting}[Observation domain and rescaled sections]\label{bm80:data}
Impose the interior-exterior condition in $U$ of Setting~\ref{bm73:obs}, including the global case. Assume a nonnegative $m_{G,U}\in L^2(0,T)$ with
\[
 \mathsf h_{G,U}(s,t)\le\int_s^t m_{G,U}(r)dr
 \qquad(0\le s<t\le T).
\]
Using $m=m_{G,U}^{\min}$ from Proposition~\ref{bm77:min}, set
\[
 \Omega_{G,U}(h)=
 \sup_{\substack{0\le s<t\le T\\ t-s\le h}}
 \left(\int_s^t m(r)^2dr\right)^{1/2}\qquad(h>0).
\]
For $t_0\in[0,T]$, $a\in K_{G,t_0}\cap U$ and $\varepsilon>0$, set
\[
 G^{\varepsilon}_{t_0,a}(v)
 =\{z:a+\varepsilon z\in G(t_0+\varepsilon^2v)\},
 \qquad 0\le t_0+\varepsilon^2v\le T.
\]
Only $v$ satisfying this time restriction are considered below.
\end{setting}

\begin{prop}[Uniform rescaling estimates inside the observation domain]\label{bm80:scale}
Under Setting~\ref{bm80:data}, $\Omega_{G,U}(h)\to0$ as $h\downarrow0$, and
\begin{equation}\label{bm80:little}
 \sup_{0<t-s\le h}
 \frac{\mathsf d_{G,U}(s,t)}{\sqrt{t-s}}\le\Omega_{G,U}(h),
\end{equation}
where the supremum ranges over $0\le s<t\le T$. Fix $R,S,\rho>0$. Suppose $d(a,U^c)\ge\rho$, omitting this restriction in the global case. For sufficiently small $\varepsilon>0$,
\begin{equation}\label{bm80:rescale}
 \sup_{\substack{|v|\le S\\|z|\le R}}
 \left|\delta_{G^{\varepsilon}_{t_0,a}}(v,z)
 -\delta_{G^{\varepsilon}_{t_0,a}}(0,z)\right|
 \le \sqrt S\,\Omega_{G,U}(\varepsilon^2 S).
\end{equation}
The required smallness is independent of $t_0,a$. Consequently, if the rescaled signed distances of the static section converge locally uniformly along a sequence, the space-time rescalings along that sequence have the same time-independent limit.
\end{prop}
\begin{proof}
Absolute continuity of the integral of $m^2$ gives the first claim. General Lemma~\ref{bm73:pair} and Cauchy--Schwarz yield~\eqref{bm80:little}. For $x=a+\varepsilon z$, $|\delta_G(t_0,x)|\le\varepsilon R$; in the local case $b_U(x)\ge\rho-\varepsilon R$. If
$2\varepsilon R+\varepsilon\sqrt S\,\Omega_{G,U}(\varepsilon^2S)<\rho$,
the truncated values at both times have absolute value strictly below $b_U(x)$ and hence equal the untruncated values. The scaling rule
\[
 \delta_{G^\varepsilon_{t_0,a}}(v,z)
 =\varepsilon^{-1}\delta_G(t_0+\varepsilon^2v,a+\varepsilon z)
\]
gives~\eqref{bm80:rescale}. No tangent plane of the static section is assumed.
\end{proof}

\par\smallskip\noindent\refstepcounter{theorem}\label{bm80:dyad}\textbf{General Lemma~\thetheorem\quad Square sum of integrals measured from an endpoint}\par\nobreak
For $H>0$, $f\in L^2(0,H)$, and $h_j=2^{-j}H$ ($j\ge0$),
\begin{equation}\label{bm80:sum}
 \sum_{j\ge k}\frac1{h_j}\left(\int_0^{h_j}|f(v)|dv\right)^2
 \le (1+\sqrt2)^2\int_0^{h_k}|f(v)|^2dv\qquad(k\ge0).
\end{equation}
\begin{proof}
Set $a_j^2=\int_{h_{j+1}}^{h_j}|f(v)|^2dv$, $a_j\ge0$. Applying Cauchy--Schwarz on each band,
\[
 h_j^{-1/2}\int_0^{h_j}|f(v)|dv
 \le\sum_{n\ge0}2^{-(n+1)/2}a_{j+n}.
\]
Apply the triangle inequality for the $\ell^2$ norm on $j\ge k$ to finite sums and pass to the limit by monotone convergence. The coefficients sum to $1+\sqrt2$.
\end{proof}

\begin{cor}[Square sum of the actual widths]\label{bm80:actual}
In Setting~\ref{bm80:data}, take a prescribed boundary endpoint $(t_i,o_i)$ with $t_i=0$ or $T$, and $\overline B(o_i,4R_i)\subset U$. Use $M_{G,i}$ from Section~\ref{bm87:base}. For sufficiently small $h_0$, setting $h_j=2^{-j}h_0$ gives
\[
 \sum_{j\ge k}\left(\frac{M_{G,i}(2h_j)}{\sqrt{h_j}}\right)^2
 \le 2(1+\sqrt2)^2\int_{I_i(2h_k)}m_{G,U}^{\min}(r)^2dr.
\]
Here $I_-(u)=[0,u]$, $I_+(u)=[T-u,T]$.
\end{cor}
\begin{proof}
For $|x-o_i|<R_i$ the endpoint distance has absolute value at most $R_i$ and the truncation level is at least $3R_i$. Thus if the speed integral up to $2h_0$ is less than $R_i$, then $M_{G,i}(u)\le\int_{I_i(u)}m_{G,U}^{\min}(r)dr$ for $u\le2h_0$. Use~\eqref{bm80:sum} with $H=2h_0$, reversing time at the terminal endpoint.
\end{proof}

\paragraph{Two operations for comparing entrance measures.}
We use the total variation norm for differences of finite measures and, for probability measures, also the total variation distance, which is half that norm.

\par\smallskip\noindent\refstepcounter{theorem}\label{bm88:mix}\textbf{General Lemma~\thetheorem\quad Iteration of transitions with a common component}\par\nobreak
Let $P_j$ ($0\le j<n$) be probability kernels between successive standard Borel spaces, satisfying $P_j(x,\cdot)\ge\eta\nu_j(\cdot)$ on a measurable set $F_j$, where $\nu_j$ are probability measures and $0<\eta<1$. For two chains with these transitions, denote their time-$j$ laws by $\mu_j,\mu'_j$ and their total variation distance (supremum over measurable sets) by $d_j$.
\begin{enumerate}
\item If $\max(\mu_j(F_j^c),\mu'_j(F_j^c))\le\epsilon$ at every step, then $d_n\le (1-\eta)^n d_0+\epsilon$.
\item If the probabilities of each chain missing $F_j$ more than $r$ times are at most $p,p'$ respectively, then $d_n\le p+p'+(1-\eta)^{n-2r}$ for integers $0\le 2r<n$.
\end{enumerate}
\begin{proof}
The positive and negative parts of the difference each have mass $d_j$ and put at least $(d_j-\epsilon)_+$ on $F_j$. After one transition they share $\eta(d_j-\epsilon)_+\nu_j$, so $d_{j+1}\le (1-\eta)d_j+\eta\epsilon$. In the second case use the same transitions after coupling. Before coupling, whenever both chains are in $F_j$, with probability $\eta$ sample the same point from $\nu_j$ and otherwise use independent residual kernels $(P_j-\eta\nu_j)/(1-\eta)$. At other steps before coupling, advance independently. Conditioning immediately before the $k$th attempt gives by induction a probability at most $(1-\eta)^k$ of being uncoupled until and failing that attempt. Outside the two exceptional events, remaining uncoupled entails at least $n-2r$ attempts. Bound the total variation distance by the probability of disagreement.
\end{proof}

\par\smallskip\noindent\refstepcounter{theorem}\label{bm88:divide}\textbf{General Lemma~\thetheorem\quad Total variation convergence after removal of a positive weight}\par\nobreak
Let $\mu_n$ be finite positive measures on a measurable space $E$ and $w:E\to(0,\infty)$ measurable. Suppose $w\mu_n$ are finite and Cauchy in total variation. The measures $\mu_n$ converge in total variation if and only if
\[
 \lim_{\delta\downarrow0}\sup_n\mu_n\{w<\delta\}=0
\]
A sufficient condition is that all $\mu_n$ are dominated by a common finite measure.
\begin{proof}
Apply completeness of the finite measures to the estimate $\|\mu_n-\mu_m\|_{\rm TV}\le\delta^{-1}\|w\mu_n-w\mu_m\|_{\rm TV}+2\sup_j\mu_j\{w<\delta\}$. Conversely, control the small-set mass by the limiting measure, and use $\{w<\delta\}\downarrow\varnothing$ for each of the finitely many initial terms.
\end{proof}

\subsection{Common local graphs: existence and uniqueness in law}
\subsubsection{Normalization by survival probabilities at endpoints with a common graph}\label{bm81:sec}
Rather than freezing the endpoint cross-section, we examine short-time survival in the actual moving cross-sections.

\paragraph{Verification of the time condition by distance estimates.}
Initially assume only a spatially Lipschitz graph representation in a common box whose closure lies inside an observation region $U$. Under $m_{G,U}^{\min}\in L^2$ of Setting~\ref{bm80:data}, \eqref{bm81:chart} holds after shrinking the box and time interval near the endpoint. Indeed, interior and exterior points above and below the origin stay on their respective sides by relative openness. Shrinking the horizontal width gives a uniform vertical margin around the graph. By \eqref{bm80:little}, the absolute signed distance to either graph from a point on the other is at most $\sqrt{|v-w|}\Omega_{G,U}(|v-w|)$. When this is smaller than the margin between the smaller and original boxes, a nearest boundary point is in the original box. Using the horizontal displacement, the height difference at the same horizontal coordinate is bounded by $1+L$ times this bound. Below we only use finite $K$, not $\Omega_{G,U}(h)\to0$.

\begin{lem}[Connecting paths in a moving box and comparison of survival durations]\label{bm81:tube}
Fix a direction in \eqref{bm81:chart} and suppress its index. Choose a horizontal open rectangle $J$, a ceiling $b_0$ and $0<\tau<r_i\wedge r_0$ so that
\[
 V_v=\{(z,u):z\in J,\ g_{G,i}(v,z)<u<b_0\},\qquad
 b_0-\sup_{[0,\tau]\times J}g_{G,i}>0
\]
lies in the box and agrees with $G_i(v)$ in a fixed ball about the origin. Let $d_v(x)=d(x,V_v^c)$ and $S_V(s,x;l)=P^i_{s,x}\{X_u\in V_u\ (s\le u\le s+l)\}$, and let $K_V(s,x;s+l,y)$ be the endpoint density restricted to this event. For sufficiently small $h$, the following estimates hold, with all times in $[0,\tau]$:
\begin{align}
 K_V(s,x;s+l,y)&\ge c h^{-d/2}
 \quad\left(ah\le l\le Ah,\ |x-y|\le D\sqrt h,\ 
 d_s(x)\wedge d_{s+l}(y)\ge\epsilon\sqrt h\right),\label{bm81:lower}\\
 S_{V}(s,x;h)&\le C S_{V}(s,x;2h),\label{bm81:dbl}\\
 K_V(s,x;s+h,y)&\le C S_{V}(s,x;h)h^{-d/2}e^{-c|x-y|^2/h}.\label{bm81:upper}
\end{align}
The constants and scale in the first estimate may depend on fixed $0<a<A$ and $D,\epsilon>0$.
\end{lem}
\begin{proof}
Set $r=\sqrt h$. If $d'$ denotes the minimum of the distances to the horizontal-coordinate faces and the ceiling and the vertical gap to the floor, then $d'/(1+L)\le d_v\le d'$ in the interior. Hence for $0<\delta<1$ and $c>0$,
\[
 \sup_x\int_{\{0<d_v(y)<\delta r\}} r^{-d}e^{-c|x-y|^2/r^2}dy\le C_{c,L,d}\delta .
\]
Indeed, near the floor fix the horizontal coordinate and integrate over a vertical interval of length $(1+L)\delta r$; near each planar face use the same estimate in its normal direction. Moreover, within $Cr$ of any point of $\overline V_v$ there is a point of depth $cr$: truncate each horizontal coordinate at a distance at least $r$ from each face, and then truncate the height between $r$ above the floor and $r$ below the ceiling at that coordinate. If time varies by $Ah$, the displacement in this construction is at most $(C+K\sqrt A)r$.

Let $u_x,u_y$ be the endpoint heights. If $B$ is the supremum of the floor height over the horizontal segment and all times under consideration, then $B\le u_x+(LD+K\sqrt A)r$.
For $H=\max(u_x,u_y,B+\epsilon r)$, we have $H\le b_0-\epsilon r$ for small $h$. Choose $0<\eta<a/4$ with $K\sqrt\eta\le\epsilon/2$. Rise to height $H$ in the first $\eta h$, connect horizontally in the middle, and descend in the last $\eta h$, each segment at constant speed. On the vertical segments the floor varies by at most $\epsilon r/2$, and the middle segment also remains at least $\epsilon r$ from the horizontal-coordinate faces. Thus a tube of radius $c_\epsilon r$ lies in the domain throughout, with speed at most $C/r$. As in the proof of Lemma~\ref{bm87:tube}, split the time interval into a fixed sufficiently large number $n$ of equal pieces. The distances between points in consecutive balls of radius $\sqrt{l/n}$ around the corresponding nodes are at most $3\sqrt{l/n}$. The interior balls of radius $R\sqrt{l/n}$ required in that proof also fit. The free maximum estimates for the first half and the reversed second half give lower bounds at each specified point, and integrating over the intermediate balls proves \eqref{bm81:lower}. For the reverse direction follow the same tube in reverse physical time, multiplying by the ratio of the uniformly positive bounded $\rho$ at its endpoints.

Next, survival from any point of depth at least $u\le r$ for a duration in $[h,2h]$ has probability at least $c(u/r)^\nu$. Allocate time $w^2/8$ to each scale $w=u,2u,\ldots,2^ju\in(r/2,r]$. At each arrival time, the truncation construction above gives a ball within $Cw$ of the preceding location with depth and radius at least $cw$. Integrating \eqref{bm81:lower} yields a common positive lower bound for each step. The total time is less than $h/2$; use the same estimate for the remaining time, leading to a deep ball at the final time. The last ball need not remain stationary throughout.

Set $h_j=2^{-j}h$. Use this extension for the region at time $s+h_j$ of depth at least $\delta\sqrt{h_j}$, and use the free density from $s+h_j/2$ for the thin region. Then
\[
 S_{V}(s,x;h_j)\le C\delta^{-\nu}2^{j\nu/2}S_{V}(s,x;2h)
          +C_1\delta S_{V}(s,x;h_{j+1}).
\]
Choose $C_1\delta 2^{\nu/2}<1$. Iteration from $j=0$ gives a convergent geometric sum times $C\delta^{-\nu}S_V(s,x;2h)$; the remainder $(C_1\delta)^n S_V(s,x;2^{-n}h)$ tends to zero since $S_V\le1$. This proves \eqref{bm81:dbl}. Applying Auxiliary Lemma~\ref{bm99:dyad} to survival in the box gives \eqref{bm81:upper}. For the box, \eqref{bm94:join} also holds, with a different survival indicator.
\end{proof}

\par\smallskip\noindent\refstepcounter{theorem}\label{bm81:one}\textbf{Auxiliary Lemma~\thetheorem\quad One-end limit in the actual domain}\par\nobreak
Under Setting~\ref{bm81:data}, let $(s,x)\to(0,o_i)$ with $s\ge0$ and $x\in G_i(s)$. For $0<l<u<T$,
condition \eqref{bm81:mu} holds,
where the limit is a nonzero finite measure independent of the approach. For $s<u$, the survival mass divided by the same survival probability is bounded by $C(u-s)^{-N}$ near the endpoint. Changing the normalizing time $r_i$ changes the limit only by a positive scalar.
\begin{proof}
At a boundary endpoint use the box from Lemma~\ref{bm81:tube} and put $w_V(s,x)=S_{V}(s,x;\tau-s)$, extended by zero outside the box. First prove convergence within the box with $w_V$ in the denominator.

\emph{Comparison of scales.}
Use dyadic scales $h$ starting from sufficiently small $h_0<\tau/4$. There is a point of $\overline V_h$ within $K\sqrt h$ of the origin. The interior ball construction in Lemma~\ref{bm81:tube} yields, for fixed large $M>5$ and small $\kappa>0$,
\[
 E_h=\{y:|y|\le M\sqrt h,\ d_h(y)\ge\kappa\sqrt h\},\qquad
 \mathcal J_{V,h}=h^{-d/2}\int_{E_h}w_V(h,y)dy
\]
with $|E_h|\ge c h^{d/2}$. Connecting $E_h$ to $E_{2h}$ by \eqref{bm81:lower} gives $\mathcal J_{V,2h}\le D \mathcal J_{V,h}$. Positivity of $\mathcal J_{V,h_0}$ follows by tubes rising from the interior to a common height above the entire floor and remaining there. Thus $\mathcal J_{V,h}\ge c h^N$.

We now show that for $0\le t\le h$,
\begin{equation}\label{bm81:poly}
 w_V(t,y)\le C \mathcal J_{V,h}(1+|y|/\sqrt h)^N
\end{equation}
Restrict to $h\ge 2^{-n}h_0$ and let $B_n$ be the supremum of $w_V(t,y)/\mathcal J_{V,h}$ for $|y|\le M\sqrt h$. It is finite by the lower bound on $\mathcal J_{V,h}$. Choose the smallest dyadic scale $H=2^jh$ such that $2h\le H$ and $|z|\le M\sqrt H$. For $H\le h_0$, use $w_V(2h,z)\le B_n D^j \mathcal J_{V,h}$; otherwise $w_V\le1\le C h^{-N}\mathcal J_{V,h}$. Since $2^j\le C(1+|z|/\sqrt h)^2$, increasing the constant and exponent gives
\[
 w_V(2h,z)\le C(1+B_n)\mathcal J_{V,h}(1+|z|/\sqrt h)^N
\]
Split $w_V(t,y)$ at time $2h$. For $|y|\le M\sqrt h$, the free upper bound implies that the contribution from $|z|>R\sqrt h$ is at most $(1+B_n)\mathcal J_{V,h}/4$ for large $R$; the contribution from the remaining thin layer $d_{2h}(z)<\delta\sqrt h$ satisfies the same bound for small $\delta$. For the remaining region $F$, apply \eqref{bm81:lower} from each point of $E_h$ to obtain $h^{-d/2}\int_F w_V(2h,z)dz\le C_{R,\delta}\mathcal J_{V,h}$. Thus $B_n\le C_{R,\delta}+(1+B_n)/2$. The required smallness of scales may depend on $R,\delta$. Bound the quotients at the finitely many excluded large scales separately using $\mathcal J_{V,h}>0$ and incorporate them into the constant. Uniform boundedness of $B_n$ and the same scale selection yield \eqref{bm81:poly}.

\emph{A common probability component.}
Suppose $s\le h/8$ and $|x|\le\sqrt h$. By \eqref{bm81:upper} and the thin-layer estimate, at least half the survival mass until time $h$ lies in $|y|\le R\sqrt h$, $d_h(y)\ge\delta\sqrt h$. Connecting this region to $E_{2h}$ gives
$w_V(s,x)\ge c S_{V}(s,x;h-s)\mathcal J_{V,2h}$. Consequently,
\[
 \frac{K_V(s,x;h,y)}{w_V(s,x)}
 \le C h^{-d/2} e^{-c|y|^2/h}/\mathcal J_{V,2h}.
\]
Multiply both sides by $w_V(h,y)$ and use \eqref{bm81:poly} at scale $2h$. Denote the probability measure corresponding to the left-hand side by $\pi_{V,h}^{s,x}$. For any $\epsilon>0$, increasing $R$ and decreasing $\delta$ gives mass at least $1-\epsilon$ under $\pi_{V,h}^{s,x}$ to the deep set $F_h=\{y:|y|\le R\sqrt h,\ d_h(y)\ge\delta\sqrt h\}$. From each point $y$ of this set the conditioned transition satisfies
\[
 K_V(h,y;2h,z)\frac{w_V(2h,z)}{w_V(h,y)}dz
 \ge\eta\frac{\mathbf1_{E_{2h}}(z)w_V(2h,z)dz}{(2h)^{d/2}\mathcal J_{V,2h}}
\]
by \eqref{bm81:lower} and \eqref{bm81:poly}. Here $\eta>0$ depends on $\epsilon$ but is common to all sufficiently small scales.

Apply General Lemma~\ref{bm88:mix}(1) to the survival-conditioned transitions. Let $D_h$ be the total variation distance of the time-$h$ laws for two initial conditions. Before a fixed small time $b$, choose a dyadic time $a<b$ satisfying the requirements for $\epsilon$. If both initial conditions satisfy the starting requirements at $a2^{-n}$, then $D_a\le(1-\eta)^n+\epsilon$, and the common transition from $a$ to $b$ does not increase the distance. Hence the measures are Cauchy in total variation at fixed dyadic time $b$. The weight $w_V(b,\cdot)$ is positive in the box, and the density after removing the weight is bounded by $C_b e^{-c|y|^2/b}$ by the preceding estimate. General Lemma~\ref{bm88:divide} yields convergence in total variation after division, with total mass at least $1$.

\emph{Passage to the actual cross-sections.}
For small $s$ and $v$,
$S_{V}(s,x;v)/w_V(s,x)\le C v^{-N}$. Indeed, iterate \eqref{bm81:dbl} until a fixed small duration; at this time leave half the survival mass in uniformly deep positions and use a common height until $\tau$. Let $r$ be the radius of the fixed ball where box and domain agree, and suppose $|x|<r/2$. The mass of paths remaining in the box up to the first exit from the ball within duration $v$, divided by $w_V(s,x)$, is at most
\[
 C\sum_{j\ge0}(2^{-j-1}v)^{-N}\exp(-c r^2 2^{j/2}/v)
 \le C_r e^{-c' r^2/v}
\]
Indeed, before exit the maximum displacement from the left endpoint exceeds $c_0r2^{-j/4}$ in some band $[s+2^{-j-1}v,s+2^{-j}v]$. Choose the thresholds to sum to less than $r/2$ and use survival until the left endpoint and the free maximum estimate within the band. The latter estimate is obtained by allocating thresholds proportional to $2^{-k/4}$ to adjacent increments at the $k$th dyadic subdivision level and summing $2^k$ Gaussian upper bounds.

Check survival in the box until $b<l$ and in the actual cross-sections thereafter until $u$. At fixed dyadic time $b$, apply the preceding convergence and compose with a common path kernel. The difference from checking survival entirely in the actual cross-sections is bounded by $C_r e^{-c'r^2/b}$, because both events impose the same survival condition until the first exit from the ball. Letting $b\downarrow0$ yields total variation convergence. The same decomposition gives the mass bound for small $u-s$; for larger $u-s$, use survival until a fixed duration. For $b<\tau$, the mass for survival in the box until $b$ is at least $w_V(s,x)$. Thus, at a sufficiently small fixed time $b$, the limiting mass for survival in the actual domain divided by $w_V(s,x)$ is at least $1-C_r e^{-c' r^2/b}>0$. The limiting mass is entirely in the open cross-section, and remains nonzero thereafter by interior polygonal connections from connectedness and relative openness (proof of Lemma~\ref{bm87:tube}) and positivity along tubes.

In particular, taking total mass at $u=r_i$ gives convergence of $w_{G,i}(s,x)/w_V(s,x)$ to a finite positive constant, allowing replacement of the denominator. At an interior endpoint, for each fixed $0<b<T$ the continuity of the interior killed kernel (Corollary~\ref{bm94:continuity}, and \eqref{bm94:revkill} in the reverse direction) and the Gaussian bound give $k_{G,i}(s,x;b,\cdot)\to k_{G,i}(0,o_i;b,\cdot)$ in $L^1(G_i(b))$. Taking $b=r_i$ yields $w_{G,i}(s,x)\to w_{G,i}(0,o_i)>0$ by Lemma~\ref{bm87:tube}. Taking $b<l$ and composing with the surviving path kernel proves \eqref{bm81:mu}, with a nonzero limit by the same positivity. Survival probabilities are at most one, giving the required mass bound. Taking total mass in \eqref{bm81:mu} up to another reference time proves the assertion about the ratio of normalizations.
\end{proof}

\par\smallskip\noindent\refstepcounter{theorem}\label{bm95:glue}\textbf{General Lemma~\thetheorem\quad Joining central-interval laws using endpoint oscillations}\par\nobreak
Let $P_n$ be probability measures on $\mathcal W=C([0,T];\R^d)$. For $0<h<T/2$, when trimming both endpoints or only the left endpoint, respectively, put
\[
 \begin{aligned}
 I_h&=[h,T-h],&
 B_h(\omega)&=\max_{i\in\{-,+\}}\sup_{0\le v\le h}
       |\omega(\vartheta_i(v))-\omega(\vartheta_i(0))|,\\
 I_h&=[h,T],&
 B_h(\omega)&=\sup_{0\le v\le h}|\omega(v)-\omega(0)|
 \end{aligned}
\]
Here $\vartheta_-(v)=v,\ \vartheta_+(v)=T-v$. Write $P_n^{I_h}$ for the restricted path law and suppose it is Cauchy in total variation for every fixed $h$. If, for each $r>0$,
\[
 \lim_{h\downarrow0}\limsup_n P_n(B_h>r)=0
\]
then $P_n$ is tight, converges weakly to some $P$, and $P^{I_h}$ equals the total variation limit on every interval.

Suppose moreover that for some $a,C,c>0,\ N\ge0$ and all sufficiently large $n$,
\[
 \int_{\mathcal W}e^{a\|\omega\|_\infty^2}P_n(d\omega)\le C,\qquad
 P_n(B_h>r)\le C h^{-N}e^{-cr^2/h}
 \quad(0<h<T/2,\ r\ge\sqrt h)
\]
Then, for $1\le p<\infty$,
\begin{equation}\label{bm95:transport}
 \mathsf W_p(P_n,P)^p
 \le C_p\left[
 \{h(1+\log(T/h))\}^{p/2}
 +\|P_n^{I_h}-P^{I_h}\|_{\rm TV}^{1/2}\right].
\end{equation}
Here $C_p$ depends only on $p,T,a,C,c,N$. Hence convergence holds for all finite orders.
\begin{proof}
Let $R_h\omega$ be the constant extension of the restriction to $I_h$.
We have $\|\omega-R_h\omega\|_\infty\le2B_h(\omega)$, and projection of times to $I_h$ does not increase their separation. Hence the modulus of continuity at scale $\delta$ satisfies
\[
 \sup_{|u-v|\le\delta}|\omega(u)-\omega(v)|
 \le4B_h(\omega)+
 \sup_{\substack{u,v\in I_h\\|u-v|\le\delta}}|\omega(u)-\omega(v)|.
\]
The restricted laws on a fixed interval converge in total variation and are thus tight. First choosing $h$ and then $\delta$ small gives the uniform modulus of continuity criterion, handling finitely many initial terms separately. The time-$T/2$ marginals are tight as well, implying tightness of the full path laws. Restriction is continuous, so each subsequential limit has the prescribed total variation limits as restrictions. A countable dense set of interior times determines the path law, proving the assertion.

The two additional bounds transfer to $P$ by lower semicontinuity. Put $d_h=\sqrt{h(1+\log(T/h))}$. For $u\ge1$,
$P_n(B_h>u d_h)\le C h^{-N}e^{-cu^2(1+\log(T/h))}$
so, when $cu^2\ge N$, the right-hand side is at most $CT^{-N}e^{-cu^2}$. Integrating tails yields $\E B_h^p\le C_p d_h^p$ under both laws.
Couple the two restricted laws by using the same path on the common part and independent paths on the remainder. The common part is the smaller of their densities with respect to their sum, and the probability of disagreement is half the total variation norm. Cauchy--Schwarz and the uniform $2p$th moments bound the $p$th moment of the difference of constant extensions from the interval by a multiple of the second term of \eqref{bm95:transport}. Couple each original path with its own constant extension and use the triangle inequality. Finally let $n\to\infty$ at fixed $h$, and then $h\downarrow0$.
\end{proof}

\subsubsection{Weak solutions for general diffusions constructed from the two entrance laws}\label{bm81:weak}

\par\smallskip\noindent\refstepcounter{theorem}\label{bm96:cut}\textbf{Auxiliary Lemma~\thetheorem\quad Criterion using position measures at times approaching the endpoint}\par\nobreak
Fix a direction $i$ and the approach set in Setting~\ref{bm92:input}, and assume only \eqref{bm92:mass}, not \eqref{bm81:mu}. Then \eqref{bm81:mu} is equivalent to existence of a sequence $r_i>b_1>b_2>\cdots\downarrow0$ such that, at every $b=b_j$, the finite measures
\begin{equation}\label{bm96:pos}
 \nu^i_{s,x;b}(dy)=
 \frac{P^i_{s,x}\{X_b\in dy,\ E_G^i(s,b)\}}{w_{G,i}(s,x)}
 \qquad(s<b)
\end{equation}
converge weakly on $\R^d$ independently of the approach within $\mathcal A_{G,i}$. Weak convergence is tested against all bounded continuous functions.
\begin{proof}
For necessity, take the final position of $[b/2,b]$ in \eqref{bm81:mu}. Conversely, fix $0<l<u<T$ and choose $b=b_j<l$. For any approaching sequence with $s<b/4$, denote the approximating measures by $\nu_n$ and the weak limit by $\nu$. Use \eqref{bm92:mass} up to time $b/2$ and the Gaussian upper bound for the free kernel thereafter to obtain
\[
 \nu_n(dy)\le C b^{-N_i-d/2}\mathbf1_{G_i(b)}(y)\,dy .
\]
Testing against nonnegative continuous compactly supported functions gives the same domination for $\nu$. Hence $\nu_n(f)\to\nu(f)$ also for bounded Borel functions $f$: use uniform tightness from weak convergence to exclude the exterior of a large ball, then approximate the function cut off to the ball in $L^1(\R^d)$ with respect to Lebesgue measure by compactly supported continuous functions. Since $b<r_i$, we also have $\nu_n(1)\ge1$.

Write $k_{G,i}$ for the killed density in direction $i$. After the transition from $b$ to $l$, the density
\[
 f_n(z)=\int_{G_i(b)} k_{G,i}(b,y;l,z)\,\nu_n(dy)
\]
converges at each $z\in G_i(l)$ to $f_\infty(z)$ defined using $\nu$. The integrand is bounded because the time difference is positive. Testing against survival probabilities shows convergence of the integrals; applying dominated convergence to $\min(f_n,f_\infty)\to f_\infty$ then yields $L^1$ convergence. The surviving path kernel from $l$ to $u$ does not increase the total variation norm, and by Lemma~\ref{bm87:tube} survival from every interior point has positive probability. Thus the limit is nonzero and \eqref{bm81:mu} follows.
\end{proof}

\paragraph{Scope of the time condition.}
For example, with $G(t)=\{x:x_d>\sqrt{t(T-t)}\}$ the change in wall position is at most $\sqrt{T|t-s|}$. Indeed the limit of the change from the initial time divided by $\sqrt t$ is $\sqrt T$, so the conclusion of \eqref{bm80:little} does not hold. Both endpoints can still be specified on the boundary in this case. In contrast, if only the endpoint cross-section is Lipschitz, the tubes spanning time in \eqref{bm81:lower} cannot be derived by this argument. We also distinguish convergence independent of the approaching sequences, as established here, from uniqueness in law of arbitrary weak solutions.

\subsubsection{Entrance normalized by survival probability and uniqueness in law}\label{bm82:sec}
Theorem~\ref{bm81:main} constructs a weak solution as the limit of conditional laws from interior points. We now identify the law of a solution given only the equation, without specifying an approximating sequence. We need only restart at deterministic times.

\par\smallskip\noindent\refstepcounter{theorem}\label{bm82:restart}\textbf{Auxiliary Lemma~\thetheorem\quad Restart of the joint law on an interior interval}\par\nobreak
For any admissible weak solution in Setting~\ref{bm82:data},
\begin{equation}\label{bm82:restartid}
 \mathbb E\!\left[F(X_{[s,t]},(W_v-W_s)_{s\le v\le t})\mid\mathcal F_s\right]
 =\mathcal K_{G;s,t}F(X_s)\quad\text{a.s.}
\end{equation}
Beyond the assumptions on the original coefficients and the open set, this assertion uses only positivity of $H_G$, continuity of $H_G,\nabla H_G$ in the interior, a spatial upper bound at each interior time, and composition with the survival kernel.
\begin{proof}
Set $D_n=\{(v,y)\in D:d((v,y),D^c)>1/n,\ |y|<n\}$ and
$\tau_n(Z)=t\wedge\inf\{v\ge s:(v,Z_v)\notin D_n\}$.
Let $A_n(Z)=\{(v,Z_v)\in D_n\ (s\le v\le t)\}$. The stopping-time property follows from Auxiliary Lemma~\ref{bm91:density}.
\[
 A_n(Z)=\{\tau_n(Z)=t\}\cap\{(t,Z_t)\in D_n\}
       =\{\min_{s\le v\le t}d((v,Z_v),D_n^c)>0\}
\]
is open in path space. The first condition alone does not exclude exit at time $t$.

\emph{Density on the free solution.}
Fix $(s,x)\in D_n$. For the free solution, with $\tau=\tau_n(Y)$,
\begin{equation}\label{bm82:exp}
 \exp\left\{\int_s^\tau\theta_G(v,Y_v)\cdot dB_v
       -\tfrac12\int_s^\tau|\theta_G(v,Y_v)|^2dv\right\}
 =\frac{H_G(\tau,Y_\tau)}{H_G(s,x)} .
\end{equation}
This is \eqref{bm91:exp} in Auxiliary Lemma~\ref{bm91:density} with $H=H_G$. The kernel composition identity provides the mean-value hypothesis of that lemma.

\emph{Inverse transform of the candidate solution.}
Let $\tau=\tau_n(X)$, let $U_v=\theta_G(v,X_v)$ for $s<v\le\tau$, and put $U_v=0$ otherwise. Since $\overline D_n\subset D$ is compact, $U$ is bounded.
\[
 Z_n=\exp\left\{-\int_s^t U_v\cdot dW_v-\tfrac12\int_s^t|U_v|^2dv\right\},
 \qquad d\mathbb P_n=Z_n\,d\mathbb P .
\]
Since $\mathbb E[Z_n\mid\mathcal F_s]=1$, the two measures agree on $\mathcal F_s$. Under $\mathbb P_n$, $\widehat B_v=W_v-W_s+\int_s^v U_rdr$, $s\le v\le t$, is a Brownian increment process independent of $\mathcal F_s$, and $\sigma U=c_G$ up to the stopping time. Let $Y$ be the solution of the free equation from $X_s$ driven by $\widehat B$. By pathwise uniqueness for the free equation until the minimum of the two exit times, the stopped paths and exit times coincide. Hence $A_n(X)=A_n(Y)$.

Under $\mathbb P_n$,
\[
 Z_n^{-1}=\exp\left\{\int_s^t U_v\cdot d\widehat B_v-\tfrac12\int_s^t|U_v|^2dv\right\}.
\]
Because the paths agree up to stopping, $U$ may equivalently be defined using $Y$. Apply Auxiliary Lemma~\ref{bm91:density} under $\mathbb P_n$ with initial value $X_s$, free solution $Y$, and noise $\widehat B$. The right-hand side is therefore $H_G(t\wedge\tau,Y_{t\wedge\tau})/H_G(s,X_s)$.
On $A_n(X)$ we have $Z_n^{-1}=H_G(t,Y_t)/H_G(s,X_s)$ and $W_v-W_s=B_v^G$ (using $\widehat B$ as the free noise). Let $F_X,F_Y$ denote the values of $F$ in the left-hand side of \eqref{bm82:restartid} and in \eqref{bm82:kernel}, respectively. Agreement of the measures on $\mathcal F_s$ and conditioning of the free solution as in that lemma give
\[
 \begin{aligned}
 \E[\mathbf1_{A_n(X)}F_X\mid\mathcal F_s]
 &=\E_{\mathbb P_n}[Z_n^{-1}\mathbf1_{A_n(X)}F_X\mid\mathcal F_s]\\
 &=\left.\E_{s,x}[\mathbf1_{A_n(Y)}L_{G;s,t}(Y)F_Y]\right|_{x=X_s}.
 \end{aligned}
\]
If the initial point lies outside $D_n$, both sides vanish. The events $A_n(X)$ increase to the whole sample space almost surely, and $A_n(Y)$ increase to $E_G(s,t;Y)$. Apply monotone convergence to nonnegative functions and then take differences. No uniform estimate of the stochastic exponentials in $n$ is needed.
\end{proof}

\begin{prop}[Total variation limit on an interior interval from the initial endpoint]\label{bm82:entry}
In addition to Setting~\ref{bm82:data}, impose the assumptions of Theorem~\ref{bm81:main} and use the functions $H_G,Q_G$ of that theorem. Let $0<l<t<T$. Restrict the limit to the set $\mathcal A_{G,-}$ selected at the initial endpoint. For $0<s<l$, $x\in G(s)$, let $\Pi_{G;s,x}^{l,t}$ be the probability measure obtained from \eqref{bm82:kernel} by keeping only the coordinate path restricted to $[l,t]$. Then
\begin{equation}\label{bm82:tv}
 \lim_{\substack{(s,x)\to(0,a)\\s>0,\ (s,x)\in\mathcal A_{G,-}}}
 \|\Pi_{G;s,x}^{l,t}-Q_G\circ X_{[l,t]}^{-1}\|_{\rm TV}=0 .
\end{equation}
Furthermore, let $\widehat\Pi_{G;s,x}^{l,t}$ be the law of
$(Y_{[l,t]},(B^G_v-B^G_l)_{l\le v\le t})$ under $\mathcal K_{G;s,t}$. Along the same approach,
\begin{equation}\label{bm91:joint}
 \left\|\widehat\Pi_{G;s,x}^{l,t}
 -\int_{G(l)}\mathcal K_{G;l,t}(y,\cdot)
          \frac{H_G(l,y)\alpha_{G,l}(dy)}{Z_G}\right\|_{\rm TV}\longrightarrow0 .
\end{equation}
\end{prop}
\begin{proof}
Take $w_{G,-}$ as in \eqref{bm81:norm}, and assume $s<r_-$. Set
\[
 \alpha_{G;s,x;l}(dy)=\frac{k_G(s,x;l,y)}{w_{G,-}(s,x)}dy .
\]
Projecting \eqref{bm81:mu} to time $l$ (e.g., using $[l/2,l]$), we see that $\alpha_{G;s,x;l}$ converges in total variation to $\alpha_{G,l}$ from Theorem~\ref{bm81:main}. Since $H_G(l,\cdot)$ is bounded, kernel composition gives
\begin{equation}\label{bm82:ratio}
 d_{G;s,x}:=\frac{H_G(s,x)}{w_{G,-}(s,x)}
 =\alpha_{G;s,x;l}(H_G(l,\cdot))
 \longrightarrow \alpha_{G,l}(H_G(l,\cdot))=Z_G>0 .
\end{equation}
At a prescribed terminal endpoint, composition follows by cutting the terminal limiting measure after $t$ and composing nonnegative kernels. At a free terminal endpoint it is simply the decomposition of survival.

For $y\in G(l)$, let $\mathcal K^X_{G;l,t}(y,\cdot)$ be the coordinate path kernel in \eqref{bm82:kernel} starting from time $l$. The Markov property of the free solution at a deterministic time and multiplication of densities yield
\[
 \Pi_{G;s,x}^{l,t}=\int_{G(l)}\mathcal K^X_{G;l,t}(y,\cdot)\,\frac{H_G(l,y)\alpha_{G;s,x;l}(dy)}{d_{G;s,x}},
 \qquad
 Q_G\circ X_{[l,t]}^{-1}=\int_{G(l)}\mathcal K^X_{G;l,t}(y,\cdot)\,\frac{H_G(l,y)\alpha_{G,l}(dy)}{Z_G}.
\]
The latter identity follows from joining the central path kernels in Theorem~\ref{bm81:main}. Composition with probability kernels is a contraction in the total variation norm, so the norm of the difference is bounded above by
\[
 \frac{2\sup_{y\in G(l)}H_G(l,y)}{d_{G;s,x}}\,
       \|\alpha_{G;s,x;l}-\alpha_{G,l}\|_{\rm TV}.
\]
Here $|d_{G;s,x}-Z_G|$ is bounded using the same bounded function. The conclusion follows from \eqref{bm82:ratio}. For the pair, on survival,
\[
 L_{G;s,t}=L_{G;s,l}L_{G;l,t},\qquad
 B^G_v-B^G_l=B_v-B_l-\int_l^v\theta_G(r,Y_r)dr .
\]
Thus conditioning the free solution and noise increments at $l$ only replaces $\mathcal K^X_{G;l,t}$ by $\mathcal K_{G;l,t}$ in the preceding identities, and the bound is unchanged. This concerns increments measured from $B^G_l$.
\end{proof}

\par\smallskip\noindent\refstepcounter{theorem}\label{bm88:germ}\textbf{Auxiliary Lemma~\thetheorem\quad Restricting a path law by visits near the initial endpoint}\par\nobreak
Let $P,Q$ be probability measures on $C([0,T];\R^d)$ with $P(X_0=a)=1$. Suppose that for each $0<l<t<T$ and $0<s<l$, the conditional law under $P$ of $X_{[l,t]}$ given the past at time $s$ is $\Pi^{l,t}_{s,X_s}$. Suppose also that $\Pi^{l,t}_{s,x}$ converges in total variation to the corresponding restriction of $Q$ as $(s,x)\to(0,a)$ in a Borel set $\mathcal A\subset(0,T)\times\R^d$. Set
\[
 \mathcal E(\mathcal A)=\bigcap_{n\ge1}
 \bigcup_{s\in\mathbb Q,\,0<s<T/n}\{(s,X_s)\in\mathcal A\}.
 \quad\text{Then}\quad
 P(\,\cdot\,\cap\mathcal E(\mathcal A))=P(\mathcal E(\mathcal A))Q(\,\cdot\,).
\]
Here $\mathcal E(\mathcal A)$ belongs to $\bigcap_{u>0}\sigma(X_v:0\le v\le u)$, since restricting the intersection to sufficiently large $n$ leaves it unchanged.
\begin{proof}
Write $\mathcal E=\mathcal E(\mathcal A)$. Fix versions of the conditional laws at all rational times; the exceptional sets can be combined into one, since these times are countable. For each $n$, enumerate the rational times $0<s<T/n$ and form increasing finite unions of the visit events. By continuity of probability from below, finitely many times can be selected so that the probability of $\mathcal E$ with no visit at any selected time is at most $1/n$. Arrange these times increasingly and let $\xi_n$ be the first visit time among them, or the last time if there is no visit. Each $\mathcal E\cap\{\xi_n=s\}$ is measurable with respect to the information up to time $s$. For $T/n<l$, summing the conditional expectations at deterministic times, we obtain for any bounded Borel function $\Phi$
\[
 E_P[\mathbf1_{\mathcal E}\Phi(X_{[l,t]})]
 =E_P[\mathbf1_{\mathcal E}\Pi_{\xi_n,X_{\xi_n}}^{l,t}(\Phi)]
 \longrightarrow P(\mathcal E)E_Q[\Phi(X_{[l,t]})].
\]
Indeed, the error on nonvisits is at most $2\|\Phi\|_\infty/n$, whereas the kernel difference multiplied by the visit indicator converges to zero pathwise: on indices with a visit, $\xi_n<T/n$ and $X_{\xi_n}\to a$; otherwise the product is zero. Bounded convergence applies. Neither the selection of a first visit among infinitely many times nor the strong Markov property is needed. Evaluation at interior rational times generates the Borel sets of continuous path space.
\end{proof}

\subsection{A single endpoint cross-section: construction and selection}
\subsubsection{Normalization from a single endpoint cross-section and approach conditions}\label{bm83:sec}
We now require a local graph only in the endpoint cross-section, allowing thin passages or other boundary components to appear shortly thereafter. Since all space-time approaches need not yield the same law, we first specify the permitted approaches.

If the endpoint observation ball satisfies the containment in Corollary~\ref{bm80:actual}, the time-$L^2$ speed condition there gives $M_{G,i}(h)\le\int_{I_i(h)}m_{G,U}^{\min}(r)dr=o(\sqrt h)$ by Cauchy--Schwarz and absolute continuity of the integral of $(m_{G,U}^{\min})^2$. Only comparisons between the endpoint time and each subsequent time are used here; we require no rate of variation between two positive times. This sufficient condition differs from \eqref{bm81:chart}; for example, a plane of height $\sqrt v$ fails to satisfy \eqref{bm83:width}.

Fix a boundary endpoint and its direction, writing $M=M_{G,i}$ and $U_v=G_i(v)$. Let $k_{G,i}(s,x;t,y)$ denote the density for survival in the actual cross-sections in this direction, i.e., $k_{G,-}=k_G$, $k_{G,+}(s,x;t,y)=k_G(T-t,y;T-s,x)\rho_{T-t}(y)/\rho_{T-s}(x)$, and let $\mathcal S_{G,i}(s,x;h)=P^i_{s,x}(E^i_G(s,s+h))$. Write the height near the origin as $D_{G,i}(y)=y_d-g_{G,i}(y')$. Choose a small fixed ball $B(0,4r_0)\Subset B_i$ such that the nearest boundary point lies in the chart. For $C_L=1+L$,
\begin{equation}\label{bm83:strip}
 \begin{aligned}
 |\delta_G(t_i,y)|&\le |D_{G,i}(y)|\le C_L|\delta_G(t_i,y)|,\\
 \{D_{G,i}>C_L M(h)\}&\subset U_v\subset\{D_{G,i}>-C_L M(h)\}\qquad(0\le v\le h)
 \end{aligned}
\end{equation}
holds in this ball. The first line follows from vertical projection and the horizontal displacement at a nearest boundary point. Consequently, integration of $h^{-d/2}\exp(-c|y-x|^2/h)$ over the region $|D_{G,i}|\le b\sqrt h$ in the ball gives an upper bound $Cb$ by its vertical width.

\begin{lem}[Comparison of survival times using the single-cross-section variation width]\label{bm83:double}
At a boundary endpoint in Setting~\ref{bm83:data}, set $C_L=1+L$, $\eta=1/16$, $A_0=4C_L/\eta$, and $K_i=2A_0$. Uniformly for starting points near the endpoint satisfying \eqref{bm83:approach}, and for sufficiently small $h>0$,
\begin{align}
 \mathcal S_{G,i}(s,x;h)&\le C \mathcal S_{G,i}(s,x;2h),\label{bm83:dbl}\\
 k_{G,i}(s,x;s+h,y)&\le C \mathcal S_{G,i}(s,x;h) h^{-d/2}\exp(-c|x-y|^2/h).\label{bm83:gauss}
\end{align}
\end{lem}
\begin{proof}
\emph{Extension from a point of positive height.}
Take $s,h$ separately sufficiently small so that the width is defined up to $2s+4h$ and $4\sqrt h<r_0$; no restriction on $h/s$ is imposed. In the backward direction we use on each interval
\[
 k_{G,+}(v,y;v+l,z)=
 \frac{\rho_{T-v-l}(z)}{\rho_{T-v}(y)}
 k_G(T-v-l,z;T-v,y).
\]
By \eqref{bm94:revkill}, this is an identity for each pair of prescribed points and remains valid when a tube condition is imposed. In a chain of intervals the intermediate density ratios cancel. Hence the backward tube lower bound uses the lower bound for the tube traversed in reverse physical time and the factor $\inf\rho/\sup\rho$; backward and forward survival probabilities themselves are not identified. Fix the following constants $c_0,\nu>0$ before specifying a thin-layer width. Suppose $0<r\le\sqrt h$, $|y|\le r_0$, and $D_{G,i}(y)\ge r$. If the starting time $v$ satisfies
\begin{equation}\label{bm83:room}
 C_L M(v+2w^2)\le\eta w\qquad(r\le w\le\sqrt h),
\end{equation}
then $\mathcal S_{G,i}(v,y;l)\ge c_0(r/\sqrt h)^\nu$ for $h\le l\le2h$.
Indeed, take $w=r,2r,\ldots,2^kr$ with $\sqrt h/2<2^kr\le\sqrt h$, allocating time $w^2/8$ to each stage. At each stage move into the ball of radius $w/(16C_L)$ centered at $y+2w e_d$. The line segment from any point of the preceding ball to any point of this ball has height at least $w/2$: the center segment is vertical and the deviations from it are at most $w/(16C_L)$. The cumulative time through that stage is at most $\sum_{m\ge0}4^{-m}w^2/8=w^2/6$, leaving time in $[5h/6,2h]$ after the last stage. For the remainder, apply \eqref{bm83:room} with $w=\sqrt h$. With, for instance, $\eta=1/16$, a tube of radius $c_L w$ lies inside the domain at every stage. Equal subdivision and the in-ball lower bound from the proof of Lemma~\ref{bm87:tube} give a common positive lower bound on the probability of each stage. On the last stage, arrive in the ball of half the radius. In the full ball the height is at least $2w-w/16>\sqrt h/2$, and it remains inside until the end; integrate the tube lower bound for connecting points of the half-radius ball over the remaining time. The ratio of this time to the radius squared is bounded, permitting the same estimate. In the backward direction, reverse the physical density at the two ends of each tube and use the bounds for the ratio of $\rho$. The claimed bound follows from the number of stages. In particular, $\nu$ is independent of the thin-layer width chosen below.

\emph{Scales immediately after the start.}
Set $u_j=2^{-j}h$, $S_j=\mathcal S_{G,i}(s,x;u_j)$ and $S_*=\mathcal S_{G,i}(s,x;2h)$. A sufficiently small $0<\delta<1$ will be fixed later. Work in a range where $M(z)\le\epsilon\sqrt z$, choosing $\epsilon>0$ small after fixing $\delta$. The estimates below use only this quantitative bound for the relevant times, not the little-$o$ condition itself. Fix $A_0\ge 4C_L/\eta$.
\[
 A_0M(2s)\le\delta\sqrt{u_j}
\]
implies \eqref{bm83:room} with $v=s+u_j$ and $r=\delta\sqrt{u_j}$. Indeed, use monotonicity when $v+2w^2\le2s$; otherwise $v+2w^2\le2u_j+4w^2$, so it suffices that $C_L\epsilon\sqrt{2/\delta^2+4}\le\eta$. Similarly, $C_LM(s+u_j)\le\delta\sqrt{u_j}$. In this case, the mass at time $s+u_j$ for which $|y|\le r_0$ and $D_{G,i}(y)\ge\delta\sqrt{u_j}$ is at most $C\delta^{-\nu}2^{j\nu/2}S_*$, since the continuation probability over the remaining time $2h-u_j\in[h,2h]$ is at least $c_0\delta^\nu2^{-j\nu/2}$. The remaining mass inside the ball is bounded above by $C_1\delta S_{j+1}$, by \eqref{bm83:strip} and the free upper bound from time $s+u_j/2$ onwards.

Conversely, if $A_0M(2s)>\delta\sqrt{u_j}$, take $K_i=2A_0$, $v=s$, $y=x$ and $r=\min(\sqrt h,A_0M(2s))$. If $A_0M(2s)\le\sqrt h$, then $D_{G,i}(x)\ge r$, and \eqref{bm83:room} follows from monotonicity for $s+2w^2\le2s$ and from $s+2w^2<4w^2$ otherwise. Thus $1\le C\delta^{-\nu}2^{j\nu/2}S_*$. If $A_0M(2s)>\sqrt h$, then $s+2h\le2s$: otherwise $s<2h$ and $A_0M(2s)\le2A_0\epsilon\sqrt h$, a contradiction. In this case \eqref{bm83:approach} implies that the ball of radius $\sqrt h/2$ about $x$ lies in the interior throughout $[s,s+2h]$, so $S_*\ge c$. In either case $S_j\le1$ suffices.

\emph{Mass outside the ball.}
Suppose $|x|<r_0/2$. If the position at time $s+u_j$ lies outside the ball, some displacement from $s+u_{j+k+1}$ to $s+u_{j+k}$, $k\ge0$, exceeds $c_2r_0 2^{-k/4}$, where the thresholds sum to less than $r_0/2$. Survival to the beginning of that interval has mass $S_{j+k+1}$; subsequently drop the survival condition. Since the duration is $2^{-j-k-1}h$, the squared threshold divided by this duration yields the exponent below. Combining both cases,
\[
 S_j\le C\delta^{-\nu}2^{j\nu/2}S_*+C_1\delta S_{j+1}
 +C\sum_{k\ge0}e^{-c r_0^2 2^{j+k/2}/h} S_{j+k+1}.
\]
Let $B=\sup_{j\ge0}2^{-j\nu/2}S_j\le1$. Multiply by $2^{-j\nu/2}$ and take the supremum. First choose $C_1\delta 2^{\nu/2}<1/4$, then $\epsilon$ as specified above, and finally $h$ so small that
$C\sum_{k\ge0}2^{(k+1)\nu/2}e^{-c r_0^2 2^{k/2}/h}<1/4$.
It follows that $B\le C\delta^{-\nu}S_*+B/2$, hence $S_0\le B\le 2C\delta^{-\nu}S_*$, proving \eqref{bm83:dbl}. Denote the doubling constant by $C_0\ge1$. For \eqref{bm83:gauss}, apply \eqref{bm99:bound} of Auxiliary Lemma~\ref{bm99:dyad}. No condition \eqref{bm83:approach} is imposed on intermediate points.
\end{proof}

\par\smallskip\noindent\refstepcounter{theorem}\label{bm83:one}\textbf{Auxiliary Lemma~\thetheorem\quad Total variation convergence under the single-cross-section condition}\par\nobreak
At a boundary endpoint under Setting~\ref{bm83:data}, restricted to approaches satisfying \eqref{bm83:approach}, all the conclusions of Auxiliary Lemma~\ref{bm81:one} hold: \eqref{bm81:mu}, nonvanishing, change of reference time, and the mass bound $C(u-s)^{-N}$. At an interior endpoint the same conclusions follow directly from Auxiliary Lemma~\ref{bm81:one}, without a width assumption.
\begin{proof}
Rather than introducing an auxiliary moving box, use $w_{G,i}(s,x)$ from the outset as the survival probability in the actual domain. It is positive at every interior point. Indeed, cover the time interval by finitely many open intervals on each of which there is a common interior ball, and connect the centers of two consecutive balls by a polygonal path in a cross-section at a time in their overlap. Relative openness and compactness ensure that a thin tube about this path persists for a short time. Connect the initial point similarly, then apply the free kernel lower bound in the tube.

\emph{Comparison in the deep interior.}
Fix $R,\delta>0$. For $|y|,|z|\le R\sqrt h$ and $D_{G,i}(y),D_{G,i}(z)\ge\delta\sqrt h$, we have
\[
 k_{G,i}(h,y;2h,z)\ge c_{R,\delta}h^{-d/2}
\]
for sufficiently small $h$. Indeed, ascend from both points to a common vertical coordinate at least $\delta\sqrt h$ above the highest point of the graph along the horizontal segment, then connect horizontally. The maximum of this required coordinate and the coordinates of the two points suffices. The path length is at most $C_{R,\delta}\sqrt h$. By \eqref{bm83:strip} and $C_L M(2h)<\delta\sqrt h/2$, a tube of radius $c_\delta\sqrt h$ lies inside the domain throughout. Use the same in-ball lower bound as in Lemma~\ref{bm83:double}.

Set $E_h=B(2\sqrt h\,e_d,\sqrt h/(4C_L))$ and
$\mathcal J_{G,i,h}=h^{-d/2}\int_{E_h} w_{G,i}(h,y)dy$. On dyadic scales from a sufficiently small fixed $h_0$, the preceding bound from $E_h$ to $E_{2h}$ gives $\mathcal J_{G,i,2h}\le C \mathcal J_{G,i,h}$ and hence $\mathcal J_{G,i,h}\ge c h^N$. Extending $w_{G,i}$ by zero outside its cross-section, for sufficiently small dyadic scales $h=2^{-j}h_0$ we have
\begin{equation}\label{bm83:weight}
 w_{G,i}(t,y)\le C \mathcal J_{G,i,h}(1+|y|/\sqrt h)^N\qquad(0\le t\le h).
\end{equation}
We indicate the modifications to the proof of \eqref{bm81:poly}. Let $B_n$ be the supremum of $w_{G,i}(t,y)/\mathcal J_{G,i,h}$ over $2^{-n}h_0\le h\le h_0$, $|y|\le5\sqrt h$, $0\le t\le h$, with $h$ dyadic as before. Take the smallest $H=2^jh$ such that $2h\le H$ and $|z|\le5\sqrt H$. If $H\le h_0$, use $w_{G,i}(2h,z)\le B_n\mathcal J_{G,i,H}$ and iterate $\mathcal J_{G,i,2h}\le C \mathcal J_{G,i,h}$. If $H>h_0$, use $1$ and the lower bound for $\mathcal J_{G,i,h}$. Since $H/h\le 2(1+|z|/\sqrt h)^2$, increasing the exponent gives
$w_{G,i}(2h,z)\le C(1+B_n)\mathcal J_{G,i,h}(1+|z|/\sqrt h)^N$.
In the integral cut at time $2h$, the contribution of $|z|>R\sqrt h$ is bounded by $(1+B_n)\mathcal J_{G,i,h}/4$ using Gaussian decay. For $z\in U_{2h}$ in the remaining ball with $D_{G,i}(z)<\delta\sqrt h$, we have $|D_{G,i}(z)|\le\delta\sqrt h$ on sufficiently small scales. By \eqref{bm83:strip}, choosing $\delta$ small gives the same bound on this contribution. On the remaining region $F$, for every $y'\in E_h$ the preceding tube gives $k_{G,i}(h,y';2h,z)\ge c h^{-d/2}$, whereas $k_{G,i}(t,y;2h,z)\le C h^{-d/2}$. Multiply by $w_{G,i}(2h,z)$, integrate over $F$ and average over $y'\in E_h$ to bound the contribution by $C_{R,\delta}\mathcal J_{G,i,h}$. On the finitely many excluded large scales, $w_{G,i}\le1$ and $\mathcal J_{G,i,h}>0$ suffice. Thus $B_n\le C_{R,\delta}+(1+B_n)/2$ uniformly in $n$. For arbitrary $y$, choose the smallest dyadic $H\ge h$ with $|y|\le5\sqrt H$. If $H\le h_0$, use the bound for $B_n\mathcal J_{G,i,H}$; otherwise use $w_{G,i}\le1$ and the lower bound on $\mathcal J_{G,i,h}$. As $H/h\le2(1+|y|/\sqrt h)^2$, this proves \eqref{bm83:weight}. No doubling from intermediate points is used.

\emph{Entrance comparison.}
Suppose $s\le h/8$ and $|x|\le\sqrt h$. By \eqref{bm83:gauss} for duration $h-s$, together with \eqref{bm83:strip}, large $R$ and small $\delta$ ensure that
$F_h=\{|y|\le R\sqrt h,\ D_{G,i}(y)\ge\delta\sqrt h\}$
contains at least half the survival mass at time $h$. Connecting this set to $E_{2h}$ gives
\begin{equation}\label{bm83:cancel}
 w_{G,i}(s,x)\ge c \mathcal S_{G,i}(s,x;h-s)\mathcal J_{G,i,2h},\qquad
 \frac{k_{G,i}(s,x;h,y)}{w_{G,i}(s,x)}
 \le C h^{-d/2}e^{-c|y|^2/h}/\mathcal J_{G,i,2h}.
\end{equation}

\emph{Probability normalization at a fixed cut time.}
The preceding comparisons also hold with $r_i$ replaced by any fixed time $b\in(0,T)$. Denote the resulting survival function by $w^b_{G,i}(t,y)=P^i_{t,y}(E_G^i(t,b))$, define it to be $1$ on $U_b$ at $t=b$, and take $2h_0<b$. Use the conditional position distribution
\[
 \pi^b_{s,x;h}(dy)=
 \frac{k_{G,i}(s,x;h,y)w^b_{G,i}(h,y)}{w^b_{G,i}(s,x)}\,dy .
\]
Write $w=w^b_{G,i}$ and $J_h=h^{-d/2}\int_{E_h}w(h,y)\,dy$. Keep the $R,\delta$ used to secure half the mass in \eqref{bm83:cancel} fixed and vary only the subsequent comparison sets. Apply \eqref{bm83:weight} at scale $2h$ and time $h$. The factors $J_{2h}$ cancel, and the density of $\pi^b_{s,x;h}$ is bounded above by
$C h^{-d/2}(1+|y|/\sqrt h)^N e^{-c|y|^2/h}$.
No upper bound for $J_h/J_{2h}$ is assumed.

Given $\epsilon>0$, choose large $R$, then small $\delta$, and then $h$ sufficiently small that $C_L M(2h)<\delta\sqrt h/2$. Every $\pi^b_{s,x;h}$ then assigns at most $\epsilon$ to $F_h^c$. For $y\in F_h$,
\[
 \frac{k_{G,i}(h,y;2h,z)w(2h,z)}{w(h,y)}\,dz
 \ge\eta\,\frac{\mathbf1_{E_{2h}}(z)w(2h,z)}{(2h)^{d/2}J_{2h}}\,dz .
\]
Indeed, the denominator is at most $C_R J_{2h}$, and the tube lower bound applies to the kernel in the numerator. The mass $\eta>0$ on the right may depend on $\epsilon,b$. Consider $n$ consecutive dyadic stages ending at a sufficiently small fixed dyadic time $a<b$, and let $u=2^{-n}a$. If two admissible starting points both satisfy $s\le u/8,\ |x|\le\sqrt u$, General Lemma~\ref{bm88:mix} (1) bounds the supremum-over-sets distance of the distributions at time $a$ by $(1-\eta)^n+\epsilon$. This distance cannot increase under the common survival-conditioned transition from $a$ to $b$. Choosing $\epsilon,a,n$ in that order before approaching the endpoint with both starting points gives
\begin{equation}\label{bm99:pi}
 \pi^b_{s,x;b}(dy)=\frac{k_{G,i}(s,x;b,y)}{w^b_{G,i}(s,x)}\,dy
 \longrightarrow\pi^b_{G,i}(dy)\qquad\text{in total variation}.
\end{equation}
The limit is a probability measure on $U_b$.

\emph{Return to the original normalization.}
Let $b<\min(l,r_i)$, $q_r(y)=P^i_{b,y}(E^i_G(b,r))$ for $b<r\le T$, and
$J_{l,u}(y,\cdot)=P^i_{b,y}(X_{[l,u]}\in\cdot,E_G^i(b,u))$. Writing $\pi=\pi^b_{s,x;b}$, $\pi_*=\pi^b_{G,i}$, the left-hand side of \eqref{bm81:mu} and its limit are respectively
\begin{equation}\label{bm99:restore}
 \frac{\pi J_{l,u}}{\pi(q_{r_i})},\qquad
 \frac{\pi_* J_{l,u}}{\pi_*(q_{r_i})}.
\end{equation}
Indeed, $w_{G,i}(s,x)=w^b_{G,i}(s,x)\pi(q_{r_i})$, and the denominator is the same even when $r_i>u$. Lemma~\ref{bm87:tube} gives $q_T>0$ throughout $U_b$, hence $a_b=\pi_*(q_T)>0$. If $\|\pi-\pi_*\|_{\rm TV}<a_b/2$, the norm of the difference of the two measures is at most
\[
 \left(2/a_b+2/a_b^2\right)\|\pi-\pi_*\|_{\rm TV},
\]
since the mass of $J_{l,u}$ is $q_u\le1$. The limit is nonzero because $\pi_*(q_u)\ge a_b$. Taking a common smaller $b$, a change of reference time scales the limit by the ratio of denominators. Even on an unbounded cross-section, $\inf_{U_b}q_T>0$ is unnecessary.

Write $C_0$ for the doubling constant. Finally, for small fixed $b<r_i$, we have $\mathcal S_{G,i}(s,x;b-s)/w_{G,i}(s,x)\le 2/a_b$. If $u-s<b-s$, let $m=\lceil\log_2((b-s)/(u-s))\rceil$ and apply \eqref{bm83:dbl} $m$ times from the same starting point. The last duration is less than $2(b-s)$; choose $b$ so that doubling is available in this range. The ratio is therefore bounded by $(2/a_b)C_0^m$. For $u\ge b$, use monotonicity. Consequently one can use $N_i=1+\log_2 C_0$ in \eqref{bm92:mass}.
\end{proof}

\subsubsection{Growth as the integration exponent approaches two and entrance selection}\label{bm84:sec}
The squared integral in Theorem~\ref{bm83:unique} was studied with the initial portion removed. We now fix an interval containing the initial time and vary the integration exponent. We first relate these two criteria, then give an example showing that finiteness at each exponent is insufficient.

\par\smallskip\noindent\refstepcounter{theorem}\label{bm84:sum}\textbf{General Lemma~\thetheorem\quad Estimates from cumulative squared integrals}\par\nobreak
Fix $b_0>0$, $h_j=2^{-j}b_0$ and $I_j=[h_{j+1},h_j]$ for $j\ge0$. For a nonnegative measurable function $F$ on the product of the probability space and time, set $e_j=\mathbb E\int_{I_j}F^2dv$. If, for some $\beta\ge1$ and $C<\infty$, $\sum_{j=0}^{n-1}e_j\le C n^\beta$ holds for every integer $n\ge1$, then
\begin{equation}\label{bm84:abel}
 \sup_{1\le q<2}(2-q)^\beta\,\mathbb E\int_0^{b_0} F^q\,dv<\infty .
\end{equation}
\begin{proof}
Set $p=q/2$ and $r=2^{-(1-p)}$. By H\"older's inequality on the product measure and $u^p\le1+u$, the contribution of each interval is at most $(b_0/2)^{1-p}r^j(1+e_j)$. Interchanging nonnegative sums gives
\[
 \sum_{j\ge0}r^je_j=(1-r)\sum_{n\ge1}r^{n-1}\sum_{j=0}^{n-1}e_j
 \le C(1-r)\sum_{n\ge1}r^{n-1}n^\beta\le C_\beta(1-r)^{-\beta}.
\]
The last estimate follows from $r^{n-1}\le e^{-(1-r)(n-1)}$ and comparison with the integral of $(1+x)^\beta e^{-(1-r)x}$ over $[n-1,n]$. Since $1-r$ is bounded above and below by positive constant multiples of $2-q$, the sum of the constant terms satisfies the same bound.
\end{proof}

\subsection{Critical square-root widths}
\subsubsection{Square-root widths for entrance from a single cross-section}\label{bm85:sec}
When the width at an endpoint is comparable to $\sqrt h$, the probability of being close to the boundary at one scale need not be arbitrarily small. We therefore estimate the probability of remaining in a thin layer at many scales.

\par\smallskip\noindent\refstepcounter{theorem}\label{bm89:uniform}\textbf{Auxiliary Lemma~\thetheorem\quad Entrance convergence with varying reference times and observation intervals}\par\nobreak
At each prescribed endpoint, assume \eqref{bm81:mu} and \eqref{bm92:mass} of Setting~\ref{bm92:input} for a reference time $r_i$. Fix the domain, coefficients and prescribed endpoints. Let $0<\tau<T$, and for a reference time $r$ and observation interval $[l,u]$ measured from the endpoint define
\[
 w_{G,i}^{r}(s,x)=P^i_{s,x}(E_G^i(s,r)),\qquad
 \mu^{i,r}_{s,x;l,u}
 =\frac{P^i_{s,x}\{X_{[l,u]}\in\cdot,\ E_G^i(s,u)\}}{w_{G,i}^{r}(s,x)}
\]
Let $\mathcal N_i(\epsilon)$ consist of points satisfying $s\ge0,\ \sqrt s+|x-o_i|<\epsilon,\ x\in G_i(s)$ and the relevant approach condition. Writing $\mu^{i,r}_{G;l,u}$ for the limit at each fixed $r,l,u$, we have
\begin{equation}\label{bm89:uniformtv}
 \lim_{\epsilon\downarrow0}
 \max_i\ \sup_{(s,x)\in\mathcal N_i(\epsilon)}
 \sup_{\substack{\tau\le r<T\\ \tau\le l<u<T}}
 \|\mu^{i,r}_{s,x;l,u}-\mu^{i,r}_{G;l,u}\|_{\rm TV}=0 .
\end{equation}
Moreover, common constants $C,N$ can be chosen for the normalization by the survival mass from near the endpoint, uniformly over $\tau\le r<T$; that is,
\[
 \frac{P^i_{s,x}(E_G^i(s,u))}{w_{G,i}^{r}(s,x)}
 \le C(u-s)^{-N}\qquad(s<u\le T).
\]
\begin{proof}
Fix a direction and set $b=\tau/2$. Project the previously established limit over $[b/2,b]$ for $r=r_i$ onto its terminal position. Write $\xi_{s,x}$ and $\xi$ for the approximating and limiting measures. Then $e_\epsilon=\sup_{\mathcal N_i(\epsilon)}\|\xi_{s,x}-\xi\|_{\rm TV}\to0$; otherwise one could choose an approaching sequence whose error does not converge to zero. The measure $\xi$ is a nonzero finite measure on the open cross-section $G_i(b)$. Put $q_r(y)=P^i_{b,y}(E_G^i(b,r))$; then
\[
 \frac{w_{G,i}^{r}(s,x)}{w_{G,i}^{r_i}(s,x)}
   =\xi_{s,x}(q_r),\qquad
 \sup_{\tau\le r<T}|\xi_{s,x}(q_r)-\xi(q_r)|\le e_\epsilon,\qquad
 \xi(q_r)\ge\xi(q_T)=:a_i>0 .
\]
The last inequality follows by using Lemma~\ref{bm87:tube} to connect to a ball in the open cross-section at time $T$. In the reverse direction use the same tube in physical time and multiply its density by the positive bounded ratio in \eqref{bm94:revkill}, with $\rho_0=1$ at the final reverse time. Let $J_{l,u}$ be the path kernel, of mass at most one, imposing survival from $b$ to $u$ and then restricting the paths to $[l,u]$. By the Markov property the approximating and limiting measures are $\xi_{s,x}J_{l,u}/\xi_{s,x}(q_r)$ and $\xi J_{l,u}/\xi(q_r)$, respectively. Even when $r>u$, the denominator is a scalar at the initial point. If $e_\epsilon<a_i/2$, the norm of the difference is bounded by
\[
 \left(2/a_i+2\|\xi\|_{\rm TV}/a_i^2\right)e_\epsilon
\]
The same comparison of denominators applies to \eqref{bm92:mass}. When $u=T$, monotonicity allows us to use the estimate up to $(s+T)/2$. There are at most two directions.
\end{proof}

\paragraph{Reference times and bridge laws.}
If the reference time at each endpoint changes from $r_i$ to $r'_i\in[\tau,T)$, the preceding proof shows that the limiting connecting mass $Z_G$ is divided by $\xi(q_{r'_i})$ for each prescribed endpoint. Since $a_i\le\xi(q_{r'_i})\le\|\xi\|_{\rm TV}$, the new mass remains uniformly positive. These factors cancel on normalization to probability, leaving the law in Corollary~\ref{bm95:joint} unchanged. The conversion of the reverse measure to physical time is discussed in Section~\ref{sec:proofs}.

\subsubsection{Two criteria selecting the constructed law at small square-root widths}\label{bm86:selection}
Reduce the upper bound on the constant at the initial endpoint of Theorem~\ref{bm85:small}, if necessary. We use the depth relative to the initial cross-section and the growth rate of the squared conditioning-drift integral.

\par\smallskip\noindent\refstepcounter{theorem}\label{bm98:cost}\textbf{Auxiliary Lemma~\thetheorem\quad Values of the future function and the squared conditioning-drift integral}\par\nobreak
Under the assumptions of Auxiliary Lemma~\ref{bm82:restart}, let $P$ be the coordinate law of any admissible weak solution. For $0<b_0<T$, let $h_j=2^{-j}b_0$ ($j\ge1$), $U=\sup_{x\in G(b_0)}H_G(b_0,x)$, and write
$D_{G,j},V_{G,j}$ as in \eqref{bm98:costdef}.
The three factors of the integrand are evaluated at the same point. We do not assume $D_{G,j}$ is nonnegative. Almost surely under $P$,
\begin{equation}\label{bm98:compare}
 D_{G,j}=\tfrac12 V_{G,j}+o(j+V_{G,j}) .
\end{equation}
Consequently the upper and lower limits of $D_{G,j}/(j\log2)$ equal the corresponding limits of $V_{G,j}/(2j\log2)$ (allowing $+\infty$).
\begin{proof}
Fix a weak realization and set $\theta_G=\sigma^\top\nabla\log H_G$.
Then $|\theta_G|^2=c_G^\top A^{-1}c_G$. Between $h_j$ and $b_0$, use the inverse transformation from the proof of Auxiliary Lemma~\ref{bm82:restart}. On $A_n(X)$ in that proof, the inverse density $Z_n^{-1}$ equals $H_G(b_0,X_{b_0})/H_G(h_j,X_{h_j})$. The measures before and after transformation are equivalent for each $n$, and the sets $A_n(X)$ exhaust a set of probability one. Thus under the original probability measure, simultaneously for all $j$,
\[
 D_{G,j}=\log\frac{U}{H_G(b_0,X_{b_0})}
 +M_j+\tfrac12 V_{G,j},\qquad
 M_j=\int_{h_j}^{b_0}\theta_G(v,X_v)\cdot dW_v .
\]
The constant term is finite pathwise. We do not need to regard $M_j$ as a martingale in $j$. For the nonnegative stochastic exponentials on the respective intervals,
$\E\exp(\pm\epsilon M_j-\epsilon^2 V_{G,j}/2)\le1$, so
\[
 \mathbb P\{|M_j|>\epsilon(j+V_{G,j})\}\le 2e^{-\epsilon^2j}.
\]
Apply the Borel--Cantelli lemma for $\epsilon=1/n$ ($n\ge1$). The resulting \eqref{bm98:compare} involves only the coordinate process. To compare upper and lower limits, sandwich $D_{G,j}$ between $(1/2\pm\epsilon)V_{G,j}\pm\epsilon j$ and let $\epsilon\downarrow0$.
\end{proof}

\section{Proofs of the main results}\label{sec:proofs}
The proofs below use the preceding auxiliary lemmas and the general facts in the appendix. No example or counterexample is needed in these proofs.
\subsection{Common local graphs: existence and uniqueness in law}
\begin{proof}[Proof of Theorem~\ref{bm81:main}]
For an interior endpoint or one satisfying the common graph assumption, Auxiliary Lemma~\ref{bm81:one} supplies both \eqref{bm81:mu} and \eqref{bm92:mass}. In the more general case these two properties are assumed (or the first is obtained by Auxiliary Lemma~\ref{bm96:cut}). The remainder of the proof uses these properties, not the graph representation.
\emph{Rows and columns.}
For fixed $0<u<v<T$ and sufficiently large $n$, put
\[
 \alpha_{G,n,u}(dx)=k_G(s_n,x_n;u,x)dx/w_{G,n}^-,
 \qquad \beta_{G,n,v}(dy)=k_G(v,y;t_n,y_n)dy/w_{G,n}^+
\]
Use the column only for a fixed terminal endpoint. The row is the projection of \eqref{bm81:mu} onto the final position, while the column is the analogous backward projection multiplied by $\rho_{t_n}(y_n)/\rho_v(y)$. Indeed, taking total mass in \eqref{bm94:revkill} and identifying the backward final position via \eqref{bm94:integrate} gives
\begin{equation}\label{bm94:col}
 \beta_{G,n,v}(dy)=
 \frac{\rho_{t_n}(y_n)}{\rho_v(y)}
 \frac{P^+_{T-t_n,y_n}\{X_{T-v}\in dy,\ E^+_G(T-t_n,T-v)\}}{w_{G,n}^+}.
\end{equation}
The return from the backward direction to physical time requires the reciprocal of the factor in \eqref{bm94:revkill}. The function $\rho$ is uniformly bounded above and bounded away from zero; continuity of the free density and the Gaussian upper bound give $\rho_{t_n}(y_n)\to\rho_T(e)$. Thus both measures converge in total variation to nonzero finite measures $\alpha_{G,u},\beta_{G,v}$. Since $s_n<u/2$ and $T-t_n<(T-v)/2$ can be arranged separately at each time of taking a limit, we obtain
\begin{equation}\label{bm81:mass}
 \|\alpha_{G,u}\|\le C u^{-N},\qquad \|\beta_{G,v}\|\le C(T-v)^{-N}.
\end{equation}
There is no need to use the same $n$ for all times before taking the limits.

Fix the row ahead of the observed time interval and the column after it, and compose each with a killed kernel. The time differences have a positive lower bound, so the kernels are uniformly bounded, giving the uniform convergence in \eqref{bm81:poles}. Positivity follows from interior tubes. Changing the cut times gives $\alpha_{G,u}(dx)=R_{G,a}(u,x)dx$ and $\beta_{G,v}(dy)=H_{G,e}(v,y)dy$ (first integrate over bounded sets and then enlarge them). The normalized joining mass is the total mass of $\alpha_{G,n,u}(dx) k_G(u,x;v,y)\beta_{G,n,v}(dy)$ for a fixed terminal endpoint and $\alpha_{G,n,u}(H_{G,\star}(u,\cdot))$ otherwise. Kernel composition and total variation convergence yield \eqref{bm81:Z}. For fixed terminal endpoints, retain the central path by using \eqref{bm94:join} twice, at $u$ and $v$. After restriction to $[u,v]$, the normalized path measure before rescaling to a probability is
\[
 \iint J_G(u,x;v,y;\cdot)\,\alpha_{G,n,u}(dx)\beta_{G,n,v}(dy)
\]
The total mass of this kernel is bounded by $C(v-u)^{-d/2}$, and General Lemma~\ref{bm68:pair} gives convergence in total variation on the central interval after rescaling. At a free terminal time, compose $\alpha_{G,n,u}$ with the path kernel until $T$ of mass at most $1$, by \eqref{bm94:integrate}. Approaching a boundary endpoint does not presuppose uniformity of the interior ball radius in Corollary~\ref{bm94:continuity}.

\emph{Remaining weights as seen from an endpoint.}
Let $Q_{G,n}$ be the approximating laws and $Z_{G,n}$ the prelimit quantity in \eqref{bm81:Z}. Put the starting time and position measured from each endpoint equal to
$(a_{-,n},z_{-,n})=(s_n,x_n)$, and additionally, for a fixed terminal endpoint,
$(a_{+,n},z_{+,n})=(T-t_n,y_n)$. Let $a_{i,n}<q\le T/2$ and consider an event $F$ over $[a_{i,n},q]$ in the time measured from that endpoint. Under $Q_{G,n}$ the path is read as $X_{\vartheta_i(\cdot)}$. By \eqref{bm94:join}, \eqref{bm94:revkill} and \eqref{bm94:integrate},
\begin{equation}\label{bm95:prefix}
 Q_{G,n}(F)=\frac{\E^i_{a_{i,n},z_{i,n}}
 [\mathbf1_F\mathbf1_{E_G^i(a_{i,n},q)}\,L^i_{G,n}(q,X_q)]}
 {Z_{G,n}w_{G,n}^i},
\end{equation}
Here $w_{G,n}^i$ is the survival probability for that endpoint. For a fixed terminal endpoint,
\[
 L^-_{G,n}(q,z)=\frac{k_G(q,z;t_n,y_n)}{w_{G,n}^+},
 \qquad
 L^+_{G,n}(q,z)=\frac{\rho_{t_n}(y_n)}{\rho_{T-q}(z)}
                 \frac{k_G(s_n,x_n;T-q,z)}{w_{G,n}^-}
\]
The ratio in the second formula has the same direction as in \eqref{bm94:col}, because the path kernel over physical time $[T-q,t_n]$ is reversed. For a free terminal time use only $i=-$, with $L^-_{G,n}(q,z)=H_{G,\star}(q,z)\le1$, and \eqref{bm95:prefix} is valid up to $q=T$ (the weight is $1$ at an interior point at $T$).

For a fixed terminal endpoint, cut the forward direction at physical time $3T/4$ and the backward direction at $T/4$. Since the remaining free kernel has time difference at least $T/4$, for sufficiently large $n$,
\[
 \sup_{q,z} L^-_{G,n}(q,z)\le C_T\|\beta_{G,n,3T/4}\|,
 \qquad
 \sup_{q,z} L^+_{G,n}(q,z)\le C_T\|\alpha_{G,n,T/4}\|.
\]
where the suprema run over the indicated $q$ and corresponding interior positions. The right-hand sides are bounded by total variation convergence at each fixed time, and $Z_{G,n}\ge Z_G/2$ also holds. The two cuts permit the same estimate up to time $T/2$ measured from either endpoint.

\emph{Oscillations for varying starting times.}
Take $0<h\le T/2$ for a fixed terminal endpoint and $0<h\le T$ from the initial endpoint for a free terminal time.
Set $B_{i,h}=\sup_{0\le v\le h}|X_{\vartheta_i(v)}-X_{\vartheta_i(0)}|$. When $a_{i,n}\ge h$, constant extension gives $B_{i,h}=0$. Otherwise put $a=a_{i,n}$, $l=h-a$, $d_j=2^{-j-1}l$ and consider the maximum displacement from the left endpoint on $[a+d_j,a+2d_j]$.
With $r_j=(1-2^{-1/4})r2^{-j/4}$ we have $\sum_{j\ge0}r_j=r$. By continuity, $B_{i,h}>r$ requires a displacement exceeding $r_j$ on some band. Set $q=a+2d_j$ in \eqref{bm95:prefix} and omit the survival condition after its left endpoint. Use \eqref{bm92:mass} until that endpoint, and thereafter the Markov property of the free law at a deterministic time and \eqref{bm94:max}. If $r_j<\sqrt{d_j}$, increasing the previous constant gives $1\le C e^{-cr_j^2/d_j}$. Consequently, for $r\ge\sqrt h$,
\begin{equation}\label{bm95:osc}
 \begin{aligned}
 Q_{G,n}(B_{i,h}>r)
 &\le C l^{-N_i}\sum_{j\ge0}2^{jN_i}
                   \exp(-c2^{j/2}r^2/l)\\
 &\le C' h^{-N_i}\exp(-c'r^2/h).
 \end{aligned}
\end{equation}
Indeed $r^2/l\ge h/l\ge1$, so part of the exponential absorbs the series and part absorbs $(h/l)^{N_i}$. Neither doubling nor an approach condition is imposed on the position at the left endpoint of a band.

\emph{Passage to the closed time interval.}
Use \eqref{bm95:osc} with $h=T/2$ from both ends for a fixed terminal endpoint or with $h=T$ from the initial end for a free terminal time. Since the sequences of specified positions are bounded, for some $\gamma>0$ and sufficiently large $n_0$,
\begin{equation}\label{bm95:exp}
 \sup_{n\ge n_0}\E_{Q_{G,n}}\exp(\gamma\|X\|_\infty^2)<\infty .
\end{equation}
General Lemma~\ref{bm95:glue} therefore applies, trimming both endpoints in the fixed case and only the left endpoint in the free case. Call the limit $Q_G$. Continuity of evaluation at each specified endpoint shows that $Q_G$ reaches those endpoints. The limit on each fixed central interval is the path measure already obtained after rescaling to a probability, and remains in the interior at all times of that interval simultaneously. Take an intersection along a countable sequence $h\downarrow0$ to obtain the desired simultaneous survival. The positive factors induced at the endpoints by changing the reference times cancel on rescaling to a probability.

\emph{The weak equation.}
We verify the hypotheses of Corollary~\ref{bm87:stop}. Let $0<u<v<T$. For a fixed terminal endpoint, fix $v<r<T$; for $t\le v$ we have
\[
 H_G(t,x)=\int_{G(r)} k_G(t,x;r,y)\,\beta_{G,r}(dy)
 \qquad (0<t\le v)
\]
For a free terminal time use $r=T$ and terminal value $1$. Kernel composition therefore represents $H_G(u,\cdot)$ as the integral of $H_G(v,\cdot)$ against the killed kernel. By Auxiliary Lemma~\ref{bm68:grad}, $H_G,\nabla_x H_G$ are continuous in the interior. Taking $r=(v+T)/2$ for a fixed terminal endpoint and using \eqref{bm81:mass} yields
\[
 U_{G,v}\le C(r-v)^{-d/2}\|\beta_{G,r}\|
 \le C'(T-v)^{-N-d/2},\qquad
 \|\alpha_{G,u}\|\le Cu^{-N}.
\]
For a free terminal time $U_{G,v}\le1$.

Cutting the central path kernel at $u,v$ gives the law $H_G(u,x)\alpha_{G,u}(dx)/Z_G$ of $X_u$, and surviving paths after $u$ are multiplied by $H_G(v,X_v)$. Their mass is $H_G(u,X_u)$, yielding \eqref{bm76:law}. The central interval can start before any finite collection of positive past times, and $X_0=a$ is constant. The monotone class theorem thus allows conditioning on the entire past. Applying that corollary yields (iii). At an interior initial endpoint, short-time survival from near the endpoint to a fixed interior ball and interior tubes from there to $r_-$ give a positive lower bound for $w_{G,-}$. Thus $\|\alpha_{G,u}\|$ is uniformly bounded, and for a free terminal time the quadratic estimate of the same corollary applies.
\end{proof}

\begin{proof}[Proof of Corollary~\ref{bm95:joint}]
Fix $h$ and put $b=h/2$. For sufficiently large $n,m$ we have $s_n<b<T-b<t_m$.
\[
 e^-_{n,h}=\|\alpha_{G,n,b}-\alpha_{G,b}\|_{\rm TV},\qquad
 e^+_{m,h}=\|\beta_{G,m,T-b}-\beta_{G,T-b}\|_{\rm TV}
\]
Apply General Lemma~\ref{bm68:pair} to $J_G(b,x;T-b,y;\cdot)$. Both sequences of masses are bounded, and the normalized joining mass has error at most $C_h(e^-_{n,h}+e^+_{m,h})$. Hence the denominator is at least $Z_G/2$ for all sufficiently large $n,m$. After rescaling to a probability and restricting to $I_h$ the total variation error has the same bound with a different constant.

The endpoint estimates require a lower bound on the denominator independent of $h$. To obtain it, compare the preceding joining masses once with $h=T/4$. By kernel composition the joining mass does not depend on the cut times, so this lower bound and boundedness of the position measures at $T/4,3T/4$ give \eqref{bm95:osc} and \eqref{bm95:exp} uniformly in both indices. Applying the proof of \eqref{bm95:transport} to $Q_{G,n,m},Q_G$ yields
\[
 \mathsf W_p(Q_{G,n,m},Q_G)^p
 \le C_p\{h(1+\log(T/h))\}^{p/2}
       +C_{p,h}(e^-_{n,h}+e^+_{m,h})^{1/2}.
\]
For fixed $h$, let the lower bound on both indices tend to infinity and then let $h\downarrow0$. Neither uniformity in $h$ of the constant in the second term nor comparison of the endpoint approach rates is required.
\end{proof}

\begin{proof}[Proof of Corollary~\ref{bm93:column}]
Fix $r<T$ after the latest time in $K$, with $t_n>r$. Total variation convergence of the columns in the proof of Theorem~\ref{bm81:main} and kernel composition yield
\[
 H_{G,n}=U_{\beta_{G,n,r}},\qquad H_G=U_{\beta_{G,r}}
 \quad\text{on }K .
\]
Both equalities also hold in a neighborhood of $K$. Since $\beta_{G,n,r}\to\beta_{G,r}$ in total variation and $\min_K H_G>0$, the gradient and logarithmic gradient conclusions of Auxiliary Lemma~\ref{bm68:grad} directly give \eqref{bm93:columnlimit}.
\end{proof}

The quantity $w_{G,n}^+$ is independent of the initial point. Hence $A\nabla_x\log k_G(\cdot,\cdot;t_n,y_n)$ also converges locally uniformly to $c_G$. Since $A$ is Borel in time, we do not assert time-continuity of this product. We do not differentiate the terminal variable; for integrals up to the endpoints we continue to use \eqref{bm76:energy}.

\begin{proof}[Proof of Theorem~\ref{bm82:unique}]
Existence follows from Theorem~\ref{bm81:main}. Fix any candidate and let $0<l<t<T$, $s_j\downarrow0$, $s_j<l$. For a bounded Borel function $\Phi$ and $A_0\in\mathcal F_{0+}$, \eqref{bm82:restartid} gives
\[
 \mathbb E[\mathbf1_{A_0}\Phi(X_{[l,t]})]
 =\mathbb E[\mathbf1_{A_0}\Pi_{G;s_j,X_{s_j}}^{l,t}(\Phi)] .
\]
For almost every path, $X_{s_j}\in G(s_j)$ and $X_{s_j}\to a$. Since \eqref{bm82:tv} holds for all space-time approaches, bounded convergence shows that the right-hand side converges to
$\mathbb P(A_0)\mathbb E_{Q_G}[\Phi(X_{[l,t]})]$.
In particular, taking $A_0=\Omega$ determines the law on every closed central interval. Evaluations at a countable dense set of interior times generate the Borel sets of continuous path space, yielding equality of laws including both endpoints and the asserted independence.

The same argument, with $\Phi$ a bounded Borel function of $X_{[l,t]}$ and $(W_v-W_l)_{l\le v\le t}$, uses \eqref{bm91:joint} to identify the law of this pair as the integral in that identity and to establish independence of $\mathcal F_{0+}$. Fix finitely many interior times and let $l\downarrow0$ in intervals $[l,t]$ containing them. Since $W_l\to0$, passage to the limit for bounded continuous functions multiplied by $\mathbf1_{A_0}$ yields equality of the finite-dimensional distributions including the original noise, and independence. The endpoints are determined by continuity. Even when the coordinate law alone is determined by other means, \eqref{bm82:restartid} at time $l$ gives the joint law on interior intervals as $\int\mathcal K_{G;l,t}(y,\cdot)\mathcal L(X_l)(dy)$; the same limiting argument gives uniqueness of the pair. There is no need to reconstruct $W$ from $X$ when $m>d$.
\end{proof}
\paragraph{Use of the assumptions.}
Under the uniqueness assumptions of Theorem~\ref{bm82:unique}, the expected $q$th-power integral estimate of Theorem~\ref{bm81:main} carries over to every admissible candidate by equality in law. Even when the square integral diverges at the prescribed terminal endpoint, the inverse transform is only applied on stopped interior intervals. Initial-endpoint identification uses the forward direction in \eqref{bm81:mu} and \eqref{bm82:ratio}; the common graph at the terminal endpoint was used in obtaining the future function and the constructed law. At an interior initial point, the common interior ball argument suffices. Theorem~\ref{bm82:unique} makes no claim of pathwise uniqueness for two solutions driven by the same Brownian motion.

\subsection{A single endpoint cross-section: construction and selection}
\begin{proof}[Proof of Theorem~\ref{bm83:exist}]
At an endpoint with the single-cross-section condition, let $\mathcal A_{G,i}$ be the interior points satisfying \eqref{bm83:approach}; since $M_{G,i}(0)=0$, all fixed-time interior points belong to this set. Auxiliary Lemma~\ref{bm83:one} yields \eqref{bm81:mu} and \eqref{bm92:mass}. At an interior endpoint or one satisfying the common graph condition, use Auxiliary Lemma~\ref{bm81:one} and apply Theorem~\ref{bm81:main}.
\end{proof}

\begin{proof}[Proof of Theorem~\ref{bm83:unique}]
The labels (i), (ii), and (iii) below are as in the enumeration. To obtain (ii) from (i), fix the right endpoint of \eqref{bm76:energy} at $b_0$, and use $|c_G|^2\le\Lambda|\theta_G|^2$ and \eqref{bm81:mass}.

If (ii) holds, set $h_j=2^{-j}b_0$. The sum of the expected square integrals over the first $n$ intervals $[h_j/2,h_j]$, $0\le j<n$, is at most $C(1+n\log2)$. Thus infinitely many such intervals have an expectation bounded by a common constant. Along this sequence, Cauchy--Schwarz bounds the expected left-hand side of \eqref{bm83:test} by $C'M(2h)/\sqrt h\to0$. We need not apply a separate logarithmic upper bound on each interval.

\emph{Entrance for (iii) $\Rightarrow$ (i).}
Fix $0<l<t<T$. Proposition~\ref{bm82:entry} gives \eqref{bm82:tv} along \eqref{bm83:approach}. It cannot be assumed to extend to unrestricted approaches. We detect a visit using a finite grid.

Fix $K>K_-$, put $r=K(M(2h)+h)$, $n=\lfloor h/(2r^2)\rfloor$, and $t_j=h/2+jr^2$, $0\le j\le n$. Since $r=o(\sqrt h)$, $n\to\infty$ and $nr\sim h/(2r)$. We show that, on an event whose probability tends to $1$, some grid point satisfies
\begin{equation}\label{bm83:grid}
 \delta_G(0,X_{t_j})\ge r.
\end{equation}
To verify the frozen-increment calculation at this scale, set, in coordinates at the initial endpoint,
$Y_j=\int_{t_j}^{t_{j+1}}\sigma(v,a)dW_v$.
The $Y_j/r$ are independent centered Gaussian vectors with covariance matrices between $\lambda I_d$ and $\Lambda I_d$. For any fixed $A>0$, the probability that $|Y'_j|\le r$ and $Y_j^d>Ar$ is bounded below by a common positive constant. Since the variance of the sum of the indicators is at most $n$, with high probability a fixed positive fraction of intervals have this property. On the other hand,
\[
 \frac1{nr}\sum_{j<n}\mathbb E\left|
 \int_{t_j}^{t_{j+1}}(\sigma(v,X_v)-\sigma(v,a))dW_v\right|
 \le C\left(\mathbb E\left[1\wedge\sup_{v\le h}|X_v-a|^2\right]\right)^{1/2}\to0
\]
by It\^o isometry and bounded Lipschitz continuity. The absolute drift integral divided by $nr$ tends to zero in probability: $(nr)^{-1}\sim 2K(M(2h)/h+1)$, so \eqref{bm83:test} controls the first term and absolute integrability the second. The ordinary drift contributes $O(r)$. Hence the fraction of intervals on which the increment differs from $Y_j$ by at least $r$ tends to zero in probability.

By continuity, the probability that all grid points lie in the small ball at the initial endpoint tends to $1$. If no grid point satisfies \eqref{bm83:grid}, then $-M(h)<\delta_G(0,X_{t_j})<r$ at every grid point, so $|D_{G,-}(X_{t_j})|\le C_L r$. On an interval with a large vertical increment as above and error less than $r$, the horizontal displacement is at most $2r$ while the vertical displacement exceeds $(A-1)r$. Taking $A>1+2L+2C_L$ yields a contradiction. This establishes the visit in \eqref{bm83:grid}.

At the visiting time $s$, we have $r>K_- M(2s)$ and hence the space-time point lies in
$\mathcal A_G=\{(s,x)\in\mathcal D_G:0<s<T/2,\ \delta_G(0,x)>K_-M_{G,-}(2s)\}$.
Path continuity and monotonicity of $M$ ensure that the condition persists at sufficiently close rational times from the left. For each $n$, the probability of a visit by $h<T/n$ can be made arbitrarily close to $1$, and thus $P(\mathcal E(\mathcal A_G))=1$. Auxiliary Lemma~\ref{bm88:germ} yields (i).

Once the coordinate law is identified, \eqref{bm82:restartid} at deterministic time $l$ determines the interior joint law with noise increments from $l$. Letting $l\downarrow0$ yields joint uniqueness as at the end of the proof of Theorem~\ref{bm82:unique}. If $M(h)=O(h)$, absolute integrability alone yields (iii). At an interior initial point or one satisfying the common graph condition, \eqref{bm82:tv} holds for unrestricted approaches, so Theorem~\ref{bm82:unique} applies.
\end{proof}

\begin{proof}[Proof of Corollary~\ref{bm88:split}]
The variation width is measurable by monotonicity. Under $Q_G$, condition (iii) of Theorem~\ref{bm83:unique} holds, and the probability of a time $s\le h$ satisfying \eqref{bm83:grid} tends to $1$ along the corresponding sequence. At this time $\delta_G(0,X_s)\ge r>K_-M_{G,-}(2s)$. Continuity of the path and monotonicity of the width preserve the strict inequality at nearby rational times from the left. Thus for each $n$, the probability of a visit before $T/n$ equals $1$. For any $P$, Auxiliary Lemma~\ref{bm88:germ} applies by \eqref{bm82:restartid} and \eqref{bm82:tv} restricted to \eqref{bm83:approach}. The remaining measure is mutually singular with $Q_G$, yielding equality for the distance.
\end{proof}

\begin{proof}[Proof of Theorem~\ref{bm84:select}]
Under (i), take $s=h_n$ in \eqref{bm83:log} and apply General Lemma~\ref{bm84:sum} with $\beta=1$ to obtain (ii). Consequently (iii) and \eqref{bm84:quadratic} follow as well.

Conversely, suppose $P\ne Q_G$. By Theorem~\ref{bm83:unique}, no sequence satisfies \eqref{bm83:test}. Hence for some $\epsilon,\eta>0$ and every sufficiently large $j$,
\[
 P\left\{\frac{a_j}{\sqrt{h_j}}\int_{I_j}|c_G(v,X_v)|dv>\epsilon\right\}\ge\eta .
\]
Indeed, otherwise taking both the threshold and the probability bound to be $1/k$ and choosing successively larger indices would give convergence in probability along a subsequence. In particular, these $a_j$ are positive. H\"older's inequality in time on the above event yields
\begin{equation}\label{bm84:lower}
 \mathbb E_P\int_{I_j}|c_G(v,X_v)|^q\,dv
 \ge\eta\,2^{q-1}\epsilon^q h_j^{1-q/2}a_j^{-q}
 \qquad(1\le q<2).
\end{equation}
Take $n=\lfloor(2-q)^{-1}\rfloor$. For $n\le j<2n$, the quantities $h_j^{1-q/2}$ have a positive lower bound independent of $q$. Thus, for $q$ sufficiently close to two,
\[
 J_{G,P}(q;b_0)\ge c\sum_{j=n}^{2n-1}a_j^{-q}
 \ge cn\left(\frac1n\sum_{j=n}^{2n-1}a_j^2\right)^{-q/2}.
\]
The last estimate uses convexity of $u\mapsto u^{-q/2}$. Since $a_j\to0$, we obtain $(2-q)J_{G,P}(q;b_0)\to\infty$. If the sum of squares is finite, then $A_n=\sum_{j=n}^{2n-1}a_j^2\to0$ and
\[
 (2-q)^2 J_{G,P}(q;b_0)\ge c' n^{q/2-1} A_n^{-q/2}\longrightarrow\infty .
\]
Here we used $(2-q)\log n\to0$. This proves all converse implications.
\end{proof}
\paragraph{The terminal endpoint.}
The upper integration limit in the $q<2$ integrals of Theorem~\ref{bm84:select} may be replaced by $T$. For a fixed terminal endpoint the squared integral with upper limit $T$ diverges by Theorem~\ref{bm81:main}(iii). Sufficiency follows from nonnegativity. For necessity, under $P=Q_G$ take $b_0$ and $T-s$ as the left and right endpoints in \eqref{bm76:energy}. By \eqref{bm81:mass} in the proof of Theorem~\ref{bm81:main} and the upper bound on the future function, the right-hand side is at most $C(1+\log((T-b_0)/s))$. Apply General Lemma~\ref{bm84:sum} to the time-reversed integral.

\subsection{Critical square-root widths}
The quantitative and pathwise refinements for sub-square-root widths are proved here as well, since they use the critical-width estimates.
\begin{proof}[Proof of Theorem~\ref{bm85:small}]
\emph{Constants common to both directions.}
At each endpoint use the notation of Setting~\ref{bm83:data}, and let $L$ be a common upper bound on the spatial Lipschitz constants of the charts. Use the constants $0<a_0\le1\le A_0'$ in \eqref{bm89:gauss}. Integrating the forward two-sided bounds in space gives uniform positive upper and lower bounds for $\rho$, and the reverse estimates have the same form. We call any constant determined by $d,L,a_0,A_0'$ alone a common constant. In particular, the lower bound for a tube whose length, speed and interior clearance are fixed at the parabolic scale, obtained from \eqref{bm94:max} and the proof of Lemma~\ref{bm87:tube}, has common constants. No reverse stochastic differential equation is assumed.

\emph{Fixing the doubling constant first.}
Set $C_L=1+L$ and $\eta=1/16$, and reduce the lower bounds on the probabilities of individual steps and final survival in the proof of \eqref{bm83:room} to a common $p_0\in(0,1)$. Since there are at most $1+\log_2(\sqrt h/r)$ steps, we may take $\nu=\log_2(1/p_0)$ and $c_0=p_0^2$. Set $A_0=4C_L/\eta$ and $K_i=2A_0$. Write the thin-layer coefficient in Lemma~\ref{bm83:double} as $C_{\rm lay}\delta$. This is determined solely by the one-directional width $2\delta\sqrt{u_j}$ and the free upper bound. First choose $0<\delta_0<1$ such that $C_{\rm lay}\delta_0 2^{\nu/2}<1/4$, and put
\[
 \kappa_{\rm d}=\min\{(4A_0)^{-1},
      \eta/(C_L\sqrt{2/\delta_0^2+4})\}
\]
Take $s,h$ small with $2s+4h\le h_i$. The $\epsilon$ in the proof of that lemma can be chosen to be $\kappa_{\rm d}$. To make the sum outside the ball less than $1/4$, only the time needs to be reduced. Hence if $\kappa_i\le\kappa_{\rm d}$, the constant $C_0\ge1$ in \eqref{bm83:dbl} and the two constants in \eqref{bm83:gauss} are common. No lower bound on survival probability up to $r_i$ is used at this stage.

\emph{Separating the magnitude of the survival weight from the width.}
Use $E_h$ and $J_h=\mathcal J_{G,i,h}$ from Auxiliary Lemma~\ref{bm83:one}. Under $C_L\sqrt2\kappa_i\le1/4$, write the tube lower bound from $E_h$ to $E_{2h}$ as $c_E h^{-d/2}$. Integrating gives
\[
 J_{2h}\le C_1J_h,\qquad
 C_1=\max\{1,(2^{d/2}c_E |E_1|)^{-1}\}.
\]
Here $|E_1|$ is the volume of a ball of radius $1/(4C_L)$; $C_1$ is common. Take $2h_0<r_i$ and dyadic scales $h\le h_0$ on which the estimates hold within the chart. Positivity of the tube probability in the given domain ensures $J_{h_0}>0$. Let $B_n$ be the supremum in the proof of \eqref{bm83:weight}, and set $C_*=\max(1,J_{h_0}^{-1})$. For the smallest dyadic scale $H$ with $2h\le H$ and $|z|\le5\sqrt H$, use $B_nJ_H$ if $H\le h_0$; otherwise use $w_{G,i}\le1$ and $J_h\ge J_{h_0}(h/h_0)^{\log_2 C_1}$. Since $H/h\le 2(1+|z|/\sqrt h)^2$, for $2^{-n}h_0\le h\le h_0$ we obtain
\[
 w_{G,i}(2h,z)\le C(B_n+C_*)J_h(1+|z|/\sqrt h)^N ,
 \qquad N=1+2\log_2 C_1 .
\]
where $C,N$ are common. Split at time $2h$ and estimate $w_{G,i}(t,y)/J_h$ for $|y|\le5\sqrt h$, $0\le t\le h$. By \eqref{bm89:gauss} and integration in the vertical direction, the sum of the contributions from $|z|>R\sqrt h$ and from $|D_{G,i}(z)|\le\delta\sqrt h$ inside the ball is bounded by
\[
 (B_n+C_*)\left[C'\int_{|\zeta|>R}(1+|\zeta|)^N e^{-c'|\zeta|^2}d\zeta
              +C'(1+R)^N\delta\right]
\]
The constants $C',c'$ are common. Fix $R_{\rm w}>5$ and then $\delta_{\rm w}\in(0,1)$ to make each term in brackets at most $1/4$. If $C_L\sqrt2\kappa_i\le\delta_{\rm w}/4$, the remaining region $F$ is contained in $D_{G,i}(z)>\delta_{\rm w}\sqrt h$. On $F$, the free upper bound is $C h^{-d/2}$ and the tube from each $y'\in E_h$ gives a lower bound $c h^{-d/2}$ for $k_{G,i}(h,y';2h,z)$. Multiplying by $w_{G,i}(2h,z)$, integrating over $F$ and averaging over $E_h$ bounds the unnormalized contribution by $C J_h$, independently of $B_n$. If necessary, bound finitely many large scales separately by $1/J_h$. This gives $B_n\le C_{G,i}+(B_n+C_*)/2$ uniformly in $n$. For arbitrary $y$, choose the smallest dyadic $H\ge h$ with $|y|\le5\sqrt H$. Use the bound for $B_n J_H$ if $H\le h_0$, and $w_{G,i}\le1$ and the lower bound on $J_h$ otherwise. Since $H/h\le2(1+|y|/\sqrt h)^2$, this proves \eqref{bm83:weight} on the dyadic scales; its prefactor may depend on $C_*$.

\emph{Fixing the width.}
For the first inequality of \eqref{bm83:cancel}, retain half of the survival mass at time $h$ when $s\le h/8,\ |x|\le\sqrt h$. Dividing \eqref{bm83:gauss} by the survival mass bounds the density by $C h^{-d/2}e^{-c|y|^2/h}$. Performing the same integration with $N=0$, choose common $R_{\rm s},\delta_{\rm s}\in(0,\infty)$ with $\delta_{\rm s}<1$. If $C_L\sqrt2\kappa_i\le\delta_{\rm s}/4$, the remaining part can be connected to $E_{2h}$. The choice is again independent of $J_{h_0}$.
Next, by \eqref{bm89:gauss}, the probability from any point at time $h/2$ of entering $|y|<r_0,\ |D_{G,i}(y)|\le\delta\sqrt h$ at time $h$ is at most $C_2\delta$, with common $C_2\ge1$. Fix
\begin{equation}\label{bm89:kappa}
 \delta_1=(4C_1)^{-8}/C_2,\qquad
 \kappa_{\rm ent}=\min\left\{\kappa_{\rm d},
 \frac{\min(1,\delta_{\rm w},\delta_{\rm s},\delta_1)}{4\sqrt2 C_L}\right\}
\end{equation}
From now on take $0<\kappa_i\le\kappa_{\rm ent}$. This upper bound does not depend on the reference time, the radius of the chart, the location of the other endpoint or the convergence accuracy. It can also be chosen separately at each endpoint using that endpoint's $L$. No such uniformity is required for the starting scale or the convergence rate.

\emph{Visits to thin layers at many scales.}
With the bounds already proved, we may choose any reference time $b\in(0,T)$, and henceforth set $r_i=b$. Write $u_j=2^j u$, in particular $u_0=u$ ($0\le j\le n$), with $u_n$ a sufficiently small fixed dyadic time such that $2u_n\le h_0$. Take $s\le u/8$, $|x|\le\sqrt u$, and let $\Pi$ be the law conditioned on survival up to $r_i$ from a point satisfying \eqref{bm83:approach}. Let $P_*$ be the law conditioned on survival to $u$ and freely evolving thereafter. For any path event $B'$,
\begin{equation}\label{bm101:cost}
 \Pi(B')\le
 \frac{\mathcal S_{G,i}(s,x;u-s)}{w_{G,i}(s,x)}P_*(B')
 \le\frac{C_1^n}{c J_{2u_n}}P_*(B').
\end{equation}
The first inequality drops the survival condition after $u$ only from the numerator. The second uses \eqref{bm83:cancel} with $h=u$ and $J_{2u_n}\le C_1^n J_{2u}$. Thus the only contribution to exponential growth is $C_1^n$.

Set $A_j=\{|y|<r_0,\ |D_{G,i}(y)|\le\delta_1\sqrt{u_j}\}$. Under the free kernel, the probability of entering $A_j$ from any point at $u_{j-1}$ is at most $C_2\delta_1$. The constant $C_2$ depends only on the free upper bound and the vertical width.
Let $B$ be the event of entering $A_j$ on at least $n/8$ occasions among $1\le j<n$. Impose survival to $u$, drop subsequent constraints and integrate successively at the prescribed visit times to obtain
\[
 \Pi(B)\le \frac{\mathcal S_{G,i}(s,x;u-s)}{w_{G,i}(s,x)}
            2^n(C_2\delta_1)^{n/8}
 \le C_{u_n} C_1^n 2^n(C_2\delta_1)^{n/8}.
\]
The last step uses \eqref{bm101:cost}. Round the noninteger threshold upward, and bound the number of possible sets of times by $2^n$. Even when the visit times are not consecutive, retain the final step immediately preceding each prescribed time and integrate over the earlier kernels to obtain a factor $C_2\delta_1$ per visit. By \eqref{bm89:kappa}, $2C_1(C_2\delta_1)^{1/8}=1/2$, and $C_{u_n}$ depends on fixed $u_n$ but not on the number $n$ of steps.

\emph{Coupling two conditioned laws.}
For visits to distant points, also use an exponential estimate in the number of steps. Apply Auxiliary Lemma~\ref{bm99:dyad} to $P_*$ in \eqref{bm101:cost}. Set $B_R=\{\sum_{j=0}^{n-1}\mathbf1_{\{|X_{u_j}|>R\sqrt{u_j}\}}\ge n/8\}$. Then \eqref{bm101:cost} yields
\[
 \Pi(B_R)\le\frac{\mathcal S_{G,i}(s,x;u-s)}{w_{G,i}(s,x)}P_*(B_R)
 \le C_{u_n}(C_1D e^{-aR^2/8})^n .
\]
where $a,D$ are the constants in \eqref{bm99:far}. Make a single choice of $R>5$ such that $C_1D e^{-aR^2/8}\le1/2$. The height of the graph along the horizontal segment used in the connection is at most $L(R+5)\sqrt{u_j}$. Thus reduce the final scale so that $(4+4L)(R+5)\sqrt{u_n}<r_0$, and set
\[
 F_j=\{|y|\le R\sqrt{u_j},\ D_{G,i}(y)\ge\delta_1\sqrt{u_j}\}
\]
By \eqref{bm83:strip}, on survival the complement of $F_j$ consists of the two types of exception just considered. The tube in Auxiliary Lemma~\ref{bm83:one} connects $F_j$ to $E_{2u_j}$. The requisite height clearance is $\delta_1\sqrt{u_j}/2$; increasing $R$ changes only the tube length and the required chart size. More precisely, write $c_R u_j^{-d/2}$ for the density lower bound from $F_j$ to $E_{2u_j}$ and $w_{G,i}(u_j,y)\le C_R J_{2u_j}$ for the upper bound on $F_j$ obtained from \eqref{bm83:weight} at scale $2u_j$. The conditioned transition dominates
\[
 \eta_R\frac{\mathbf1_{E_{2u_j}}(z)w_{G,i}(2u_j,z)dz}{(2u_j)^{d/2}J_{2u_j}},
 \qquad \eta_R=\min\{1/2,2^{d/2}c_R/C_R\}>0
\]
Indeed, the conditioned transition density is
\[
 \frac{k_{G,i}(u_j,y;2u_j,z)w_{G,i}(2u_j,z)}
 {w_{G,i}(u_j,y)}
\]
and the integral of the weight over $E_{2u_j}$ is $(2u_j)^{d/2}J_{2u_j}$. We have fixed $b$ and the initial scale $h_0$ inside the chart, then $R$, and finally $u_n$. The constant $C_R$ may depend on $b,h_0$. We do not require a positive lower bound for $\eta_R$ as $R\to\infty$.

Apply General Lemma~\ref{bm88:mix}(2) for $j=1,\ldots,n-1$. If each chain has fewer than $n/8$ exceptions of each type, it misses $F_j$ at most $\lfloor n/4\rfloor$ times. As long as the two chains have not met, the number of steps available for an attempt is at least
\[
 (n-1)-2\lfloor n/4\rfloor\ge\lfloor n/2\rfloor-1
\]
Do not condition again on the event excluding exceptions; instead sum their marginal probabilities for the two chains using the lemma. Thus the supremum over measurable sets of the probability difference at $u_n$ is at most $4C_{u_n}2^{-n}+(1-\eta_R)^{\lfloor n/2\rfloor-1}$ ($n\ge4$). Fix the final scale $u_n$ after $R$, and decrease only $u=2^{-n}u_n$. Using common conditioned transitions up to $b$, whenever both starting points satisfy the stated initial conditions,
\begin{equation}\label{bm99:geometric}
 d_{\rm TV}(\pi^b_{s,x;b},\pi^b_{\tilde s,\tilde x;b})
 \le C\chi^n,\qquad
 \chi=\max\{1/2,\sqrt{1-\eta_R}\}<1 .
\end{equation}
The constants $C,\chi$ may depend on $b,u_n$ and the domain but not on $n$. Indeed, $(1-\eta_R)^{\lfloor n/2\rfloor-1}\le (1-\eta_R)^{-2}\chi^n$. For any two approaching sequences, first fix $n$ and then independently increase their indices to ensure both satisfy $s\le u/8,\ |x|\le\sqrt u$. Next increase $n$ to obtain the Cauchy property in total variation and hence \eqref{bm99:pi}. Applying \eqref{bm99:restore} and the subsequent iteration of doubling yields \eqref{bm81:mu} and \eqref{bm92:mass}, again with $N_i=1+\log_2 C_0$. This establishes both conditions of Theorem~\ref{bm81:main}.
\end{proof}

\begin{proof}[Proof of Corollary~\ref{bm92:mixed}]
Each row yields \eqref{bm81:mu} and \eqref{bm92:mass}. At a fixed terminal endpoint apply these to $(T-t_n,y_n)$ and multiply by the density ratio to recover the sequence in physical time. If several rows apply at an endpoint, align the reference times and take the same sequence of interior points at $s=0$; the limiting measures then coincide. Consequently the resulting joined laws coincide. Multiplication of $H_G$ by a positive constant upon changing the reference time leaves $c_G$ unchanged.

The inputs needed from the terminal endpoint for the initial-endpoint criteria are the interior restarting property, boundedness of $H_G(l,\cdot)$ for fixed $l$, and $Z_G>0$. All are obtained by joining. In the first row Proposition~\ref{bm82:entry} applies to all approaches. In the second row we use the visits in \eqref{bm83:grid} and the estimate in \eqref{bm76:energy} with right endpoint fixed at $b_0<T$. Thus the terminal-endpoint choice does not affect the initial-endpoint criteria. The third row alone does not imply $h/M_{G,-}(2h)^2\to\infty$, so the grid argument does not apply.
\end{proof}

\begin{proof}[Proof of Corollary~\ref{bm99:rate}]
The small-width condition also follows from \eqref{bm83:width} by shortening the time interval. Use the same $K_i$ as in Theorem~\ref{bm85:small}; a larger value chosen previously is also allowed within the corresponding approach range. Set $b=\tau/2$ and fix the final scale $u_n=a$ in \eqref{bm99:geometric} for this $b$. Put $d_0=8s+|x-o_i|^2$ and $n=\lfloor\log_2(a/d_0)\rfloor$. For sufficiently small $d_0$ we have $n\ge4$ and $u_0=2^{-n}a\ge d_0$. Approach the endpoint from the interior at the endpoint time with a second starting point, which eventually satisfies the same starting conditions. Taking its limit first yields
\[
 \|\pi^b_{s,x;b}-\pi^b_{G,i}\|_{\rm TV}
 \le 2C\chi^n\le 2C\chi^{-1}(d_0/a)^{-\log_2\chi}.
\]
Replace $r_i$ in \eqref{bm99:restore} by $r$. Since $q_r\ge q_T$, the same $a_b$ applies, and $J_{l,u}$ has mass at most one. More precisely, if $\varepsilon=\|\pi^b_{s,x;b}-\pi^b_{G,i}\|_{\rm TV}<a_b/2$, the left-hand side of \eqref{bm99:tv} is bounded by $(2/a_b+2/a_b^2)\varepsilon$. The same denominator estimate is used whether $r$ precedes or follows the observation interval. Since $d_0/a\le(8\tau/a)(s+|x-o_i|^2)/\tau$, we may take $\gamma_{G,i,\tau}=-\log_2\chi$. Here $a$ is a fixed value selected according to $\tau$; no uniform positive lower bound on $a/\tau$ is used. The rate of continuity of $\rho$ is not used, even in the reverse direction.
\end{proof}

\begin{proof}[Proof of Theorem~\ref{bm86:select}]
\emph{(ii) implies (i).}
For sufficiently small $s>0$, $\delta_G(0,x)>K\kappa\sqrt s$ implies $\delta_G(0,x)>K_- M_{G,-}(2s)$. Hence Theorem~\ref{bm85:small} and Proposition~\ref{bm82:entry} give \eqref{bm82:tv} for approaches in this range. Under interior survival, $E$ equals $\mathcal E(\mathcal A)$ in Auxiliary Lemma~\ref{bm88:germ}, with $\mathcal A=\{(s,x)\in\mathcal D_G:0<s<b_0,\ \delta_G(0,x)>K\kappa\sqrt s\}$. The lemma yields (i).

\emph{Upper bound under the constructed law.}
Determine $\kappa_{\rm ent},K_-,C_0$ using the bounds for the initial chart. Choose the exponents at the two endpoints separately in \eqref{bm81:mass}, and denote only the initial exponent by $N$. We may take $N=1+\log_2 C_0$, where $C_0$ is the doubling constant in \eqref{bm83:dbl}. Indeed, the number of doublings up to a fixed small time is at most $\log_2(1/s)$ plus a bounded term, and the division at the fixed scale affects only the prefactor. The proof of Theorem~\ref{bm85:small} shows that $N$ can be fixed before reducing $\kappa_*$ below.

Use the notation of Auxiliary Lemma~\ref{bm98:cost}. For each $\epsilon>0$, \eqref{bm76:law} gives
\[
 Q_G\{D_{G,j}>(N+\epsilon)j\log2\}
 \le U2^{-(N+\epsilon)j}\|\alpha_{G,h_j}\|/Z_G
 \le C2^{-\epsilon j}.
\]
Applying the Borel--Cantelli lemma along a countable sequence $\epsilon\downarrow0$, we obtain under $Q_G$
\begin{equation}\label{bm98:upper}
 \limsup_j\frac{D_{G,j}}{j\log2}\le N,\qquad
 \limsup_{s\downarrow0}\frac{\int_s^{b_0}|c_G(v,X_v)|^2dv}{\log(b_0/s)}
 \le B:=2\Lambda N .
\end{equation}
The second inequality uses \eqref{bm98:compare} and $|c_G|^2\le\Lambda|\theta_G|^2$. Indeed, if $h_{j+1}\le s\le h_j$, the numerator is at most $\Lambda V_{G,j+1}$ and the denominator at least $j\log2$. The bound $B$ does not depend on $U,Z_G,b_0$.

\emph{Lower bound on paths remaining in a thin layer.}
On $E^c$, continuity and density of rational times imply that for every sufficiently small $v>0$,
$-\kappa\sqrt v<\delta_G(0,X_v)\le K\kappa\sqrt v$. The left inequality follows from interior survival and the width bound. In a small ball $B_*$ inside the initial chart, use \eqref{bm83:strip} to define
\[
 F_v=\{x\in B_*:|D_{G,-}(x)|\le C_L K\kappa\sqrt v\}
\]
Then $X_v\in F_v$ for all sufficiently small $v$. Integrating the Gaussian upper bound for the free density in the horizontal variables and using the vertical length gives
$\sup_x P_{v,x}(X_{2v}\in F_{2v})\le C_{\rm thin}K\kappa$. Here $C_{\rm thin}$ is independent of $K,\kappa$.

For $j>k\ge1$, define $A_{j,k}=\bigcap_{i=k}^j\{X_{h_i}\in F_{h_i}\}$. For any admissible weak solution apply \eqref{bm82:restartid} on $[h_j,b_0]$. Bounding the terminal weight by $U$, dropping the survival condition and using $j-k$ free transitions gives
\begin{equation}\label{bm86:thin}
 \begin{aligned}
 \mathbb P(A_{j,k}\mid\mathcal F_{h_j})
 &\le e^{D_{G,j}}(C_{\rm thin}K\kappa)^{j-k},\\
 P(A_{j,k},\ D_{G,j}\le Lj\log2)
 &\le 2^{Lj}(C_{\rm thin}K\kappa)^{j-k}\qquad(L>0).
 \end{aligned}
\end{equation}
Importantly, in the second inequality $D_{G,j}$ is known at time $h_j$. The estimate itself requires only the indicated thin-layer sets, restart, and the free Gaussian upper bound; the width assumption is used to place paths in those sets.

Set $L_*=1+\Lambda N/\lambda$ and $\kappa_*=\min\{\kappa_{\rm ent},2^{-L_*-1}/(C_{\rm thin}K)\}$. For each fixed $k$, the right-hand side of \eqref{bm86:thin} with $L=L_*$ is summable. On $E^c$ there is a path-dependent $k$ such that $A_{j,k}$ occurs for all $j>k$. Removing the exceptional null sets for all integer $k$ first gives, on $E^c$,
\[
 \liminf_j\frac{D_{G,j}}{j\log2}\ge L_*,\qquad
 \liminf_{s\downarrow0}\frac{\int_s^{b_0}|c_G(v,X_v)|^2dv}{\log(b_0/s)}
 \ge 2\lambda L_*>B
\]
almost surely. For the final inequality use \eqref{bm98:compare} and the fact that for $h_{j+1}\le s\le h_j$ the numerator is at least $\lambda V_{G,j}$ and the denominator at most $(j+1)\log2$. This proves that (iii) implies (ii).
\end{proof}

\begin{proof}[Proof of Corollary~\ref{bm98:critical}]
The application of Auxiliary Lemma~\ref{bm88:germ} in the proof of (ii) $\Rightarrow$ (i) of Theorem~\ref{bm86:select} does not require $P(E)=1$, and gives the first identity. Since $Q_G(E)=1$, the remainder is singular. The estimate \eqref{bm98:upper} transfers to $E$, while the two preceding lower bounds hold on its complement.
\end{proof}

\begin{proof}[Proof of Corollary~\ref{bm92:rate}]
Under $Q_G$, the upper-limit estimate of Theorem~\ref{bm86:select} applies. Indeed, $M_{G,-}(h)/\sqrt h\to0$, so we can use arbitrarily small width coefficients on shorter intervals with the same $K_-=2A_0$. Fixed-time approximations common to both constructions give the same law by Corollary~\ref{bm92:mixed}. By Corollary~\ref{bm88:split}, the upper bound also holds when $P$ is restricted to $\mathcal E_G$.

Conversely, on $\mathcal E_G^c$, for every sufficiently small real $v>0$,
\[
 -M_{G,-}(v)<\delta_G(0,X_v)\le K_-M_{G,-}(2v)
\]
Indeed, if the right strict reverse inequality held, it would also hold at a rational time approaching $v$ from below. Fix $K>\sqrt2 K_-+1$. For each integer $p\ge1$, choose $\kappa_p>0$ with $2^p C_{\rm thin}K\kappa_p\le1/2$. For sufficiently small $v$, $M_{G,-}(2v)\le\kappa_p\sqrt{2v}$; thus the path is in the thin layer defined using $\kappa_p$ at every sufficiently late index $j$ and time $h_j$. In \eqref{bm86:thin} take $L=p$, sum for each fixed $p,k$, and remove the countably many exceptional null sets. On $\mathcal E_G^c$ we obtain
\[
 \liminf_j D_{G,j}/(j\log2)\ge p\quad(p\ge1)
\]
Hence the ratio diverges to $+\infty$, and \eqref{bm92:events} follows from \eqref{bm98:compare} and $\mathcal R_{G,b_0}(s)\ge\lambda V_{G,j}/((j+1)\log2)$ ($h_{j+1}\le s\le h_j$). On every closed interior interval the integral is finite pathwise, so upper and lower limits along rational times suffice. Changing $b_0$ to another interior time changes numerator and denominator only by finite constants and does not affect the pathwise criterion.
\end{proof}

\begin{proof}[Proof of Corollary~\ref{bm98:residual}]
Set $E_0=\mathcal E_G$ (or $E_0=E$ for small square-root widths). In the sub-square-root case both defining events coincide with $E_0$ by Corollary~\ref{bm92:rate} and \eqref{bm98:compare}. In the small square-root case, Corollary~\ref{bm98:critical} identifies both threshold events with $E$. Thus the corresponding events agree with $E_0$ almost surely under $P$. Corollary~\ref{bm88:split} or \ref{bm98:critical} gives $P(\cdot\cap E_0)=P(E_0)Q_G$. Conversely, evaluating $P\ge pQ_G$ on $E_0$ gives $p\le P(E_0)$. This proves \eqref{bm98:weight} and singularity of the remainder. The remainder is $P(\cdot\mid E_0^c)$, and the coefficient in any decomposition with singular remainder must equal this maximum.

We also verify that the remainder is a solution law. In the original weak realization, $E_0^c$ is a coordinate germ event at the initial time and so belongs to $\mathcal F_0$ by the usual conditions. If it has positive probability, under conditioning on it, $W_t-W_s$ for $s<t$ remains independent of $\mathcal F_s$ with the original distribution: intersect the test events in $\mathcal F_s$ with $E_0^c$. Absolute continuity with respect to the original probability also preserves convergence in probability of the simple-process approximations of stochastic integrals. Therefore the stochastic integral, the equation and interior survival are preserved. Complete the filtration under the conditional probability if necessary. We do not claim extremality of the remainder or a classification of all extreme points.
\end{proof}

\paragraph{Error upon returning to physical time.}
At a fixed terminal endpoint let $x\to e$, $s\to0$, and denote the position measure at reverse time $v\in[\tau,T)$ by $\nu_{s,x;v}$, with limit $\nu_v$ (fix the normalization of \eqref{bm96:pos}). If necessary reduce $\tau$ below the reference time. To apply \eqref{bm99:tv} to $[v/2,v]$, use the lower cutoff $\tau/2$ and denote the resulting right-hand side after projection by $e_{s,x}$. By \eqref{bm94:col}, the error of the column at physical time $T-v$ satisfies
\[
 \left\|\frac{\rho_{T-s}(x)}{\rho_{T-v}(\cdot)}\nu_{s,x;v}
 -\frac{\rho_T(e)}{\rho_{T-v}(\cdot)}\nu_v\right\|_{\rm TV}
 \le C_\tau\big(e_{s,x}+|\rho_{T-s}(x)-\rho_T(e)|\big).
\]
Here $\|\nu_v\|$ is uniformly bounded by \eqref{bm92:mass}. The second term vanishes by continuity. The factor depending only on the endpoint cancels when the columns are normalized to probability; no identical power rate is asserted for the unnormalized columns.

\paragraph{Consequences for the central segment of a bridge.}
In Corollary~\ref{bm95:joint}, suppose both endpoints are boundary endpoints in Corollary~\ref{bm99:rate}. For fixed $0<h<T/2$ and all sufficiently large $n,m$,
\[
 \|Q_{G,n,m}^{I_h}-Q_G^{I_h}\|_{\rm TV}
 \le C_h\left[
 \left(\frac{s_n+|x_n-a|^2}{h}\right)^{\gamma_-}
 +\left(\frac{T-t_m+|y_m-e|^2}{h}\right)^{\gamma_+}\right].
\]
Indeed, set $b=h/2$, $\tau=\min(b/2,r_-,r_+)$, apply \eqref{bm99:tv} to $[b/2,b]$ in both directions and project to position at time $b$. Let $\gamma_i=\gamma_{G,i,\tau}$. Removing $\rho_{t_m}(y_m)$ from the approximating reverse column and $\rho_T(e)$ from the limiting column does not affect their respective normalizations to probability. More precisely, if $\nu^+_{m,b}$ is the projection onto the terminal position of the reverse normalized entrance measure on $[b/2,b]$, then by \eqref{bm94:col},
\[
 \frac{\beta_{G,m,T-b}(dz)}{\rho_{t_m}(y_m)}
 =\frac{\nu^+_{m,b}(dz)}{\rho_{T-b}(z)},\qquad
 \frac{\beta_{G,T-b}(dz)}{\rho_T(e)}
 =\frac{\nu^+_{b}(dz)}{\rho_{T-b}(z)}
\]
where $\nu^+_b$ is the limit of the same projection, and the remaining weight $1/\rho_{T-b}(z)$ is bounded. The connecting kernel $J_G(b,x;T-b,z;\cdot)$ has mass bounded by $C(T-2b)^{-d/2}$, and the limiting connecting mass is $Z_G/\rho_T(e)>0$. The conclusion follows from General Lemma~\ref{bm68:pair} and restriction to $I_h$. This estimate does not assert uniformity as $h\downarrow0$.

\section{Examples and counterexamples}\label{sec:examples}
\subsection{Illustrations of the endpoint conditions and selection criteria}
\begin{prop}[Vanishing distance-normalized killed density despite square-integrable boundary speed]\label{bm65:critical}
Take $T=1$, $d\ge2$, and standard Brownian motion. Set $G(t)=\{(z,u)\in\R^{d-1}\times\R:u>b(t)\}$, where $b(t)=\sqrt t(1-t)/\log(\exp(1)/t)$ and $b(0)=0$. Fix $a=(a',0)$, $e=(e',0)$. Since $\delta_G(t,(z,u))=u-b(t)$, the speed $|b'|$ belongs to $L^2$ in time, and by~\eqref{bm80:rescale} the wall variation vanishes under time and spatial scales $\varepsilon^2$ and $\varepsilon$. Let $k_G$ be the product of the free Gaussian density and the survival probability of the Brownian bridge with specified endpoints. Nevertheless, for all $x=(x',u)\to a,\ y=(y',w)\to e$, $u,w>0$,
\[
 \lim\frac{k_G(0,x;1,y)}{uw}=0.
\]
\end{prop}
\begin{proof}
The speed claim follows from $b'(t)\sim 1/(2\sqrt t\log(\exp(1)/t))$. For three-dimensional Brownian motion $B$ starting at zero, we show that $|B_t|\le b(t)$ at positive times arbitrarily close to zero.
Let $r_j=4^{-j}$ and choose a small $c>0$ so that $b(t)\ge\rho_j=c\sqrt{r_j}/j$ on $J_j=[r_j,2r_j]$ ($j\ge1$). Setting $A_j=\{\min_{t\in J_j}|B_t|\le\rho_j\}$,
\[
 c_1/j\le P(A_j)\le c_2/j .
\]
For the upper bound, the probability of ever hitting the ball of radius $\rho_j$ from position $x$ at $r_j$ is $1\wedge(\rho_j/|x|)$. This follows by stopping the three-dimensional harmonic function $1/|x|$ between concentric spheres and sending the outer radius to infinity. Integrating against the free density over any time $l\ge r_j/2$, use the density bound $Cr_j^{-3/2}$ for $|x|\le\sqrt{r_j}$ and $\rho_j/|x|\le\rho_j/\sqrt{r_j}$ outside to get the uniform bound $C\rho_j/\sqrt{r_j}$, independently of the starting point. For the lower bound, the expected occupation time of the closed ball on $J_j$ is at least $c_3\rho_j^3/\sqrt{r_j}$ by the Gaussian lower bound. After the first visit the expected occupation time is bounded, uniformly in the hitting position, by
$\int_0^\infty\min(1,C\rho_j^3 s^{-3/2})ds\le C'\rho_j^2$
by the strong Markov property and the density upper bound. Multiplication by $P(A_j)$ and comparison give the lower bound.

For $k>j$, $2r_k\le r_j/2$. Condition at time $2r_k$ and use the uniform ball-hitting estimate to obtain $P(A_j\cap A_k)\le C P(A_k)/j$. For $N_{l,n}=\sum_{j=l}^n\one_{A_j}$ and $s_{l,n}=\sum_{j=l}^n j^{-1}$,
\[
 P(N_{l,n}>0)\ge
 \frac{(\E N_{l,n})^2}{\E N_{l,n}^2}
 \ge\frac{c_4s_{l,n}^2}{s_{l,n}+s_{l,n}^2}.
\]
Letting $n\to\infty$ then $l\to\infty$, infinitely many visits have positive probability, hence probability one by the Brownian germ zero-one law. The strict inequality $|B_t|<b(t)$ occurs at arbitrarily small times by halving the constant in $\rho_j$. A three-dimensional bridge from zero to zero is absolutely continuous on $[0,1/2]$ with respect to Brownian motion, giving the same conclusion.

The one-dimensional Brownian bridge from $u$ to $w$ conditioned to stay positive is equal in law to the radial part of three-dimensional Brownian motion starting from $(u,0,0)$ and conditioned on terminal radius $w$. Indeed, integrating the three-dimensional Gaussian density over the sphere of radius $l$ gives the radial transition density from $r>0$ at duration $t$:
\[
 \frac lr\{p_t(l-r)-p_t(l+r)\},\qquad
 p_t(v)=(2\pi t)^{-1/2}\exp(-v^2/(2t)).
\]
The braces give the half-line killed kernel by reflection, and radial ratios cancel in the bridge finite-dimensional distributions. For the terminal direction use the spherical density proportional to the three-dimensional Gaussian density. Adding the linear interpolation of the endpoints to a common centered three-dimensional bridge, its radius differs uniformly from the centered bridge radius by at most $u+w$, independently of direction. In the limit, almost surely the radius is strictly below the wall at some time. Hence the probability that the fixed-half-space survival bridge also stays above the moving wall tends to zero. The tangential directions are independent and the fixed-half-space kernel divided by $uw$ is bounded by reflection. Multiplying proves the claim.
\end{proof}

\begin{cor}[Comparison of distances and survival probabilities when both endpoints lie on the boundary]\label{bm81:example}
Even when both endpoints are specified on the boundary in the half-space of Proposition~\ref{bm65:critical}, the limit in \eqref{bm81:Z} with survival probability normalization is positive and finite, yielding the weak solution of Theorem~\ref{bm81:main} and the integral bounds for every $1\le q<2$.
\end{cor}
\begin{proof}
The wall derivative belongs to $L^2$, so \eqref{bm81:chart} holds at both endpoints. Combining this with the zero limit after division by the product of distances gives, in the notation of that proposition,
\[
 \frac{w_{G,-}(0,x)w_{G,+}(0,y)}{uw}
 =\frac{k_G(0,x;1,y)/(uw)}
 {k_G(0,x;1,y)/(w_{G,-}(0,x)w_{G,+}(0,y))}\longrightarrow0 .
\]
Thus the difference between the two normalizations actually occurs.
\end{proof}

\paragraph{Three domains satisfying the common graph condition.}
Let $T=1$. We check that common coordinates are available near the prescribed boundary endpoints.

\begin{enumerate}
\item Let $G(t)=(\sqrt t,3-\sqrt{1-t})$, $a=0$, and $e=3$. The width is at least $3-\sqrt2$. Use $u=x$ at the initial endpoint and $u=3-x$ at the terminal endpoint; the lower boundary in both cases is $\sqrt v$, with time $v$ measured from the corresponding endpoint. We have $|\sqrt v-\sqrt w|\le\sqrt{|v-w|}$ and the ratio from zero equals $1$. Taking $\sigma(t,x)=(\cos t,\sin t)$ and $b=0$ gives $A=1$, and Theorem~\ref{bm82:unique} applies to the joint law with two-dimensional noise.
\item Let $G(t)=\{(z,u):u>-(1+\sqrt t)|z|\}$ and $a=e=(0,0)$. Each cross-section is connected, and the origin is a nonconvex corner. For $|z|,|z'|<1$, the difference of heights is at most $2|z-z'|+\sqrt{|t-s|}$. The same box works despite the dependence of the height variation on horizontal position.
\item Let $d\ge2$, $G(t)=B(0,R(t))$, $R(t)=2+\sqrt{t(1-t)}$, and choose arbitrary points of the sphere as the initial and terminal endpoints. At either endpoint, let $n$ denote its outward radial unit vector and write $x=z+(2-u)n$, $z\perp n$. For $|z|<1$, $|u|<1$, the lower boundary is $2-\sqrt{R(t)^2-|z|^2}$. The norm of its horizontal gradient is at most $1/\sqrt3$ and the magnitude of its radius derivative is at most $2/\sqrt3$. The desired estimate follows from $|R(t)-R(s)|\le\sqrt{|t-s|}$.
\end{enumerate}
For the latter two examples, one can take $b=0$ and $\sigma(t,x)=(1+\tfrac14\sin x_1)I_d$. Its spatial Lipschitz constant in operator norm is at most $1/4$, and $9I_d/16\le A\le25I_d/16$. Relative openness of the interior and exterior in each example follows from the strict inequalities defining the cross-sections in terms of continuous functions.

\paragraph{Three domains without common graph charts.}\label{bm83:selection}
Let $T=1$, $d=2$, $a=0$, and $G(0)=\{(y,z):z>0\}$. For $0<t\le1$, set $g(t)=\sqrt t/(1+\log(1/t))$ and in each example take a free endpoint or the prescribed interior terminal point $e=(0,6)$.
\begin{enumerate}
\item Remove from the upper half-plane the closed disk of radius $g(t)$ centered at $(0,3g(t))$.
\item Remove from the upper half-plane the horizontal line segment $[-g(t),g(t)]\times\{2g(t)\}$.
\item Add to the upper half-plane $(-g(t),g(t))\times(-3g(t),-g(t))$ and
$(-g(t)/4,g(t)/4)\times(-2g(t),g(t))$.
\end{enumerate}
In the first two examples the removed set can be bypassed on either side; in the third, the overlap of the two rectangles with each other and with the upper half-plane ensures connectedness. At positive times, each cross-section is a positive dilation of a fixed section, implying relative openness of the interior and exterior. Near time zero, changes are confined to the closed ball of radius $4g(t)$ centered at the origin and do not affect interior or exterior points away from the origin. In the first two examples all changed points are within $4g(t)$ of the horizontal axis that remains in the complement; in the third, points of the removed part of the axis are within $g(t)/4$ of a remaining side of the axis, and the added part extends downwards by at most $3g(t)$. The Hausdorff distances between the domain closures and between the complements are therefore each at most $4g(t)$. Adding the bounds for the differences of distance functions gives $M_{G,-}(h)\le8g(h)=o(\sqrt h)$.

In the first example there is an isolated component of the complement inside a small box; in the second, the interior points of the line segment do not belong to the closure of the open exterior. Neither occurs above a single graph. In the third example, any common upward unit direction $(p,q)$ must satisfy $q>0$ by the initial cross-section. From a point on the top edge of the protruding rectangle away from the connecting passage, e.g., $(3g(t)/4,-g(t))$, moving slightly in that direction exits the domain, a contradiction. These obstructions occur inside any fixed small box at sufficiently small positive times. Theorems~\ref{bm83:exist} and \ref{bm83:unique} apply to all three examples. Time reversal gives analogous examples at the prescribed terminal endpoint.

\paragraph{Examples and scope of the selection criteria.}
Under \eqref{bm83:width}, shrinking $h_i$ gives \eqref{bm85:width} for any positive $\kappa_i$. In the three preceding single-cross-section examples, namely a closed disk, a horizontal segment and a rectangle with a narrow passage, set $g(t)=c\sqrt t$. Connectedness at positive times and relative openness of the interior and exterior follow from the same enlargement argument. The difference from the initial cross-section lies within vertical or downward distance $4g(t)$ of the floor. Comparing distances to the closures and complements gives $M_{G,-}(h)\le8c\sqrt h$ in all three cases. Comparison of the signed distances at the disk center, segment midpoint and midpoint of the rectangle base to their initial values gives absolute differences at least $3g(h),2g(h),3g(h)$, respectively. Thus the small square-root condition, but not the sub-square-root condition, applies when $0<8c\le\min(1,\kappa_{\rm ent})$. These examples have no common graph for the same reasons as before. The proof of \eqref{bm83:test} used divergence of $h/M(2h)^2$; we have not extended all the implications of Theorem~\ref{bm83:unique} here.

\paragraph{Relative error as the reference time approaches zero.}
Consider the half-space $G(v)=\{x_d>0\}$, $a=0$, bounded Borel coefficients depending only on time, uniform ellipticity, and $b_d=0$. If $V(t)=\int_0^t A_{dd}(v)dv$ and $\Phi$ is the standard normal distribution function, then independence of the increments of the last coordinate and the reflection principle give
\[
 w_{G,-}^r(0,xe_d)=2\Phi(x/\sqrt{V(r)})-1\qquad(x>0).
\]
If $V(r)\ge\lambda\tau$, then $w_{G,-}^r(0,xe_d)/x$ converges uniformly to $\sqrt{2/\pi}/\sqrt{V(r)}$. Here $\rho=1$, and the reverse direction is identical with $V(r)$ replaced by $V(T)-V(T-r)$. For standard Brownian motion and fixed $0<l<u<T$, however, the total mass in \eqref{bm89:uniformtv} is $w_{G,-}^u(0,xe_d)/w_{G,-}^r(0,xe_d)$ and its limiting mass for fixed $r$ is $\sqrt{r/u}$. At $r=x^2$, both tend to zero but their ratio tends to $\sqrt{2/\pi}/(2\Phi(1)-1)>1$. Controlling relative error as the reference time moves to zero is therefore a separate problem.

\paragraph{Mixing weight on the half-line.}
Let $G(t)=(0,\infty)$, $a=0$, with standard Brownian motion and free terminal endpoint. Denote the standard normal distribution function by $\Phi$ and the centered normal density of variance $h$ by $n_h$. By the reflection principle, $H_G(h,y)=2\Phi(y/\sqrt{T-h})-1$ and $U=1$. The conditional density at time $h$ when starting at $x>0$ is
\[
 \frac{(n_h(y-x)-n_h(y+x))H_G(h,y)}{H_G(0,x)}\quad(y>0).
\]
As $x\downarrow0$, divide numerator and denominator by $x$ and take limits for compactly supported test functions. Under $Q_G$ the density is $\sqrt{2\pi T}\,(y/h)n_h(y)H_G(h,y)$. Consequently, for $0<h<T/2$, the density of $X_h/\sqrt h$ is at most $Cz^2e^{-z^2/2}$ ($z>0$). For each rational $\epsilon\in(0,1/2)$, the probabilities that $X_{h_j}/\sqrt{h_j}$ falls outside $[2^{-\epsilon j},2^{\epsilon j}]$ are summable. Since $H_G(h,y)$ is bounded above and below by positive constant multiples of $y$ for $0<h<T/2,\ 0<y<1$, almost surely
\[
 \frac{D_{G,j}}{j\log2}\longrightarrow\frac12,\qquad
 \frac{V_{G,j}}{j\log2}\longrightarrow1 .
\]
The second limit uses \eqref{bm98:compare}. In this example the squared integral diverges at the initial endpoint under the constructed law itself.

\subsection{Two entrance laws indistinguishable by integrability of the conditioning drift}\label{bm84:counter}
We now use Brownian motion to examine the limitations of the selection criteria. We first construct two entrance laws for the same domain and the same future function. To this end, we estimate the probability of escape from a passage.

\par\smallskip\noindent\refstepcounter{theorem}\label{bm90:hit}\textbf{Auxiliary Lemma~\thetheorem\quad Transverse survival and first arrival at the exit}\par\nobreak
Let $\zeta$ be the first hitting time of $1$ by one-dimensional Brownian motion started at zero at time $s$, and let $\tau$ be an independent transverse lifetime. Suppose that, for $0<s<v\le1$,
\[
 c\,d_s L(v)\le P_s(\tau>v)\le C\,d_s L(v),\qquad
 d_s>0,\quad L(v)>0,\quad \log^+ L(v)=o(1/v),
\]
where $L$ is locally bounded on $(0,1]$. If the survival event $E_s(h)$ up to time $h$ satisfies
\[
 \{\tau>h\}\subset E_s(h)\subset
 \{\tau>h\}\cup\{\zeta\le h,\ \tau>\zeta\},
\]
then, for $0<s<h\le1$,
\begin{align}
 d_s^{-1}P_s(\zeta\le h,\ \tau>\zeta)&\le C' e^{-c'/h},\label{bm90:rare}\\
 c L(h)\le d_s^{-1}P_s(E_s(h))&\le C L(h)+C'e^{-c'/h}.\label{bm90:bounds}
\end{align}
The constants $C',c'>0$ can be chosen in terms of $C,L$.
\begin{proof}
By the reflection principle, the density of $\zeta$ is $(2\pi)^{-1/2}(v-s)^{-3/2}e^{-1/(2(v-s))}$ for $v>s$. Using $L(v)\le C_L e^{1/(8v)}$ and $v-s\le v$, the product obtained by independence, divided by $d_s$, is bounded by $C''(v-s)^{-3/2}e^{-3/(8(v-s))}$. Use $1/(8(v-s))$ in the exponent to absorb the power, bound the remaining exponential by $e^{-1/(4h)}$, and integrate over $s<v\le h$. The second inequality follows from the inclusions.
\end{proof}

We explicitly calculate the case in which the time change in a passage with square cross-section is a power of a logarithm.

\begin{setting}[A passage in the upper half-space]\label{bm84:geom}
Let $T=1$, $d=m=3$, $b=0$, $\sigma=I_3$ and $a=(0,0,0)$. Fix $\nu>1/2$ and set
\begin{equation}\label{bm84:domain}
 \begin{aligned}
 \ell(t)&=1+\log(1/t),\qquad g(t)=\sqrt t\,\ell(t)^{-\nu}\quad(0<t\le1),\quad g(0)=0,\\
 D&=(-1,1)\times(0,2),\quad z_*=(0,1),\qquad G(0)=\{(x,y,z):z>0\},\\
 G(t)&=G(0)\setminus\bigl((-\infty,1]\times\partial(g(t)D)\bigr)\qquad(0<t\le1).
 \end{aligned}
\end{equation}
Use either a free terminal endpoint or the fixed interior endpoint $e=(0,0,3)$. Let $H_G$ be the survival probability up to time $1$ or $k_G(t,\cdot;1,e)$, respectively. The latter differs from the function in \eqref{bm81:poles} by a positive constant factor only, so $c_G=\nabla\log H_G$ is unchanged.
\end{setting}

\paragraph{Verification of the domain conditions.}
Each cross-section is open, and its parts communicate through $x>1$. At positive times relative openness of the space-time interior and exterior follows from continuous dilation of the closed wall and the fixed floor. At time zero the changes are confined to $0\le z\le2g(t)$. By $\{z>2g(t)\}\subset G(t)\subset\{z>0\}$ and the wall point $(0,0,2g(t))$, for small $h$ we have $M_{G,-}(h)=2g(h)=o(\sqrt h)$. Keeping the floor fixed and matching corresponding points on the three cross-sectional sides bounds the Hausdorff distance between the boundaries at $0<s<t$ by $\sqrt5(g(t)-g(s))$. Conversely, the distance from $(0,g(t),2g(t))$ to the earlier wall is $\sqrt5(g(t)-g(s))$. The transverse coordinates of the nearest point are those of the earlier upper right corner; for $s$ sufficiently close to $t$, the floor is farther away. From time zero the distance is bounded by the height $2g(t)$. Proposition~\ref{bm77:min} therefore gives
\[
 m_G^{\min}(t)=\sqrt5\,g'(t)
 =\sqrt5\,t^{-1/2}\ell(t)^{-\nu}\left(\tfrac12+\frac{\nu}{\ell(t)}\right)
 \quad\text{a.e.},\qquad \int_0^1 t^{-1}\ell(t)^{-2\nu}dt=\frac1{2\nu-1}.
\]
Write $Q^{\rm out}=Q_G$ for the law obtained in Theorem~\ref{bm83:exist}.

\begin{lem}[Position measures for survival in the passage]\label{bm84:square}
For $s>0$, let $P_s$ be the law of free Brownian motion started at $(0,g(s)z_*)$. Write $Y=(X^2,X^3)$ for the transverse coordinates and let $\tau$ be the first time at which $Y_v\notin g(v)D$. Set
\[
 \begin{aligned}
 \beta&=1+2\nu,\quad \lambda=\pi^2/4,\qquad
 I(s,t)=\int_s^t\frac{dr}{g(r)^2}
       =\frac{\ell(s)^\beta-\ell(t)^\beta}{\beta},\\
 d_s&=g(s)^{-1}e^{-\lambda I(s,1)},\qquad L(t)=g(t)e^{\lambda I(t,1)}.
 \end{aligned}
\]
For $0<s<t\le1$,
\begin{equation}\label{bm84:survive}
 C^{-1} L(t)\le d_s^{-1}P_s(\tau>t)\le C L(t).
\end{equation}
For fixed $t>0$, $d_s^{-1}P_s(Y_t\in\cdot,\tau>t)$ converges in total variation to a nonzero finite measure as $s\downarrow0$.
\end{lem}
\begin{proof}
Divide the transverse coordinates by $g(r)$ and change time to $u=I(s,r)$. The diffusion coefficient is then the identity matrix, and the drift is $-k(r)Z_u$, where $k(r)=g(r)g'(r)$. Indeed, the quadratic variation of each noise component is $du=dr/g(r)^2$. Use two-dimensional Brownian motion $Z$ started at $z_*$ as reference. The drift is bounded up to exit from $D$ for fixed $s>0$. Thus Girsanov's formula gives the following density on paths surviving until time $t$:
\begin{equation}\label{bm84:tilt}
 \frac{g(t)}{g(s)}
 \exp\left\{\frac{k(s)|z_*|^2-k(t)|Z_{I(s,t)}|^2}{2}
       +\frac12\int_s^t g(r)g''(r)|Z_{I(s,r)}|^2dr\right\}.
\end{equation}
Indeed, by $d|Z|^2=2Z\cdot dZ+2du$, writing $r(u)$ for the inverse of $u=I(s,r)$, the trace term is $\int_0^{I(s,t)}k(r(u))\,du=\log(g(t)/g(s))$, and for the quadratic term use $dk-k^2du=gg''dr$. Here
\[
 k(r)=\ell(r)^{-2\nu}(1/2+\nu/\ell(r)),\qquad
 g(r)g''(r)=r^{-1}\ell(r)^{-2\nu}
       \left(-\tfrac14+\frac{\nu(\nu+1)}{\ell(r)^2}\right).
\]
Hence $k(s)\to0$, $\int_0^\delta|gg''|dr\le C\ell(\delta)^{1-2\nu}\to0$, and the exponential factor is bounded above and below by positive constants. This is where $\nu>1/2$ is used.

Multiplying the sine series of the killed densities on the two intervals of length $2$, the eigenvalues in the killed density $k^D_u$ on the square are $\pi^2(n^2+m^2)/8$, $n,m\ge1$. Each normalized eigenfunction on either interval has squared integral $1$ and absolute value at most $1$. Therefore
\[
 e^{\lambda u}k^D_u(z_*,w)\longrightarrow
 \prod_{j=1}^2\cos(\pi(w_j-z_{*,j})/2)
\]
uniformly for $w\in D$; indeed, the rest of the series decays exponentially for $u\ge1$. For short times, monotonicity of the survival probability from the center gives two-sided bounds by positive constant multiples of $e^{-\lambda u}$ for all times. Together with \eqref{bm84:tilt} this yields \eqref{bm84:survive}.

Let $s<\delta<t$ and omit the initial-point term and the integral up to $\delta$ from the exponent in \eqref{bm84:tilt}. The uniform estimate above bounds the error in total variation after normalization by $C L(t)\ell(\delta)^{1-2\nu}$. The remaining measure is obtained by composing
$e^{\lambda I(s,\delta)} k^D_{I(s,\delta)}(z_*,w)dw$
with the finite kernel given by the killed path from time $\delta$, multiplied by the remaining exponential and $g(t)e^{\lambda I(\delta,1)}$, and then rescaling the terminal position by $g(t)$. For fixed $\delta,t$, this kernel has uniformly bounded mass and is independent of $s$. First let $s\downarrow0$ and then $\delta\downarrow0$ to see that the measures are Cauchy in total variation. Nonzero mass follows from \eqref{bm84:survive}.
\end{proof}

\begin{prop}[A continuous entrance from the passage and the squared conditioning drift]\label{bm84:inside}
For the free terminal endpoint in Setting~\ref{bm84:geom}, condition $P_s$ on survival in $G$ up to time $1$. For the fixed interior terminal endpoint $e$, use the free bridge from $\xi_s=(0,g(s)z_*)$ at time $s$ to $e$ at time $1$, conditioned on survival in $G$. The resulting law, extended constantly up to $s$, converges weakly on continuous path space to a law $Q^{\rm in}$ as $s\downarrow0$. Its restrictions to each $[l,1]$, $0<l<1$, converge in total variation. Set
\[
 E_h=\{Y_v\in g(v)D\ (0<v\le h)\}.
\]
For sufficiently small $h>0$,
\begin{equation}\label{bm84:energy}
 Q^{\rm in}(E_h)\ge1-Ce^{-c/h},\qquad
 \mathbb E_{Q^{\rm in}}\int_h^{1/2}|c_G(v,X_v)|^2dv\le C\ell(h)^\beta .
\end{equation}
\end{prop}
\begin{proof}
Let $\zeta$ be the first hitting time of $1$ by $X^1$. Before this time survival requires the transverse coordinates to remain in the square. If $\tau>h$, the path survives up to $h$ regardless of the first coordinate. Conversely, if $\tau\le h$ and the path survives in the actual domain, the first coordinate must exceed $1$ upon transverse exit, so $\zeta<\tau$. For $d_s,L$ in \eqref{bm84:survive}, we have $\log^+ L(v)\le C\ell(v)^\beta=o(1/v)$. Thus Auxiliary Lemma~\ref{bm90:hit} gives
\begin{equation}\label{bm84:escape}
 d_s^{-1}P_s\{\zeta\le h,\ \tau>\zeta\}
 \le C\int_s^h L(r)(r-s)^{-3/2}e^{-1/(2(r-s))}dr
 \le C'e^{-c/h}.
\end{equation}
In particular, $L$ is positive, continuous and diverges to infinity as $v\downarrow0$, so $\inf_{0<v\le1}L(v)>0$. Hence \eqref{bm90:bounds} bounds the free survival probability in the actual domain up to time $h$ above and below by positive constant multiples of $d_sL(h)$, uniformly for $0<s<h\le1$. Survival after $\zeta$ has probability at most $1$. Even for the fixed endpoint, $X^1_\zeta=1$ implies that the distance from $X_\zeta$ to $e$ is at least $1$, so the future density is bounded by
$C(1-\zeta)^{-3/2}\exp(-1/(2(1-\zeta)))$.
Consequently the bound in \eqref{bm84:escape} applies with either terminal weight. For the fixed endpoint, decomposition at the stopping time follows by using the free bridge density relative to the free law up to $h<1$ and applying the strong Markov property to multiply by the remaining survival density.

Divide the survival-position measure at $t<1$ by $d_s$. Let $s<h<t$. Restricted to $\zeta>h$, the measure at time $h$ is the product of the normalized measure in Lemma~\ref{bm84:square} and the density of the first coordinate killed at $1$. The latter is the difference, at $x$ and $2-x$, of centered Gaussian densities with time $h-s$, for $x<1$; it converges in $L^1$ as $s\downarrow0$. By composing with the survival kernel from $h$ and using \eqref{bm84:escape}, we obtain a total variation limit $R_t$ even after removing the restriction. Splitting into $\zeta>t$ and its complement gives
\[
 \|R_t\|\le C(1+L(t)),\qquad
 R_t(dy)=\int_{G(u)}R_u(dx)k_G(u,x;t,y)dy\quad(0<u<t<1).
\]
For the upper bound, extend the integral in \eqref{bm84:escape} to $1$. The limit of the part with $\zeta>t$ is a nonzero measure concentrated in the interior. Thus
$Z=\int_{G(t)}H_G(t,y)R_t(dy)$ is positive and finite, and by kernel composition it is independent of $t$. Specifically, cutting at $t=1/2$ and writing $\xi_s=(0,g(s)z_*)$ gives
\[
 d_s^{-1}H_G(s,\xi_s)\longrightarrow Z,\qquad
 \tfrac12 Z d_s\le H_G(s,\xi_s)\le 2 Z d_s
 \quad\text{(for sufficiently small $s$)}.
\]
For the fixed endpoint, $H_G$ is the terminal density, and the survival probability of the bridge is this quantity divided by the free terminal density. The latter converges to a positive finite limit as $s\downarrow0$. Consequently the error in \eqref{bm84:escape} remains bounded by $Ce^{-c/h}$ after normalization to probability.

For any $l>0$, compose the measures converging to $R_l$ with the survival path kernel from $l$ under the terminal condition. For a fixed endpoint, use the kernel of surviving bridges multiplied by the free terminal density. The total mass $H_G(l,\cdot)$ is bounded, yielding total variation convergence on $[l,1]$ after normalization. For $s<h<1/2$, if $\zeta>h$, the transverse coordinates of a surviving path are bounded by $C g(h)$ up to time $h$. By independence and the upper bound on the future mass at time $h$, the normalized mass of the part on which the absolute value of the first coordinate exceeds $\epsilon>0$ before $h$ is bounded by
$C L(h)e^{-\epsilon^2/(2h)}$.
This vanishes as $h\downarrow0$, as does the contribution of $\zeta\le h$ by \eqref{bm84:escape}. Thus oscillations at the initial endpoint are controlled; together with convergence on closed interior strips this gives tightness on the entire interval. Continuity and the laws on closed strips determine the limit, which attains the prescribed endpoints and is simultaneously in the interior at all positive times. Apply total variation convergence to survival within the square on each $[l,h]$ and let $l\downarrow0$ to obtain the first inequality in \eqref{bm84:energy}.

Finally, take $R_t$ as the initial-end measure in \eqref{bm76:law} and $Z$ as the joining mass. Composition of the kernels on the central interval gives the same conditional law given the past. Continuity of $H_G$ and its spatial gradient on each interior interval follows from Auxiliary Lemma~\ref{bm68:grad}. Here $\log L(s)$ has order $\ell(s)^\beta$, and no polynomial upper bound on $\|R_s\|$ is assumed. Since $\|R_s\|<\infty$ and $\sup_{G(t)}H_G(t,\cdot)<\infty$ for each $0<s<t<1$, applying the interior-interval conclusion of Corollary~\ref{bm87:stop} identifies the interior conditioning drift as $c_G$ and the rate of quadratic covariation as $I_3$. By \eqref{bm76:energy},
\[
 \tfrac12\mathbb E_{Q^{\rm in}}\int_u^v |c_G(r,X_r)|^2dr
 \le \log\frac{\sup_{G(v)}H_G(v,\cdot)\,\|R_u\|}{Z}.
\]
Taking $u=h$, $v=1/2$ gives the second inequality in \eqref{bm84:energy}. For $u=1/2$, $v=1-h$, the free upper bound gives $C(1+|\log h|)$ as an upper bound on the right-hand side.
\end{proof}

\begin{thm}[Distinct laws with finite integrals for all $1\le q<2$]\label{bm84:sharp}
Under either terminal condition in Setting~\ref{bm84:geom}, $Q^{\rm out},Q^{\rm in}$ are mutually singular laws of admissible weak solutions of the same equation
\[
 X_t=W_t+\int_0^t\nabla\log H_G(v,X_v)\,dv,\qquad X_0=0.
\]
Both satisfy $\mathbb E\int_0^1 |c_G(v,X_v)|^q\,dv<\infty$ for every $1\le q<2$. Moreover, for $q$ sufficiently close to two, with $\beta=1+2\nu>2$,
\begin{equation}\label{bm84:rates}
 \begin{aligned}
 J_{G,Q^{\rm out}}(q;1)&\le C(2-q)^{-1},\\
 c(2-q)^{-\beta}\le J_{G,Q^{\rm in}}(q;1/2)
 &\le J_{G,Q^{\rm in}}(q;1)\le C(2-q)^{-\beta}.
 \end{aligned}
\end{equation}
Here $J_{G,P}(q;1)$ denotes the integral with upper limit $1$.
\end{thm}
\begin{proof}
The first inequality follows from Theorem~\ref{bm84:select} and the terminal-end estimate. For the second upper bound, use General Lemma~\ref{bm84:sum} with exponent $\beta=1+2\nu$ for the accumulated initial-end estimate in Proposition~\ref{bm84:inside} and with exponent $1$ for the terminal-end logarithmic estimate. Thus the integrals are finite under $Q^{\rm in}$ for every $1\le q<2$. In particular, absolute integrability holds for $q=1$, and
$W_t=X_t-\int_0^t c_G(v,X_v)dv$ is continuous up to both endpoints. In the interior, the preceding proposition and L\'evy's characterization applied to the continuous local martingale starting at $u$ show that for $0<u<v<1$, $W_v-W_u$ is a centered Gaussian increment with covariance $(v-u)I_3$, independent of the past. Continuity extends the finite-dimensional distributions to both endpoints; bounded convergence also extends the identities for conditional characteristic functions. At time zero first use the raw coordinate filtration, and then pass to its usual augmentation by approaching from the right. Thus $Q^{\rm in}$ is the law of an admissible weak solution of the same equation.

\emph{Cost of staying in the passage.}
Take $0<h\le1/2$ sufficiently small. Since $g(h)^2/h=\ell(h)^{-2\nu}\to0$, we have $\ell(h)^{2\nu}/4\le\lfloor h/(2g(h)^2)\rfloor\le\ell(h)^{2\nu}/2$. In $[h/2,h]$ take
$N_h=\lfloor h/(2g(h)^2)\rfloor$ consecutive intervals of length $g(h)^2$. In any weak realization, the number of intervals over which the absolute increment of $W^2$ exceeds $3g(h)$ has a binomial distribution with success probability $p_0=\mathbb P(|W_1^2|>3)>0$. By the variance estimate, the probability that this number is less than $p_0 N_h/2$ is at most $C/N_h$. On $E_h$, all corresponding increments of $X^2$ have absolute values at most $2g(h)$. Thus, outside this exceptional event, on $E_h$,
\begin{equation}\label{bm84:cost}
 \int_{h/2}^h |c_G(v,X_v)|dv\ge c\,h/g(h),\qquad
 \int_{h/2}^h |c_G(v,X_v)|^q dv\ge c'\,h^{1-q/2}\ell(h)^{\nu q}
\end{equation}
for small $h$. The second bound follows from H\"older's inequality in time, with constants uniform over $1\le q\le2$. This argument does not invoke independence of Brownian increments after conditioning on $E_h$.

Under $Q^{\rm in}$, by \eqref{bm84:energy} and $N_h\to\infty$, the preceding lower bound holds with probability at least $1/2$ for sufficiently small $h$. With $n=\lfloor(2-q)^{-1}\rfloor$, $h=2^{-j}$, $n\le j<2n$, we have $2^{-j(1-q/2)}\ge1/2$ and $\ell(2^{-j})\ge n\log2$. Summing expectations of the second inequality over these $n$ strips with disjoint interiors gives $J_{G,Q^{\rm in}}(q;1/2)\ge c n^{1+\nu q}$. Since $n^{-\nu(2-q)}\to1$, we obtain \eqref{bm84:rates}.

\emph{Distinction by an initial event.}
Write $E=\bigcup_{k\ge2}E_{2^{-k}}$. Then $Q^{\rm in}(E)=1$. Each $E_h$ is expressed using the open survival events on $[l,h]$ for a countable sequence $l\downarrow0$. The quantities $N_{2^{-j}}$ are bounded above and below by positive constant multiples of $j^{2\nu}$, so $\sum_j 1/N_{2^{-j}}$ converges after omitting finitely many initial terms. Consequently, in any weak realization, by the Borel--Cantelli lemma, \eqref{bm84:cost} holds almost surely on $E$ for all sufficiently large $j$. Taking $q=2$ and summing the valid terms for $j=1,\ldots,n-1$ gives
\[
 \liminf_{n\to\infty} n^{-\beta}
       \int_{2^{-n}}^{1/2}|c_G(v,X_v)|^2dv\ge c>0
 \quad\text{a.s. on } E .
\]
On the other hand, under $Q^{\rm out}$ the nonnegative random variables on the left have expectations $O(n^{1-\beta})$ by \eqref{bm83:log}. Fatou's lemma yields $Q^{\rm out}(E)=0$.
\end{proof}

\begin{cor}[Sharpness of the selection exponent for square-integrable boundary speed]\label{bm84:limit}
In Setting~\ref{bm84:data}, assume that at the initial endpoint the local minimal speed satisfies the time-$L^2$ condition in Corollary~\ref{bm80:actual}. The condition
\[
 \liminf_{q\uparrow2}(2-q)^\gamma J_{G,P}(q;b_0)<\infty
\]
is equivalent to $P=Q_G$ for every exponent $1\le\gamma\le2$. For any $\gamma>2$, requiring even that the left-hand side be zero does not suffice over the entire class.
\end{cor}
\begin{proof}
For $1\le\gamma\le2$, use the two criteria of Theorem~\ref{bm84:select} to sandwich this condition. For fixed $\gamma>2$, choose a domain with $1/2<\nu<(\gamma-1)/2$. By \eqref{bm84:rates}, the product tends to zero under $Q^{\rm in}$, although $Q^{\rm in}\ne Q_G$.
\end{proof}

\paragraph{Mixture coefficients for entrance laws.}
The set of admissible weak solution laws for the same coefficients and future function is convex. Indeed, give the disjoint union of two stochastic bases the prescribed weights. Since future Brownian increments are independent of the past and have the same law on each component, the resulting driving process is Brownian for the disjoint-union filtration. The integral equation and integrability hold on each component. Corollary~\ref{bm88:split} implies that $Q_G$ is an extreme point of this convex set: if a nontrivial convex combination equals $Q_G$, then both components give probability $1$ to $\mathcal E_G$.

In Setting~\ref{bm84:geom}, $Q_G=Q^{\rm out}$ for both the free and fixed interior terminal endpoints. Under $Q^{\rm in}$, the third coordinate is less than $2g(s)$ for all sufficiently small $s>0$, so $\delta_G(0,X_s)<2g(s)=M_{G,-}(s)\le K_- M_{G,-}(2s)$. Thus, for $0\le p\le1$,
\[
 P_p=pQ^{\rm out}+(1-p)Q^{\rm in},\qquad
 P_p(\mathcal E_G)=P_p(F_G^H)=p,\qquad d_{\rm TV}(P_p,Q_G)=1-p .
\]
Here $F_G^H$ is the event in Corollary~\ref{bm98:residual}. Even with $\nu$ and the terminal condition fixed, varying $p$ produces a continuum of distinct laws. Theorem~\ref{bm84:sharp} and linearity of expectation give $J_{G,P_p}(q;1)<\infty$ under each law for all $1\le q<2$.

Consequently, for the law inside the passage, $D_{G,j}/(j\log 2)\to+\infty$, whereas for the law outside the passage its upper limit is finite. Their drift coefficients are identical. In contrast, when $M_{G,-}(h)=O(h)$, Theorem~\ref{bm83:unique} ensures that every candidate gives probability $1$ to $\mathcal E_G$.

\subsection{Distinct limits of interior approximations at a fixed time under a square-root width}\label{bm85:counter}
We show that the horizontal starting position can determine the entrance law when survival probabilities above and below a wall decay at different rates. We first consider the vertical component alone.

\par\smallskip\noindent\refstepcounter{theorem}\label{bm85:ou}\textbf{Auxiliary Lemma~\thetheorem\quad Survival time above and below a square-root wall}\par\nobreak
Let $Z$ be a one-dimensional standard Brownian motion (with arbitrary starting value), and let $0<u\le v$. Given $Z_u/\sqrt u=z$, denote by $p_I(u,v;z)$ the probability that $Z_r/\sqrt r\in I$ for $u\le r\le v$. Fix $\kappa>0$ and let $I$ be either $I_-=(0,\kappa)$ or $I_+=(\kappa,\infty)$. Then
\[
 \lambda_\pm>0,\qquad
 \inf_{z\in J}p_{I_\pm}(u,v;z)\ge c_J (u/v)^{\lambda_\pm}
\]
for each compact subinterval $J\subset I_\pm$. Moreover, writing $\gamma$ for the standard normal distribution, for every nonnegative $f\in L^2(\gamma)$,
\begin{equation}\label{bm85:ouupper}
 \int_{I_\pm} f(z)p_{I_\pm}(u,v;z)\gamma(dz)
 \le C\|f\|_{L^2(\gamma)}(u/v)^{\lambda_\pm}.
\end{equation}
\begin{proof}
On the logarithmic clock $\log(r/u)$, the standardized position started at $z$ has, after elapsed time $b$, a normal distribution with mean $e^{-b/2}z$ and variance $1-e^{-b}$. The free transition density $k$ with respect to $\gamma$ for elapsed time $1$ is, with $\rho=e^{-1/2}$,
\[
 k(x,y)=(1-\rho^2)^{-1/2}
 \exp\{(2\rho xy-\rho^2(x^2+y^2))/(2(1-\rho^2))\}.
\]
It is symmetric, and the quadratic form in the exponent of $k^2\,d\gamma\,d\gamma$ is negative definite in both the $x+y$ and $x-y$ directions. Thus $k\in L^2(\gamma\otimes\gamma)$. Let $K_I$ be the operator for elapsed time $1$ killed outside $I$. Its density is bounded by $k$, and symmetry follows by time reversal of the stationary Gaussian process: the stationary covariance is $e^{-|b-c|/2}$, and survival is invariant under reversal of continuous paths. Hence $K_I$ is compact and self-adjoint, and is positive semidefinite because it is the square of the corresponding operator for elapsed time $1/2$. The killed density has a uniform positive lower bound between any two points in a compact subinterval of $I$. Indeed, in the original Brownian time interval $[1,\exp(1)]$, one can linearly interpolate the two standardized points, multiply the interpolating path by $\sqrt r$, and take a tube of uniform width around that path.

The operator norm $r_I$ is positive and has a normalized nonnegative eigenfunction $\phi_I$. In fact, replacing an eigenfunction for the maximal eigenvalue by its absolute value cannot decrease the quadratic form. Positivity of the density gives $\phi_I>0$ almost everywhere, and $K_I1<1$ at every point; taking the inner product with $\phi_I$ gives $r_I<1$. Define $\lambda_\pm=-\log r_{I_\pm}$.

For integers $n\ge0$, $\|K_I^n1\|_2\le r_I^n$. For the lower bound, take a compact subinterval $J'$ of positive length containing $J$. For $z\in J$,
\[
 K_I^{n+1}1(z)\ge c_{J'}\langle\mathbf1_{J'},K_I^n\mathbf1_{J'}\rangle
 \ge c_{J'}r_I^n\langle\mathbf1_{J'},\phi_I\rangle^2 .
\]
Sandwiching $\log(v/u)$ between integers and using monotonicity of survival gives both estimates.
\end{proof}

\par\smallskip\noindent\refstepcounter{theorem}\label{bm100:ou}\textbf{Auxiliary Lemma~\thetheorem\quad Limit of the terminal position killed at a square-root wall}\par\nobreak
Write $K_I(b)$, $b\ge0$, for the killed operator on the logarithmic clock in Auxiliary Lemma~\ref{bm85:ou}. Thus $K_I(1)=K_I$ and $\lambda(I)=-\log r_I$. In the operator norm of $L^2(I,\gamma)$,
\begin{equation}\label{bm100:rank}
 e^{\lambda(I)b}K_I(b)\longrightarrow
 \Pi_I,\qquad \Pi_I f=\langle f,\phi_I\rangle\phi_I
 \quad (b\to\infty).
\end{equation}
In particular, if initial densities $f_n$ converge to $f$ in $L^2(\gamma)$ and $b_n\to\infty$, the survival position measures at time $b_n$, multiplied by $e^{\lambda(I)b_n}$, converge in total variation to $(\Pi_I f)\gamma$.
\begin{proof}
The maximal eigenspace of $K_I$ is one-dimensional. Indeed, if a real eigenfunction orthogonal to $\phi_I$ has the same eigenvalue, its positive and negative parts are both nonzero, so positivity of the kernel makes the quadratic form strictly larger upon taking its absolute value. Each $K_I(b)$ is self-adjoint by the same time-reversal argument as in Auxiliary Lemma~\ref{bm85:ou}, and is a contraction by Jensen's inequality and the free stationary distribution. Since it commutes with $K_I$, we have $K_I(b)\phi_I=c(b)\phi_I$, where $0<c(b)\le1$, $c(b+d)=c(b)c(d)$ and $c(1)=r_I$, implying $c(b)=e^{-\lambda(I)b}$. Indeed, $c\le1$ implies that $c$ is nonincreasing, so the identity at rational times extends to all times. By self-adjointness, the orthogonal complement of $\phi_I$ is invariant under every $K_I(b)$. On that complement, compactness and positive semidefiniteness give a norm $r'_I<r_I$ for $K_I$. For $b=m+\theta$, $m=\lfloor b\rfloor$, $0\le\theta<1$, we thus have on that complement
\[
 \|e^{\lambda(I)b}K_I(b)\|\le
 e^{\lambda(I)\theta} r_I^{-m}(r'_I)^m .
\]
Hence the norm of the difference in \eqref{bm100:rank} is bounded by $e^{\lambda(I)}(r'_I/r_I)^{\lfloor b\rfloor}$. Self-adjointness gives the same operator for densities, and $\gamma(I)\le1$ yields the conclusion.
\end{proof}

\par\smallskip\noindent\refstepcounter{theorem}\label{bm90:gap}\textbf{Auxiliary Lemma~\thetheorem\quad Difference of exponents above and below a square-root wall}\par\nobreak
The single-interval estimates in Auxiliary Lemma~\ref{bm85:ou} hold for arbitrary $\kappa>0$. Writing the exponents as $\lambda_\pm(\kappa)$, we have
\begin{equation}\label{bm90:threshold}
 \kappa\ge \kappa_{\rm H}:=\sqrt{3+\sqrt6}
 \quad\Longrightarrow\quad
 \lambda_-(\kappa)+\tfrac12<2\le\lambda_+(\kappa).
\end{equation}
\begin{proof}
Write $\lambda(I)=-\log\|K_I\|$ for the exponent of $I$. For open intervals $I\subset J$ with $J\setminus I$ containing an open interval, $\lambda(J)<\lambda(I)$. Indeed, if $f$ is the positive normalized eigenfunction of $I$ extended by zero, then
$\langle f,K_J f\rangle\ge\langle f,K_I f\rangle=\|K_I\|$.
Equality of the norms would make $f$ an eigenfunction for the maximal eigenvalue of $K_J$, contradicting positivity of $K_J f$ throughout $J$.

Put $P_3(x)=3x-x^3,\ P_4(x)=x^4-6x^2+3$. These are positive on $I_3=(0,\sqrt3)$ and $I_4=(\kappa_{\rm H},\infty)$, respectively, and vanish at their finite boundaries. For $j=3,4$, It\^o's formula gives zero drift for $r^{j/2}P_j(Z_r/\sqrt r)$. All positive moments of the maximum of Brownian motion on $[1,\exp(1)]$ are finite, permitting stopping at the first exit of the standardized position from $I_j$ or at $\exp(1)$, whichever occurs first. Hence $K_{I_j}P_j=e^{-j/2}P_j$. Since $P_j\in L^2(\gamma)$ on $I_j$ and its inner product with the positive maximal eigenfunction is positive, $\lambda(I_j)=j/2$. Interval inclusion and $\kappa_{\rm H}>\sqrt3$ imply \eqref{bm90:threshold}.
\end{proof}

\begin{setting}[A wall with windows opening for short intervals]\label{bm85:geom}
Let $T=1$, $d=m=2$, $b=0$, $\sigma=I_2$, with starting point the origin and free terminal endpoint. Fix $\kappa\ge \kappa_{\rm H}$ from \eqref{bm90:threshold} and set
\[
 t_j=16^{-j},\quad x_j=2^{-j}=t_j^{1/4},\quad
 w_j(t)=\sqrt{t_j}\bigl(1-2|t/t_j-3/2|\bigr)_+
 \quad(j\ge4).
\]
Let $G(0)=\{(x,z):z>0\}$ and, for $0<t\le1$,
\begin{equation}\label{bm85:domain}
 G(t)=\{z>0\}\setminus
 \{(x,\kappa\sqrt t):x\le1,\ |x-x_j|\ge w_j(t)\ \text{for all } j\ge4\}.
\end{equation}
Write $X=(Y,Z)$ for the horizontal and vertical coordinates. Let $P_n^+,P_n^-$ be the free Brownian laws started at time zero from
\[
 a_n^+=(0,\sqrt{t_n}),\qquad a_n^-=(x_n,\sqrt{t_n}),
\]
respectively. Denote survival in the interior from time zero to $v$ by $E(v)$, and put $Q_n^\pm=P_n^\pm(\cdot\mid E(1))$.
\end{setting}

\paragraph{Distance and connectedness.}
In every cross-section the upper and lower parts are connected through $x>1$. At positive times the removed wall is relatively closed; as time tends to zero the wall approaches the floor. The open exterior is $z<0$, and the interior and exterior satisfy relative openness. The boundary consists of the floor and the wall at height $\kappa\sqrt t$. From $\{z>\kappa\sqrt t\}\subset G(t)\subset G(0)$ and the wall at $x=0$, we obtain $M_{G,-}(h)=\kappa\sqrt h$ for small $h$. In fact the Hausdorff distance between boundaries at any two times is bounded by $(\kappa+2)\sqrt{|t-s|}$. The difference of each $w_j$ is bounded by $\min(\sqrt{t_j},2|t-s|/\sqrt{t_j})$, and at most one window is open at any time. If a corresponding horizontal position belongs to a window at the other time, its distance to the edge of the window is at most the increase in its half-width. At time zero compare with the floor. No matter how small a fixed box is chosen, at sufficiently small positive times it contains a portion of the wall with interior on both sides; hence no common graph representation exists.

\begin{thm}[Two entrance laws from approximations at time zero]\label{bm85:split}
The sequences $Q_n^\pm$ in Setting~\ref{bm85:geom} converge weakly on the continuous-path space, and their restrictions to each $[l,1]$, $0<l<1$, converge in total variation. Moreover,
\begin{equation}\label{bm100:equiv}
 t_n^{-\lambda_\pm}P_n^\pm(E(1))\longrightarrow c_\pm\in(0,\infty).
\end{equation}
The two limiting laws are mutually singular. Both are laws of admissible weak solutions to
\[
 X_t=W_t+\int_0^t\nabla\log H_G(v,X_v)dv,\qquad X_0=0
\]
with $H_G(s,x)=P_{s,x}\{X_v\in G(v),\ s\le v\le1\}$, and satisfy \eqref{bm83:log} for each $0<b_0<1$. Thus allowing arbitrary finite constants in \eqref{bm85:width} cannot guarantee a limit common to all interior approaches even at fixed endpoint time.
\end{thm}
\begin{proof}
\emph{Survival lower bound.}
Write $u=t_n$. First we prove
\begin{equation}\label{bm85:base}
 P_n^\pm(E(1))\ge c u^{\lambda_\pm}.
\end{equation}
Rescale the first interval of length $2u$ by dividing time by $u$ and space by $\sqrt u$, with horizontal origin at each starting point. Opening other windows does not remove points from either the upper or the lower interior. For the upper sequence, take a continuous path starting at height $1$, passing above $\kappa\sqrt r$ and having standardized height at time $2$ in a fixed compact subinterval of $I_+$; height $1+\kappa\sqrt r$ suffices. For the lower sequence, keep the horizontal position zero and use height $1+\kappa\sqrt r$ until $5/4$, continuously change the height to $\kappa\sqrt r/2$ between $5/4$ and $7/4$, then maintain that height relative to the wall. The open window has rescaled half-width at least $1/2$ throughout this middle interval. Both paths therefore have a fixed thin uniform neighborhood contained in the survival event, and Brownian motion has positive probability independent of $n$ of remaining in it (by polygonal approximation and positivity in balls). After $2u$, it suffices to stay in the corresponding vertical interval. Auxiliary Lemma~\ref{bm85:ou} then gives \eqref{bm85:base}.

\emph{Opportunities to cross the wall.}
For $P_n^+$ consider the first surviving contact $Z_r=\kappa\sqrt r$ after time zero, and for $P_n^-$ the first such contact after $2u$. Equality at time $2u$ has probability zero. This contact can occur only in a window or where $Y_r>1$. For $0<h\le1$, write $B_n^\pm(h)$ for the event that the corresponding contact occurs by $h$ with survival until contact. Then
\begin{equation}\label{bm85:hit}
 P_n^\pm(B_n^\pm(h))\le C u^{\lambda_\pm}\exp(-c/\sqrt h).
\end{equation}
Indeed, a contact in window $j$ requires $t_j\le h$, and for the lower sequence also $j<n$. The distance from the horizontal starting point to the window is at least $x_j-\sqrt{t_j}$ for the upper sequence and at least $x_j/2-\sqrt{t_j}\ge 7x_j/16$ for the lower one. The probability of the required horizontal displacement by $2t_j$ is therefore at most $C\exp(-c/\sqrt{t_j})$.

Before contact, the vertical position stays above the wall for the upper sequence. For the lower sequence, after $2u$ the standardized vertical position remains in one of the two intervals. Thus the probability of the necessary vertical conditions up to any pre-contact time $v$ is bounded by
\[
 C\min\{1,(u/v)^{\lambda_\pm}\}.
\]
For $v\ge2u$, discard the constraints up to $2u$ and use \eqref{bm85:ouupper}, since the law $N(1/\sqrt2,1)$ of $Z_{2u}/\sqrt{2u}$ has a density in $L^2(\gamma)$. For the lower sequence, add the bounds for the two intervals using $\lambda_-<\lambda_+$. For $v<2u$, increase the constant. Explicitly, the Gaussian density ratio is $\exp(z/\sqrt2-1/4)$, whose squared integral is $e^{1/2}$. For windows set $v=t_j$ and multiply the independent horizontal and vertical bounds. Contacts with $Y_r>1$ are grouped into $r\in[v,2v]$, $v=2^{-k-1}h$, $k\ge0$; the horizontal bound is then $C e^{-c/v}$. For the lower sequence with $v<2u$, no vertical restriction is needed. Consequently
\[
 P_n^\pm(B_n^\pm(h))\le C u^{\lambda_\pm}
 \left(\sum_{t_j\le h}t_j^{-\lambda_\pm}e^{-c/\sqrt{t_j}}
 +\sum_{k\ge0}(2^{-k-1}h)^{-\lambda_\pm} e^{-c2^{k+1}/h}\right).
\]
Absorbing powers into half of the exponential and summing over geometrically decreasing times yields \eqref{bm85:hit}.

\emph{Mass and oscillation near the endpoint.}
The same vertical upper bound applies to the contact-free contribution, hence
\begin{equation}\label{bm85:mass}
 \frac{P_n^\pm(E(h))}{P_n^\pm(E(1))}\le C h^{-\lambda_\pm}\qquad(0<h\le1).
\end{equation}
In fact, uniformly in $n\ge4$ and $0<h\le1$,
\begin{equation}\label{bm90:both}
 c_\kappa\min\{1,(u/h)^{\lambda_\pm}\}
 \le P_n^\pm(E(h))\le C_\kappa\min\{1,(u/h)^{\lambda_\pm}\}.
\end{equation}
For the lower bound, when $h\ge2u$, use the initial tube followed by survival in the same vertical interval until $h$; when $h<2u$, use only the tube up to $2u$. For the upper bound, when $h\ge2u$ add \eqref{bm85:hit} and the contact-free part, while for $h<2u$ use $1\le 2^{\lambda_\pm}\min\{1,(u/h)^{\lambda_\pm}\}$. Thus the ratio in \eqref{bm85:mass} is bounded above and below by positive constant multiples of $(h\vee u)^{-\lambda_\pm}$. Under $Q_n^\pm$, the probability that the maximum displacement from the starting point by $h$ exceeds $r\ge\sqrt h$ is at most $C h^{-\lambda_\pm}e^{-c r^2/h}$. Indeed, apply \eqref{bm85:mass} up to the left endpoint of each band $[2^{-j-1}h,2^{-j}h]$ of length $2^{-j-1}h$, then discard the subsequent conditioning and assign threshold $c_0 r2^{-j/4}$ for the maximal displacement within the band. Choose $c_0$ so that the sum of the thresholds is less than $r$; the resulting sum is bounded by
$C h^{-\lambda_\pm}\sum_j 2^{j\lambda_\pm}\exp(-c2^{j/2}r^2/h)$.

\emph{Convergence along each full sequence.}
Fix the sign and abbreviate $\lambda=\lambda_\pm$. For $0<l\le1$, we prove total variation convergence of
\[
 \widetilde R_{n,l}(dx)=u^{-\lambda}P_n^\pm(X_l\in dx,E(l)).
\]
Fix $0<h<l$, with $2u<h$. Up to $2u$, close all windows for the upper sequence and keep only window $n$ for the lower sequence, extending the wall infinitely in both horizontal directions. From $2u$ to $h$, use an infinite wall with all windows closed. From $h$ onward use the original domain. Positions on the wall at switching times have probability zero.

The change in free survival mass caused by the first modification is at most $Ce^{-c/\sqrt u}$. Indeed, only windows with $j\ge n$ can open. For the upper sequence sum the horizontal estimates of \eqref{bm85:hit}; for the lower sequence all windows with $j>n$ are at distance at least $x_n/3$ from $x_n$, so the maximal displacement up to $2u$ suffices. The probability of reaching $Y>1$ is at most $Ce^{-c/u}$. Paths remaining after the first modification are original surviving paths, so the error from the second modification is bounded by \eqref{bm85:hit}. The upper sequence has already stayed above the wall up to $2u$. Thus the total variation error after normalization is at most
\begin{equation}\label{bm100:cut}
 C u^{-\lambda}e^{-c/\sqrt u}+C e^{-c/\sqrt h}.
\end{equation}

Let the initial horizontal value be $y_n$ ($0$ for the upper sequence and $u^{1/4}$ for the lower one). Write $\eta^\pm(dp,dz)$ for the finite measure of
$((Y_{2u}-y_n)/\sqrt u,Z_{2u}/\sqrt{2u})$ restricted to survival up to $2u$ under the modifications. The rescaled window and wall are fixed, so this measure is independent of $n$. Its marginal density $f^\pm$ in $z$ with respect to $\gamma$ is bounded by $\exp(z/\sqrt2-1/4)$, and $f^+$ is concentrated on $I_+$. The tube underlying \eqref{bm85:base} gives $\langle f^\pm,\phi_{I_\pm}\rangle>0$ (inner products on corresponding intervals).

The two coordinates can be dependent at $2u$ after the modification; replace only the horizontal transition after $2u$. Writing $\Gamma_2=N(0,2)$, independence of coordinates under the free law gives
\[
 \eta^\pm(dp,dz)\le
 \Gamma_2(dp)\exp(z/\sqrt2-1/4)\gamma(dz).
\]
Set $d_n(p)=\|N(y_n+\sqrt u\,p,h-2u)-N(0,h)\|_{\rm TV}$. If $u<h/4$, then
\[
 d_n(p)\le C\left(\frac{|y_n|+\sqrt u\,|p|}{\sqrt h}+\frac{u}{h}\right).
\]
Indeed, the $L^1$ norms of the partial derivatives of the normal density of mean $m$ and variance $v$ with respect to $m,v$ are $\mathbb E|Z_*|/\sqrt v$, $\mathbb E|Z_*^2-1|/(2v)$, respectively, for a standard normal variable $Z_*$. Integrate with $v\ge h/2$.

Let $I$ be one of $I_+,I_-$ on which $f^\pm$ has positive mass. On $[2u,h]$ with all windows closed, conditional on the starting point the kernel is the product of the horizontal transition and the killed vertical kernel. Thus, by \eqref{bm85:ouupper}, the error after normalization from replacing the horizontal transition by $N(0,h)$ in the contribution from $I$ is bounded by
\begin{align*}
 &u^{-\lambda}\int_{\mathbb R\times I} d_n(p)p_I(2u,h;z)\,\eta^\pm(dp,dz)\\
 &\quad\le C(2/h)^{\lambda(I)}u^{\lambda(I)-\lambda}
 \left(\frac{|y_n|+\sqrt u}{\sqrt h}+\frac{u}{h}\right).
\end{align*}
Here we used $\int\exp(\sqrt2 z-1/2)\gamma(dz)=e^{1/2}$. By \eqref{bm90:threshold}, $\lambda(I)\ge\lambda$, so this error vanishes for fixed $h$. The remaining mass in $I_+$ for the lower sequence is itself bounded by $C(2/h)^{\lambda_+}u^{\lambda_+-\lambda_-}$ and vanishes. For the principal interval put $b=\log(h/(2u))$; then $u^{-\lambda}e^{-\lambda b}=(2/h)^\lambda$.

By \eqref{bm100:rank}, the normalized position measure at $h$ after the modifications converges in total variation to
\[
 N(0,h)\otimes
 (z\mapsto\sqrt h\,z)_\#\big[(2/h)^\lambda
 (\Pi_{I_\pm}f^\pm)\gamma\big].
\]
Here $\#$ denotes pushforward. Write $\Lambda_h^\pm$ for this limiting measure and $K^G_{h,l}$ for the killed kernel of the original domain from $h$ to $l$. Since its mass is at most $1$, \eqref{bm100:cut} gives
\begin{equation}\label{bm101:cutlimit}
 \limsup_{n\to\infty}
 \|\widetilde R_{n,l}-\Lambda_h^\pm K^G_{h,l}\|_{\rm TV}
 \le C e^{-c/\sqrt h}.
\end{equation}
The constants on the right do not involve the coefficients of the horizontal-transition error, which was first eliminated at fixed $h$. Using the same $h$ for two indices bounds the limsup of their difference by twice the right-hand side. Letting $h\downarrow0$ yields the total variation Cauchy property. At $l=1$, the limiting mass $c_\pm$ is positive and finite by \eqref{bm90:both}. Also, taking $l=1$ in \eqref{bm101:cutlimit} gives
\[
 |c_\pm-\Lambda_h^\pm(H_G(h,\cdot))|\le C e^{-c/\sqrt h}.
\]
Consequently
\[
 R_{n,l}(dx)=P_n^\pm(X_l\in dx,E(l))/P_n^\pm(E(1))
\]
also has a total variation limit $R_l$.

\emph{Central convergence and the weak equation.}
Composing with the surviving path kernel after $l$ gives total variation convergence of $Q_n^\pm$ on $[l,1]$. Together with the oscillation estimate at the initial endpoint, this gives tightness on the full interval. Since the starting point and the restrictions after every positive rational time determine the limiting law, each full sequence converges weakly. The limits attain the initial endpoint and stay in the interior simultaneously at every positive time. For fixed $0<l<v\le1$, total variation convergence in $R_{n,l}K^G_{l,v}=R_{n,v}$ gives $R_l K^G_{l,v}=R_v$, with $R_l(H_G(l,\cdot))=1$ and $\|R_l\|\le C l^{-\lambda_\pm}$. Taking $R_l$ as the initial measure and $1$ as the joining mass in \eqref{bm76:law} gives the conditioned law in the interior time interval. The gradient regularity of Auxiliary Lemma~\ref{bm68:grad} and the stopped-density calculation of Corollary~\ref{bm87:stop} gives conditioning drift $\nabla\log H_G$. Using $H_G\le1$ and \eqref{bm76:energy},
\[
 \tfrac12\mathbb E\int_s^t|\nabla\log H_G(v,X_v)|^2dv
 \le\log(C s^{-\lambda_\pm})\qquad(0<s<t<1).
\]
This yields \eqref{bm83:log}. Apply General Lemma~\ref{bm84:sum} at the initial endpoint and let $t\uparrow1$ at the terminal endpoint; the expected $q$-th power integral over the full interval is finite for all $1\le q<2$. In particular, the absolute integral is finite, so continuity of the compensated coordinates and extension of the interior Brownian increment identities to the endpoints give a weak solution.

\emph{Distinguishing the two laws.}
For the upper sequence, \eqref{bm85:base} and \eqref{bm85:hit} give probability at least $1-Ce^{-c/\sqrt h}$ of staying above the wall until $h$. For the lower sequence with $2u<h$, the vertical estimate and \eqref{bm85:base} bound the conditional probability of remaining above the wall from $2u$ to $h$ by $C h^{-\lambda_+}u^{\lambda_+-\lambda_-}$. Thus the probability of not remaining below it on $[2u,h]$ is bounded by the sum of this term and $Ce^{-c/\sqrt h}$. For fixed $0<l<h$, take the total variation limit on $[l,h]$ and then let $l\downarrow0$. Finally let $h\downarrow0$. The respective limits assign probability one to the disjoint events
\[
 \bigcup_{k\ge2}\{Z_v>\kappa\sqrt v\ (0<v\le1/k)\},\qquad
 \bigcup_{k\ge2}\{0<Z_v<\kappa\sqrt v\ (0<v\le1/k)\}.
\]
\end{proof}

\paragraph{Consequences for normalization and uniqueness.}
In both sequences the initial time is always zero. If \eqref{bm81:mu} had a common nonzero limit, composition with the surviving path kernel after a fixed cut-off time and normalization to a probability measure would identify the central path laws of the two sequences. Hence this assertion fails for arbitrary finite constants. Both laws satisfy the numerical inequality \eqref{bm83:log}, so that inequality alone cannot select a unique law at this width; the sub-square-root hypothesis of Theorem~\ref{bm83:unique} is absent. The counterexample rules out a construction independent of the approaching sequence; the example itself admits at least two weak solutions.

\subsection{Limitations of the logarithmic upper bound for small square-root widths}
\begin{prop}[Small square-root width and solution-dependent logarithmic bounds]\label{bm86:second}
For arbitrarily small $\kappa>0$, there are examples with $M_{G,-}(h)=\kappa\sqrt h$ in which two distinct admissible weak solutions both satisfy \eqref{bm83:log}. Thus the size of the constant in the criterion of Theorem~\ref{bm86:select} matters.
\end{prop}
\begin{proof}
Take a free terminal endpoint at time $1$, standard planar Brownian motion with $a=0$, and
\[
 G(0)=\{z>0\},\qquad G(t)=\{z>0\}\setminus\{(x,\kappa\sqrt t):x\le1\}
 \quad(0<t\le1).
\]
Every cross-section is connected through $x>1$, and the floor and wall representations give relative openness of the interior and exterior and the asserted equality of widths. First fix $K$ in Theorem~\ref{bm86:select}, then take $0<\kappa\le\kappa_*$. By that theorem the law constructed from time zero assigns probability one to $E$.

Now start at time $s>0$ from $(0,\kappa\sqrt s/2)$. Let $I=(0,\kappa)$. The single-interval proof of Auxiliary Lemma~\ref{bm85:ou} shows that for some $\mu>0$, the probability that the vertical coordinate stays in $0<Z_v<\kappa\sqrt v$ until time $t$ is bounded above and below by positive constant multiples of $(s/t)^\mu$. No ordering of the two eigenvalues is used. For the upper bound the normal distribution after the first unit of free logarithmic time $\log(t/s)$ has a density in $L^2(\gamma)$; if the logarithmic time is at most $1$, adjust constants. Thus survival until time $1$ has probability at least $c s^\mu$.

Before the first horizontal hitting of $1$, survival requires staying below the wall. The free mass of hitting by $h$ with survival up to hitting is bounded, by Auxiliary Lemma~\ref{bm90:hit} with $d_s=s^\mu,\ L(v)=v^{-\mu}$, by
\[
 C s^\mu\int_s^h v^{-\mu}(v-s)^{-3/2}e^{-1/(2(v-s))}dv
 \le C' s^\mu e^{-c/h}.
\]
By \eqref{bm90:bounds}, the actual survival probability for $0<s<h\le1$ is bounded above and below by positive constant multiples of $(s/h)^\mu$. The comparison constants may depend on fixed $\kappa$.

Fix $0<h<l\le1$ and impose the additional restriction of staying below the wall until $h$. For the surviving position measure at $l$ multiplied by $s^{-\mu}$, the total variation error is bounded by $C e^{-c/h}$ by the preceding first-hitting estimate. In the restricted measure at $h$, the horizontal law is an independent $N(0,h-s)$. Write $f$ for the killed vertical density after the first unit of logarithmic time; it is bounded by the free density ratio above and is independent of $s$. Hence for $s<h/\exp(1)$, apply \eqref{bm100:rank} with $b=\log(h/s)-1$, and use $s^{-\mu}e^{-\mu b}=(\exp(1)/h)^\mu$ to obtain total variation convergence after normalization. Composing with the killed kernel from $h$ and letting $h\downarrow0$ gives total variation convergence of the original measures. At $l=1$, the limiting mass is positive and finite.

Extend the path constantly up to $s$. Start the dyadic partition in Theorem~\ref{bm85:split} at $s$; using $C(s+v)^{-\mu}\le C v^{-\mu}$ for the mass ratio at elapsed time $v$ bounds the tail of the maximum displacement from the initial position by time $h$ by $C h^{-\mu}e^{-cr^2/h}$ ($r\ge\sqrt h$). As in that theorem, we obtain total variation convergence on closed interior intervals and weak convergence on the full time interval. The entrance measure has mass at most $C l^{-\mu}$. By \eqref{bm76:energy} and the free terminal endpoint we obtain \eqref{bm83:log}; absolute integrability and extension to the endpoints as in that theorem give an admissible weak solution with the same future function.

Divide the hitting upper bound by the survival probability, take the limit on a fixed closed interior interval, and decrease its left endpoint to zero. Under this solution, almost surely $0<Z_v<\kappa\sqrt v$ for all sufficiently small positive times. For the fixed $K>\max(1,\sqrt2 K_-)$ in Theorem~\ref{bm86:select}, the event $E$ has probability zero. The two laws are mutually singular.
\end{proof}

\paragraph{Difference between the two tests.}
Equation~\eqref{bm83:log} asks for existence of a finite coefficient that may vary with the candidate law. Equation~\eqref{bm86:rate} tests paths with a coefficient predetermined by the physical coefficients and the initial chart. By the preceding proposition and General Lemma~\ref{bm84:sum}, an $O((2-q)^{-1})$ expected $q$-th power integral at the initial endpoint does not distinguish the two laws. This is consistent with the use of $M_{G,-}(h)=o(\sqrt h)$ in Theorem~\ref{bm84:select}.

\subsection{Domains without a continuous entrance law despite a square-root width}\label{bm86:sec}
In Theorem~\ref{bm85:split}, both entrance laws give weak solutions. We now give an example where no joining of the interior conditioned laws is continuous at the specified boundary point. We first prepare a comparison for briefly removing the condition imposed by a square-root wall.

\par\smallskip\noindent\refstepcounter{theorem}\label{bm86:gap}\textbf{Auxiliary Lemma~\thetheorem\quad Displacement when the condition on one interval is removed}\par\nobreak
Let $Z$ be a one-dimensional Brownian motion started from $z>\kappa\sqrt s$ at time $s$, with fixed $\kappa>0$. Write
\[
 U(a,b)=\{Z_v>\kappa\sqrt v\ (a\le v\le b)\},\qquad
 S(s,z;t)=P_{s,z}(U(s,t)).
\]
Suppose $0<s<r/2$, $4r<T_0<1/2$, $R\ge1$. For some $C,c,N>0$,
\begin{align}
 P_{s,z}(U(s,r)\cap U(2r,T_0))&\le C S(s,z;T_0),\label{bm86:skip}\\
 P_{s,z}(U(s,r)\cap U(2r,T_0),\ |Z_{T_0}-z|>R\sqrt{T_0})
 &\le C e^{-cR^2}S(s,z;T_0),\label{bm86:tail}\\
 S(s,z;1)&\ge c T_0^N S(s,z;T_0).\label{bm86:extend}
\end{align}
The constants may depend on $\kappa$.
\begin{proof}
Omitting the ceiling and horizontal variables in the proof of Lemma~\ref{bm81:tube}, the same doubling in elapsed time and \eqref{bm81:upper} apply to a half-line. Indeed, over a time interval of length $h$ the wall varies by at most $\kappa\sqrt h$. To join two points at depth $\epsilon\sqrt h$, take intervals of length $\eta h$ at both ends with $\kappa\sqrt\eta<\epsilon/2$, and move up and down to a common height. An interval of depth $w$ can be taken above the wall, and the length of the thin layer equals its width. Thus the extension, thin-layer iteration and displacement-tail estimates in that lemma remain valid, with no upper bound on the scale. In particular, conditional on survival the displacement of the terminal position has a uniform Gaussian upper bound, and the probability that the terminal position after elapsed time $h$ lies at depth less than $\delta\sqrt h$ is at most $C\delta$. Iterating doubling from $T_0-s$ to at least $1-s$ gives \eqref{bm86:extend} (extend the wall beyond time $1$).

Let $F(w)=S(2r,w;T_0)$, extended by zero below and on the wall. Then $F$ is nondecreasing. Put $w_0=z+(2\kappa+2)\sqrt r$. Conditional on survival until $r$, the position lies within $C\sqrt r$ of $z$ and at depth at least $\delta\sqrt r$ with probability at least $1/2$, for suitable constants. Connecting it by the preceding tube to $[w_0,w_0+\sqrt r]$ gives
\[
 S(s,z;T_0)\ge c S(s,z;r)F(w_0).
\]
Also $F(w)\le C F(w_0)(1+|w-z|/\sqrt r)^N$. Indeed, for $w>w_0$, let $l=\min(T_0-2r,(w-z)^2)$. The probability of surviving for elapsed time $l$ from $(2r,w_0)$ has a positive lower bound for the first interval of length $r$, hence by doubling is at least $c(1+l/r)^{-N}$. If $l=T_0-2r$, this suffices. Otherwise a fixed fraction of this surviving mass can be placed at height at least $w$ at $2r+l$. To do so, take half of the surviving mass by elapsed time $l/2$ at depth at least $\delta\sqrt l$ and within $C\sqrt l$ of $w_0$, then use the remaining time to connect to an interval of width $\sqrt l$ starting at $w_0+(\kappa+2)\sqrt l$. The arrival point $v$ is at least $w+\kappa\sqrt l$. Coupling by the same Brownian increments and using that the wall rises by at most $\kappa\sqrt l$ gives
\[
 S(2r+l,v;T_0)\ge S(2r,w;T_0-l)\ge F(w).
\]

The density at $2r$ subject only to $U(s,r)$ is bounded by
$C S(s,z;r)r^{-1/2}\exp(-c|w-z|^2/r)$,
by composing the conditional displacement upper bound with the free density. Multiplication by $F(w)$ gives \eqref{bm86:skip}. Exponential decay remains on $|w-z|>R\sqrt{T_0}/2$; on the remainder, use the same conditional displacement tail after $2r$ to obtain \eqref{bm86:tail}.
\end{proof}

\begin{setting}[Two passages that alternately open and vanish]\label{bm86:geom}
Take $T=1$, $b=0$, $\sigma=I_3$, with coordinates $(x,y,z)$, starting point $a=(0,0,0)$, and free terminal endpoint. Set $t_1=2^{-16}$, $t_{n+1}=\exp(-t_n^{-2})$, $r_n=\sqrt{t_n}$, and $\epsilon_n=(-1)^n$. For $n\ge3$ define the continuous function $p_n$ by
\[
 p_n=0\ \text{on }[0,r_n/2]\cup[t_{n-2},1],\qquad
 p_n=1\ \text{on }[r_n,t_{n-2}/2],
\]
and linearly interpolate elsewhere. Fix $\kappa\ge \kappa_{\rm H}$ from \eqref{bm90:threshold}. In the horizontal plane define open disks
\[
 O_n(t)=B\left((0,2\epsilon_n\sqrt{r_n}),
  \tfrac12\sqrt{r_n}\,(1-2|t/r_n-3/2|)_+\right),\qquad O(t)=\bigcup_{n\ge3}O_n(t).
\]
A disk with zero radius is empty. Set $G(0)=\{z>0\}$ and, for $t>0$,
\begin{equation}\label{bm86:domain}
 \begin{aligned}
 G(t)={}&\{z>\kappa\sqrt t\}\cup\{x>1,\ z>0\}\\
 &{}\cup\bigcup_{n\ge3}\{\epsilon_n y>0,\ \kappa\sqrt t(1-p_n(t))<z<\kappa\sqrt t\}\\
 &{}\cup\{(x,y)\in O(t),\ z>0\}.
 \end{aligned}
\end{equation}
The future function is $H_G(s,\xi)=P_{s,\xi}\{X_v\in G(v),\ s\le v\le1\}$.
\end{setting}

\paragraph{Verification of the cross-sections and their time variation.}
The same-sign passage $n+2$ vanishes at $t_n$, while passage $n$ appears after $r_n/2$. Near each point at positive time the union is locally finite. Each passage connects to the upper region through $x>1$, and the cross-sections are connected open sets. The interior is relatively open in space-time. The last union adds only the zero-thickness wall between existing upper and lower regions, since $p_n=1$ over the relevant time interval. Setting $b_\epsilon(t)=\kappa\sqrt t(1-\sup_{\epsilon_n=\epsilon}p_n(t))$ for $\epsilon=\pm1$, the closure at positive times is
\[
 \{z\ge \kappa\sqrt t\}\cup\{x\ge1,\ z\ge0\}
 \cup\bigcup_{\epsilon=\pm1}\{\epsilon y\ge0,\ b_\epsilon(t)\le z\le \kappa\sqrt t\}.
\]
When a passage vanishes its lower edge merges with the upper wall, so this representation remains valid. Thus the exterior is relatively open as well. At time zero the interior and exterior are handled by $\{z>\kappa\sqrt t\}\subset G(t)\subset\{z>0\}$. This same inclusion and $(0,0,\kappa\sqrt t)\in\partial G(t)$ give $M_{G,-}(h)=\kappa\sqrt h$ for small $h$. Moreover, for any two times,
\begin{equation}\label{bm86:holder}
 d_H(\partial G(t),\partial G(s))\le C_\kappa\sqrt{|t-s|}.
\end{equation}
Indeed, put $a_t=\kappa\sqrt t$ and $b_\epsilon(0)=0$. The boundary is the union of the closed sets
\[
 \begin{aligned}
 &\{x\ge1,z=0\},\qquad
 \{x\le1,(x,y)\notin O(t),z=a_t\},\\
 &\{x\le1,\epsilon y\ge0,z=b_\epsilon(t)\},\qquad
 \{x=1,\epsilon y\ge0,0\le z\le b_\epsilon(t)\}\quad(\epsilon=\pm1),\\
 &\{x\le1,y=0,\min_\epsilon b_\epsilon(t)\le z\le a_t\}.
 \end{aligned}
\]
This follows by subtracting the open cross-section from its closure above. On the half-side with a window $b_{\epsilon_n}=0$, and its closed disk lies in $x<1,\epsilon_n y>0$. Each $b_\epsilon$ is piecewise differentiable with $|b'_\epsilon(t)|\le C_\kappa/\sqrt t$, since $t|p'_n(t)|\le2$ on linear interpolation intervals. Integrate between two positive times and extend to zero by continuity. Therefore, for boundary parts varying only in height, vertical projection onto the nearest interval suffices. If the corresponding point on the upper wall enters a window, also move horizontally. The radius of a given window varies by at most $\min(\sqrt{r_n}/2,|t-s|/\sqrt{r_n})$, and the circumference can be reached within this distance. Applying this argument in both directions proves \eqref{bm86:holder}.

\begin{thm}[Nonexistence of admissible weak solutions with alternating vanishing passages]\label{bm86:none}
For every $\kappa\ge \kappa_{\rm H}$ in Setting~\ref{bm86:geom},
\[
 X_t=W_t+\int_0^t\nabla\log H_G(v,X_v)dv,\qquad X_0=a
\]
has no admissible weak solution in the sense of Setting~\ref{bm82:data}, despite \eqref{bm86:holder}.
\end{thm}
\begin{proof}
Suppose that an admissible weak solution exists, with law $Q$. Auxiliary Lemma~\ref{bm82:restart} applies to restarting in the interior. Indeed, connected cross-sections and interior tubes imply that $H_G$ is positive; it is bounded by $1$, satisfies kernel composition, and has continuous interior gradient by Auxiliary Lemma~\ref{bm68:grad}. Thus, given the position at time $s>0$, the future is free Brownian motion conditioned on survival for the whole remaining time. The identities on restrictions before time $1$ suffice.

\emph{Constraints on paths staying locally.}
Write $X=(X^1,X^2,Z)$. For a path staying in $X^1<1$, if at time $t_n$ it is not above the wall $Z>\kappa\sqrt{t_n}$, then it is in the unique lower passage $n+1$ at that time. Its window has already closed, and the passage vanishes at $t_{n-1}$ before the next same-sign window opens. Below the wall the path cannot cross $y=0$ and cannot ascend through the window on the opposite side. Thus, if it stays locally on $[t_n,t_{n-1}]$, it must be above the wall at $t_n$. Likewise, if it stays locally on $[t_n,t_{n-2}]$, it is above the wall at $t_{n-1}$ as well. Let $n\ge5$ and put
\[
 s=t_n,\qquad r=r_n,\qquad T_0=t_{n-1},\qquad D=t_{n-2},\qquad
 L_n=\{X^1_v<1\ (s\le v\le D)\}.
\]
Both $U(s,r)$ and $U(2r,T_0)$ are necessary on $L_n$. Indeed, for $0<v\le2^{-16}$, $e^{-1/(2v^2)}<v^2$, so
\[
 2r_{n+1}<s<r/2<r<2r<T_0/4<T_0<r_{n-1}/2,
 \qquad 4T_0<D.
\]
Hence only window $n$ opens in $[s,T_0]$, and if the path remains below at $2r$, its passage vanishes before the next same-sign window opens. The passage entered through window $n$ vanishes at $D$, not $T_0$. We extended the right endpoint of $L_n$ to $D$ to force survival above the wall in $[s,T_0]$ outside the window-opening interval.

\emph{First localizing the position of the candidate solution.}
At every point $\xi=(x,y,z)$ above the wall, $H_G(s,\xi)\ge S(s,z;1)$. By the three estimates of Auxiliary Lemma~\ref{bm86:gap} and independence of the horizontal components, for $R\ge1$,
\[
 Q\{L_n,\ |X_{T_0}-X_s|>R\sqrt{T_0}\}
 \le C T_0^{-N}e^{-cR^2}.
\]
Indeed, retain in the conditional numerator only survival above the wall over the two intervals above, use \eqref{bm86:tail} for vertical displacement and \eqref{bm86:skip} with the Gaussian tail for horizontal displacement. For the denominator use \eqref{bm86:extend}. The right-hand side is summable for $R=T_0^{-1/6}$. By continuity, almost surely $L_n$ holds for every sufficiently large $n$. Hence Borel--Cantelli and $X_{t_j}\to0$ imply
\begin{equation}\label{bm86:loc}
 |X_{t_n}|\le\sum_{j\ge n}t_j^{1/3}\le2t_n^{1/3}
 \quad\text{for every sufficiently large }n.
\end{equation}
Indeed, apply the estimate above on $[t_{j+1},t_j]$ with index $j+1$. Since $t_{j+1}^{1/3}\le t_j^{4/3}$, the series of probability bounds converges and the sum of displacements is bounded geometrically. No rate of departure from the endpoint has been assumed for the solution at this stage.

\emph{Upper bound on the numerator for local survival.}
Henceforth suppose $|\xi|\le2s^{1/3}$ and $z>\kappa\sqrt s$. We have $s^{1/3}=o(\sqrt r)$. Conditional on $U(s,r)$, the density of $Z_r$ is bounded by $C_\kappa r^{-1/2}e^{-c_\kappa|w-z|^2/r}$, by the conditional density bound at the beginning of Auxiliary Lemma~\ref{bm86:gap}. Instead of directly assuming an $L^2(\gamma)$ density, we advance time slightly as follows. First fix $K_\kappa>2$ and restrict attention to sufficiently large $n$ with $K_\kappa r<T_0$, which is possible since $r/T_0\to0$. Discard the constraints from $r$ to $K_\kappa r$. Then $Z_{K_\kappa r}/\sqrt{K_\kappa r}$ equals $Z_r/\sqrt{K_\kappa r}$ plus an independent normal variable with variance $1-1/K_\kappa$. Its Lebesgue density is bounded by $C_\kappa e^{-c' w^2}$ with $c'>1/4$. Indeed, by Gaussian convolution the variance in the bounding normal density is $1-1/K_\kappa+1/(2c_\kappa K_\kappa)$, which tends to $1$ as $K_\kappa\to\infty$, and its center is bounded. Specifically, choose $K_\kappa$ so that this variance is less than $3/2$ and absorb the displacement of the center to take $c'=7/24$. The squared norm of the density with respect to $\gamma$ is therefore uniformly bounded. Applying Auxiliary Lemma~\ref{bm85:ou} from $K_\kappa r$ gives
\begin{equation}\label{bm86:upper}
 P_{s,\xi}\{U(s,r),U(2r,T_0)\}
 \le C_\kappa S(s,z;r)(r/T_0)^{\lambda_+(\kappa)}.
\end{equation}
Here $K_\kappa$ was fixed before $n$, considering only indices with $K_\kappa r<T_0$.

\emph{Lower bound on the denominator using the window.}
Put $B_\kappa=\lambda_-(\kappa)+1/2$. For positive constants $c_\kappa,C_\kappa$ independent of $n$,
\begin{equation}\label{bm86:low}
 H_G(s,\xi)\ge c_\kappa S(s,z;r)(r/D)^{B_\kappa}\sqrt D\,e^{-C_\kappa/D}.
\end{equation}
Indeed, conditional on $U(s,r)$, the probability that $Z_r/\sqrt r$ lies in $[\kappa+\delta,C_\kappa]$ is at least $1/2$, by excluding the thin layer and distant positions using the conditional density bound in the proof of Auxiliary Lemma~\ref{bm86:gap}. Impose also $|X^1_r|\le\sqrt r,\ 1\le\epsilon_n X^2_r/\sqrt r\le2$ on the independent horizontal components. Since $|\xi|/\sqrt r\le2s^{1/12}$ and $(r-s)/r\to1$, this has a uniform positive probability; we use the same coordinate notation for the free process.

From $r$ to $5r/4$, keep positive distance above the wall and move the horizontal position to the center of the window. On $[5r/4,7r/4]$ its radius is at least $\sqrt r/4$; near the center, keep positive height and move below the wall. At $2r$ require
\[
 |X^1_{2r}|<\sqrt{2r},\qquad
 \epsilon_n X^2_{2r}/\sqrt{2r},\ Z_{2r}/\sqrt{2r}\in J=[5/4,7/4].
\]
Rescale time by $r$ and space by $\sqrt r$. First interpolate the difference in height from the upper wall linearly to a positive constant, move the standardized height to $3/2$ inside the window, and lastly bring both standardized positions to $3/2$. Since $\kappa\ge \kappa_{\rm H}>2$, a common tube width is available over the compact set of starting points above. The rescaled paths have uniformly bounded speed, so the tube estimate of Lemma~\ref{bm87:tube} gives conditional probability at least $c_\kappa>0$.

Fix the position at $2r$. We have $p_n=1$ on $[2r,D/2]$. Impose the following three conditions separately on the coordinates.
\begin{enumerate}
\item The first coordinate lies in $[2,3]$ at $D/2$ and stays greater than $1$ thereafter until $1$. Since $D/2-2r\ge D/4$, the Gaussian density lower bound and the reflection principle give probability at least $c e^{-C/D}$.
\item The second coordinate satisfies $\epsilon_n X^2_v>0$ until $D/2$. By the reflection principle its probability is $2\Phi(\epsilon_n X^2_{2r}/\sqrt{D/2-2r})-1\ge c\sqrt{r/D}$, where $\Phi$ is the standard normal distribution function.
\item The third coordinate satisfies $0<Z_v<\kappa\sqrt v$ until $D/2$ and $Z_v>0$ thereafter until $1$. Writing $F(a)=2\Phi(a)-1$, concavity and $F(0)=0$ give, for every $w>0$,
\[
 F(w/\sqrt{1-D/2})\ge\sqrt{D/(2-D)}\,F(w/\sqrt{D/2}).
\]
The $F$ on the right equals the probability of staying positive until $D$ when started at $w$ at time $D/2$, hence is at least the probability with the additional upper-wall condition. Conditioning again at $D/2$ and applying Auxiliary Lemma~\ref{bm85:ou}, the required probability is at least
\[
 \sqrt{D/(2-D)}\,p_{I_-}(2r,D;Z_{2r}/\sqrt{2r})
 \ge c_\kappa\sqrt D\,(r/D)^{\lambda_-(\kappa)}.
\]
The actual passage heights after $D/2$ are not used.
\end{enumerate}
The three conditions guarantee survival in the passage until $D/2$ and in $x>1,z>0$ thereafter. Multiplying gives \eqref{bm86:low}.

\emph{Comparison of the two bounds.}
Fix $\kappa$ first and put $\Delta_\kappa=\lambda_+(\kappa)-B_\kappa>0$ by \eqref{bm90:threshold}. On the intersection of $L_n$ and $|X_s|\le2s^{1/3}$, $Z_s>\kappa\sqrt s$ is necessary. For all such starting points, the positive factor $S(s,z;r)$ cancels in the ratio of \eqref{bm86:upper} and \eqref{bm86:low}. Thus restarting gives
\[
 Q(L_n,\ |X_s|\le2s^{1/3})\le
 C_\kappa r^{\Delta_\kappa} T_0^{-\lambda_+(\kappa)}D^{B_\kappa-1/2} e^{C_\kappa/D}.
\]
Since $B_\kappa\ge1/2$ and $T_0=e^{-1/D^2}$, the logarithm of the right-hand side is bounded above by
\[
 \log C_\kappa-\tfrac12\Delta_\kappa e^{2/D^2}
       +\lambda_+(\kappa)/D^2+C_\kappa/D\longrightarrow-\infty .
\]
The left-hand side tends to $1$ by continuity and \eqref{bm86:loc}, a contradiction.
\end{proof}

\begin{cor}[Decay exponents of the probability of staying locally]\label{bm100:local}
In Setting~\ref{bm86:geom}, define $s=t_n$, $r=r_n$, $T_0=t_{n-1}$, $D=t_{n-2}$ and $L_n=\{\sup_{s\le v\le D}X^1_v<1\}$ as in the proof of Theorem~\ref{bm86:none}. Use the notation of Auxiliary Lemma~\ref{bm86:gap}, put $B_\kappa=\lambda_-(\kappa)+1/2$ and $\Delta_\kappa=\lambda_+(\kappa)-B_\kappa$. Suppose $\xi=(x,y,z)$, $|\xi|\le2s^{1/3}$, $z>\kappa\sqrt s$. Set $S_r=S(s,z;r)$ and
$N_n(\xi)=P_{s,\xi}(L_n,\ X_v\in G(v)\ (s\le v\le1))$.
Uniformly over this range as $n\to\infty$,
\begin{equation}\label{bm100:powers}
 \frac{\log(N_n(\xi)/S_r)}{\log r}\to\lambda_+(\kappa),\qquad
 \frac{\log(H_G(s,\xi)/S_r)}{\log r}\to B_\kappa,\qquad
 \frac{\log(N_n(\xi)/H_G(s,\xi))}{\log r}\to\Delta_\kappa.
\end{equation}
\end{cor}
\begin{proof}
Use $K_\kappa$ from the proof of Theorem~\ref{bm86:none}. The reverse bounds to \eqref{bm86:upper} and \eqref{bm86:low} are
\[
 N_n(\xi)\ge c_\kappa S_r r^{\lambda_+(\kappa)},\qquad
 H_G(s,\xi)\le C_\kappa S_r (r/T_0)^{B_\kappa}.
\]
The first follows by placing $Z_r/\sqrt r$ in the preceding compact subinterval under $U(s,r)$, keeping the vertical coordinate above the wall until $1$, and independently maintaining the first coordinate below $1$ until $D$.

For the second, let $\zeta$ be the first hitting time of $1$ by the first coordinate. For sufficiently large $n$, $2K_\kappa r<T_0$ and $1/2\le1-x\le3/2$. The time $\zeta$ is independent of $(X^2,Z)$, and its density at time $s+w$ is
\[
 f_x(w)=\frac{1-x}{\sqrt{2\pi}w^{3/2}}e^{-(1-x)^2/(2w)}
 \le C w^{-3/2}e^{-1/(8w)}\qquad(w>0).
\]
If $\zeta\le r$, survival requires remaining above the wall until hitting. Iterating the doubling of survival time gives, for $s<v\le r$,
\[
 S(s,z;v)\le C_\kappa S_r ((r-s)/(v-s))^{N}.
\]
Since $1-x\ge1/2$, multiplication by the first-hitting density and integration bounds the resulting mass by
\[
 C_\kappa S_r\int_0^{r-s} w^{-N-3/2}e^{-1/(8w)}dw
 \le C'_\kappa S_r e^{-c/r}.
\]
For $r<\zeta\le 2K_\kappa r$, retain $U(s,r)$ among the conditions up to hitting; independence gives $C S_r e^{-c_\kappa/r}$. Combining the estimates up to $T_0$ into $C S_r e^{-c/T_0}$ would not give the requisite power upper bound since $|\log r|=1/(2T_0^2)$.

Let $2K_\kappa r<v\le T_0$. Examine the necessary conditions on the remaining two coordinates when the first coordinate stays below $1$ until $v$. Only window $n$ can be crossed from above, so after $2r$ the path stays either above the wall or in the lower passage of sign $\epsilon_n$. As in \eqref{bm86:upper}, the mass of the former condition is at most $C_\kappa S_r(r/v)^{\lambda_+(\kappa)}$. For the latter, discard all conditions before $K_\kappa r$ except $U(s,r)$ and then impose the condition $I_-$ on the vertical coordinate until $v$; the same square-integrable density gives an upper bound $C_\kappa S_r(r/v)^{\lambda_-(\kappa)}$. Impose on the independent second coordinate the sign constraint from $K_\kappa r$ to $v$. The reflection principle and $\mathbb E|X^2_{K_\kappa r}|\le C_\kappa\sqrt r$ bound its probability by $C_\kappa\sqrt{r/v}$. Thus the combined mass is at most $C_\kappa S_r(r/v)^{B_\kappa}$. These conditions are necessary if the first coordinate is at most $1$ on $[s,v]$; merely reaching $x=1$ does not permit passing between the upper and lower regions.

More precisely, read $\zeta\wedge T_0$ from the fixed path of the first coordinate, impose these necessary conditions on the remaining two coordinates, and integrate. All additional conditions involving the horizontal window position have been discarded. Thus the surviving contribution with $\zeta>2K_\kappa r$ is at most
\begin{align*}
 &C_\kappa S_r\left[(r/T_0)^{B_\kappa}P_{s,\xi}(\zeta>T_0)
 +\int_{2K_\kappa r}^{T_0}(r/v)^{B_\kappa}f_x(v-s)\,dv\right]\\
 &\qquad\le C'_\kappa S_r\left[(r/T_0)^{B_\kappa}
 +r^{B_\kappa}\int_0^1 w^{-B_\kappa-3/2}e^{-1/(8w)}dw\right].
\end{align*}
Here $v^{-B_\kappa}\le(v-s)^{-B_\kappa}$, and the last integral is finite. Including the two earlier exponentially decaying terms proves the second bound.

Abbreviate $\lambda_+=\lambda_+(\kappa)$. Taking logarithms of the two-sided estimates gives
\begin{align*}
 -C_\kappa&\le \log(N_n/S_r)-\lambda_+\log r
       \le C_\kappa+\lambda_+|\log T_0|,\\
 -C_\kappa-C_\kappa/D&\le\log(H_G/S_r)-B_\kappa\log r
       \le C_\kappa+B_\kappa|\log T_0|.
\end{align*}
The lower bound in the second line uses $D^{1/2-B_\kappa}\ge1$ in \eqref{bm86:low}. Hence the absolute errors in the three limits in \eqref{bm100:powers} are all at most
\[
 C_\kappa\frac{1+D^{-1}+D^{-2}}{\tfrac12 e^{2/D^2}}
 \longrightarrow0.
\]
Indeed, $T_0=e^{-1/D^2}$ and $r=e^{-1/(2T_0^2)}$. These are logarithmic estimates, not assertions that $r^{-\Delta_\kappa}N_n/H_G$ has a positive finite limit. No restriction on the rate of approach of the starting point to the upper wall is needed, since $S_r$ was retained as a common factor.
\end{proof}

\paragraph{Scope of the counterexamples.}
In Theorem~\ref{bm84:sharp}, positive-time approximations from within a passage give different laws even under the time-$L^2$ boundary-speed condition. The lower starting points in Proposition~\ref{bm86:second} are likewise outside \eqref{bm83:approach}. By contrast, in Theorem~\ref{bm85:split}, two sequences starting at time zero themselves give different laws, and in Theorem~\ref{bm86:none} no continuous admissible weak solution exists. The threshold $\kappa_{\rm H}$ in the latter two examples suffices for the exponent gap and is not asserted to be optimal. Each example has a wall near the initial endpoint with interior on both sides, so none contradicts uniqueness under the common graph condition.

\appendix

\section{Mathematical facts used in this paper}
\begin{factsetting}[Kernels, Gaussian densities, space--time convolution and norms]
\label{fact109:setting:kernel-notation}
Let $d\ge1$ and $|x|=(\sum_{j=1}^d x_j^2)^{1/2}$ ($x\in\mathbb R^d$).
Let $I_d$ denote the $d\times d$ identity matrix. The matrix inner product and norm are
\[
 \langle M,N\rangle_{\rm HS}=\sum_{i,j=1}^dM_{ij}N_{ij},\qquad
 \|M\|_{\rm HS}=\left(\sum_{i,j=1}^d|M_{ij}|^2\right)^{1/2}
 \quad(M,N\in\mathbb R^{d\times d}).
\]
We write $M:N$ for this inner product. Open balls and the volume of the unit ball are denoted by
\[
 B_{\mathbb R^k}(a,r)=\{x\in\mathbb R^k:|x-a|<r\},\qquad
 v_d=\int_{B_{\mathbb R^d}(0,1)}1\,dz
 \quad(k\ge1,\ a\in\mathbb R^k,\ r>0).
\]
When the dimension is clear, write $B(a,r)$. Here $dz$ is $d$-dimensional Lebesgue measure.
For positive definite symmetric $Q\in\mathbb R^{d\times d}$, $z\in\mathbb R^d$, and $h,\kappa>0$, let
\begin{equation}\label{eq:fact109:pde:gaussian-def}
 n_Q(z)=\frac{\exp(-z^{\mathsf T}Q^{-1}z/2)}{(2\pi)^{d/2}\sqrt{\det Q}},
 \qquad g_\kappa(h,z)=n_{2\kappa hI_d}(z).
\end{equation}
Let $T>0$. For measurable kernels $K_1,K_2$, their space--time convolution, wherever absolutely convergent, is
\begin{equation}\label{eq:fact109:pde:kernel-convolution}
 (K_1\otimes K_2)(s,x;t,y)
 =\int_{(s,t)}\int_{\mathbb R^d}
 K_1(s,x;r,z)K_2(r,z;t,y)\,dz\,dr
 \quad(0\le s<t\le T,\ x,y\in\mathbb R^d).
\end{equation}
Here $dr\,dz$ is product Lebesgue measure on $(s,t)\times\mathbb R^d$. For any measurable kernel $R$, write $R^{\otimes1}=R$ and
$R^{\otimes(n+1)}=R^{\otimes n}\otimes R$ ($n\ge1$).
Let $B_b(\mathbb R^d)$ be the space of bounded real Borel functions. The operator associated with $K$ is
\[
 (\mathcal K_{s,t}f)(x)=\int_{\mathbb R^d}K(s,x;t,y)f(y)\,dy
 \quad(f\in B_b(\mathbb R^d),\ 0\le s<t\le T,\ x\in\mathbb R^d),
\]
where $dy$ is $d$-dimensional Lebesgue measure.
For a closed time interval $I$ and a compact spatial set $K_{\mathrm{sp}}\subset\mathbb R^d$, use the norms
\begin{equation}\label{eq:fact109:pde:parametrix-norms}
 \begin{aligned}
 \|F\|_{\infty;I\times\mathbb R^d,{\rm HS}}
   &=\sup_{(r,x)\in I\times\mathbb R^d}\|F(r,x)\|_{\rm HS},\qquad
   F:I\times\mathbb R^d\to\mathbb R^{d\times d},\\
 \|f\|_{L^1(I;C(K_{\mathrm{sp}},\mathbb R))}
   &=\int_I\sup_{x\in K_{\mathrm{sp}}}|f(r,x)|\,dr,\qquad
   f:I\to C(K_{\mathrm{sp}},\mathbb R)\text{ strongly measurable},\\
 \|g\|_{\infty;\mathbb R^d}
   &=\sup_{x\in\mathbb R^d}|g(x)|\qquad(g\in B_b(\mathbb R^d)).
 \end{aligned}
\end{equation}
Here $C(K_{\mathrm{sp}},\mathbb R)$ is the space of continuous real-valued functions with the uniform norm.
For a linear operator $\mathcal K:B_b(\mathbb R^d)\to B_b(\mathbb R^d)$, use
\begin{equation}\label{eq:fact109:pde:operator-norm}
 \|\mathcal K\|_{\infty\to\infty}
 =\sup_{\substack{g\in B_b(\mathbb R^d)\\\|g\|_{\infty;\mathbb R^d}\le1}}
       \|\mathcal Kg\|_{\infty;\mathbb R^d}.
\end{equation}
Here $dr$ is Lebesgue measure in time. The Gamma function used below is
\[
 \Gamma(a)=\int_{(0,\infty)}q^{a-1}e^{-q}\,dq\qquad(a>0),
\]
where $dq$ is one-dimensional Lebesgue measure.
\end{factsetting}

\begin{factassumption}[Bounded drift and spatially H\"older covariance on the whole space]
\label{fact109:ass:free-coefficients}
Use the dimension $d\ge1$ in Setting~\ref{fact109:setting:kernel-notation}, and fix $T>0$,
$0<\alpha\le1$, $0<\lambda\le\Lambda<\infty$, and $B,L<\infty$.
For the Borel functions
\[
 b:[0,T]\times\mathbb R^d\to\mathbb R^d,\qquad
 A:[0,T]\times\mathbb R^d\to\mathbb R^{d\times d},
\]
assume that, for every $t\in[0,T]$ and $x,y,\xi\in\mathbb R^d$,
\[
 \begin{gathered}
 A(t,x)=A(t,x)^{\mathsf T},\qquad |b(t,x)|\le B,\\
 \lambda|\xi|^2\le\xi^{\mathsf T}A(t,x)\xi\le\Lambda|\xi|^2,\qquad
 \|A(t,x)-A(t,y)\|_{\rm HS}\le L|x-y|^\alpha .
 \end{gathered}
\]
Define the operator
\[
 (L_tf)(x)=\frac12\sum_{i,j=1}^d A_{ij}(t,x)\partial_{x_ix_j}f(x)
       +\sum_{j=1}^d b_j(t,x)\partial_{x_j}f(x)
 \quad(f\in C_c^\infty(\mathbb R^d,\mathbb R),\ t\in[0,T],\ x\in\mathbb R^d).
\]
Write $D_xf$ and $D_x^2f$ for the spatial gradient vector and Hessian matrix.
No continuity of the coefficients in time is required.
\end{factassumption}

\begin{lemma}[Regularity of the principal square root]\label{v4:sqrt}
For real symmetric matrices $A,B\ge\lambda I$, $\lambda>0$,
$\|A^{1/2}-B^{1/2}\|_{\rm HS}\le(2\sqrt\lambda)^{-1}\|A-B\|_{\rm HS}$.
The principal square root is smooth on the open set of positive definite matrices.
\end{lemma}
\begin{proof}
Set $S=A^{1/2},R=B^{1/2},Y=S-R$. Then $SY+YR=A-B$.
The Hilbert--Schmidt inner product of the left-hand side with $Y$ is at least $2\sqrt\lambda\|Y\|_{\rm HS}^2$.
Moreover, the corresponding linear operator with $R=S$ is invertible on symmetric matrices. Apply the inverse function theorem to the squaring map.
\end{proof}

\begin{internalfact}[Whole-space kernel and initial-point gradient for spatially H\"older covariance]
\label{fact109:pde:free-kernel}
\leavevmode\par\noindent\normalfont
Use the kernels and norms of Setting~\ref{fact109:setting:kernel-notation}, and the bounded Borel drift, spatially H\"older covariance, and uniform ellipticity of Assumption~\ref{fact109:ass:free-coefficients}.
For each $s\in[0,T)$ and $x\in\mathbb R^d$, there is a unique law of a continuous process $(X_t)_{s\le t\le T}$ starting at $X_s=x$ under which
\[
 f(X_t)-f(X_s)-\int_{[s,t]}(L_rf)(X_r)\,dr
 \quad(s\le t\le T)
\]
is a martingale relative to the natural filtration of the coordinate process for every $f\in C_c^\infty(\mathbb R^d,\mathbb R)$.
Write $\mathbb P_{s,x}$ and $\mathbb E_{s,x}$ for this law and expectation. Here $dr$ is Lebesgue measure in time.
This law is also the law of a weak solution to
\[
 dX_t=b(t,X_t)\,dt+A(t,X_t)^{1/2}\,dW_t,
 \qquad s\le t\le T,\quad X_s=x,
\]
where $W$ is a $d$-dimensional Brownian motion and the stochastic integral is the It\^o integral.

The transition probability has a Lebesgue density $p(s,x;t,y)$: for every bounded Borel function
$f:\mathbb R^d\to\mathbb R$,
\[
 \mathbb E_{s,x}[f(X_t)]
 =\int_{\mathbb R^d}p(s,x;t,y)f(y)\,dy
 \quad(0\le s<t\le T).
\]
Both $p$ and $D_xp=(\partial_{x_1}p,\ldots,\partial_{x_d}p)$ are jointly continuous on
$\{(s,x,t,y):0\le s<t\le T,\ x,y\in\mathbb R^d\}$. For $h=t-s$,
\begin{align}
 c_*h^{-d/2}\exp\!\left(-C_*\frac{|y-x|^2}{h}\right)
 &\le p(s,x;t,y)
 \le C_*h^{-d/2}\exp\!\left(-c_*\frac{|y-x|^2}{h}\right),
 \label{eq:REFC_free_gaussian}\\
 |D_xp(s,x;t,y)|
 &\le C_*h^{-(d+1)/2}\exp\!\left(-c_*\frac{|y-x|^2}{h}\right).
 \label{eq:REFC_free_gradient}
\end{align}
The constants $c_*,C_*>0$ depend only on $d,T,\lambda,\Lambda,L,B,\alpha$.
For this continuous version, for every $0\le s<r<t\le T$ and $x,y\in\mathbb R^d$,
\[
 \int_{\mathbb R^d}p(s,x;t,y)\,dy=1,\qquad
 p(s,x;t,y)=\int_{\mathbb R^d}p(s,x;r,z)p(r,z;t,y)\,dz,
\]
where $dy,dz$ denote $d$-dimensional Lebesgue measure.
No continuity in time is assumed.
\end{internalfact}

\begin{proof}
\emph{Existence of the free law.}
Let $S(t,x)=A(t,x)^{1/2}$. Since $A\ge\lambda I$, the Hilbert--Schmidt estimate of Lemma~\ref{v4:sqrt} shows that $S$ has the same spatial H\"older exponent as $A$.
First set $b(t,x)=0$ everywhere and mollify $A(t,x)$ only in space to obtain $A_n(t,x)$.
The ellipticity bounds are preserved and $\|A_n-A\|_{\infty;[0,T]\times\mathbb R^d,{\rm HS}}\to0$. Each $A_n^{1/2}$ is uniformly spatially Lipschitz, so the standard SDE has a solution.
Bounded covariance gives fourth-moment increment bounds $C|v-u|^2$, and hence tightness.
Any weak limit solves the martingale problem for $A$: for $f\in C_c^\infty(\mathbb R^d,\mathbb R)$, the integral $\int_{[s,t]} A(r,X_r):D_x^2f(X_r)\,dr$ is continuous under uniform path convergence, and replacing $A_n$ by $A$ produces a uniformly vanishing error. Testing stopped coordinates and their products shows that the limiting coordinate process is a continuous local martingale with covariation rate $A(t,X_t)\,dt$.
Under the zero-drift law, the It\^o integral $W_t=\int_{[s,t]} S(r,X_r)^{-1}\,dX_r$ ($s\le t\le T$, $X_s=x$) is a Brownian motion.
Since $S(t,x)^{-1}b(t,x)$ is bounded, a standard exponential change of measure introduces the drift. Conversely, for any solution to the martingale problem, smooth cutoffs of the coordinates and their products, stopped on exit from successive balls, show that $X-\int_s^\cdot b(r,X_r)dr$ has covariation rate $A$. The same reconstruction with $S^{-1}$ applies, so the arguments below hold for every solution.

\emph{Freezing only the spatial variable at the terminal point.}
Set $h=t-s$ and $Q_{s,t}(y)=\int_{[s,t]} A(r,y)\,dr$.
Using Setting~\ref{fact109:setting:kernel-notation} and \eqref{eq:fact109:pde:gaussian-def}, define
$Z(s,x;t,y)=n_{Q_{s,t}(y)}(y-x)$.
Since $\lambda h I_d\le Q_{s,t}(y)\le\Lambda h I_d$, Gaussian differentiation gives
$|D_x^jZ(s,x;t,y)|\le C_j h^{-j/2}g_{\kappa_0}(h,y-x)$ ($j=0,1,2,3$).
On time intervals bounded away from $t$, $Q_{s,t}(y)$ is absolutely continuous in $s$.
The directional derivative of the Gaussian in the direction of a symmetric matrix $D$ is
\[
 \left.\frac{d}{du}n_{Q+uD}(z)\right|_{u=0}
 =\tfrac12 n_Q(z)\{z^\top Q^{-1}DQ^{-1}z-\operatorname{tr}(Q^{-1}D)\}
 =\tfrac12 D:D_z^2 n_Q(z),
\]
where $D:E=\operatorname{tr}(D^\top E)$. Thus, for every fixed $y$ and almost every $s$,
$\partial_s Z=-A(s,y):D_x^2Z/2$. Integrating first in time and then in $y$ avoids choosing a common exceptional set of times for all $y$.
Define a Borel version of the residual at all points by the following right-hand side. With $\beta=\alpha/2$,
\begin{equation}\label{eq:REFC_residual}
 \begin{split}
 R(s,x;t,y)&=\tfrac12(A(s,x)-A(s,y)):D_x^2 Z(s,x;t,y)\\
 &\quad+b(s,x)\cdot D_x Z(s,x;t,y),\\
 |R(s,x;t,y)|&\le C_R h^{\beta-1}g_\kappa(h,y-x),\qquad 0<h\le T .
 \end{split}
\end{equation}
{\small\noindent($0\le s<t\le T,\ h=t-s,\ x,y\in\mathbb R^d,\ \beta=\alpha/2$; the derivatives $D_xZ,D_x^2Z$ are evaluated at $(s,x;t,y)$.)}\par
Indeed, use $|y-x|^\alpha g_{\kappa_0}(h,y-x)\le C h^\beta g_\kappa(h,y-x)$ and $h^{-1/2}\le C_T h^{\beta-1}$. Fix $\kappa>\kappa_0$ hereafter. This is the only step where the spatial exponent is used in estimating the freezing error.

\emph{Computing the one-time distribution by iteration.}
Fix any solution and deterministic times $s<t$ after its initial time. Write $\mathcal Z,\mathcal R$ for the operators obtained by integrating $Z,R$ in the terminal position. No Markov property is needed yet.
For $f\in C_c^\infty(\mathbb R^d,\mathbb R)$, apply It\^o's formula to $(\mathcal Z_{r,t}f)(X_r)$ for $r\le t-\epsilon$. The time derivative is
\[
 -\tfrac12\int_{\mathbb R^d}A(r,y):D_x^2Z(r,x;t,y)f(y)dy .
\]
The integral formulation above gives a version of the weak derivative, and $(\partial_r+L_r)U_f=\mathcal R_{r,t}f$ in the time-integrated sense. The bounds on $D_x^jZ$ show that on this time interval the time derivative is uniformly bounded and uniformly spatially Lipschitz on spatial compact sets.
The derivatives after time mollification can be recovered in the norm in \eqref{eq:fact109:pde:parametrix-norms} of Setting~\ref{fact109:setting:kernel-notation}.
To verify this elementary step, fix a time interval $I\subset[s,t-\epsilon]$ and a spatial compact set $K_{\mathrm{sp}}\subset\mathbb R^d$. Extend
$U_f(r,x):=(\mathcal Z_{r,t}f)(x)$ ($s\le r\le t-\epsilon/2$) by constant endpoint values outside this time interval.
Using nonnegative $\rho\in C_c^\infty((-1,1),\mathbb R)$, $\int_{(-1,1)}\rho(q)\,dq=1$, define
\[
 U_{f,\delta}(r,x)=\int_{(-1,1)}\rho(q)U_f(r-\delta q,x)\,dq,
 \qquad
 f_\delta(r,x)=\partial_rU_{f,\delta}(r,x)-\partial_rU_f(r,x)
\]
($r\in I,\ x\in K_{\mathrm{sp}},\ 0<\delta<\epsilon/4$; time derivatives are taken almost everywhere).
Here $dq$ denotes Lebesgue measure.
The above version of the weak derivative is measurable in time pointwise and continuous in space, hence strongly measurable by separability of $C(K_{\mathrm{sp}},\mathbb R)$.
Bound the spatial Lipschitz constants of $f_\delta$ by a common $L_{I,K_{\mathrm{sp}}}$ and choose a finite $\eta$-net $x_1,\ldots,x_N$ of $K_{\mathrm{sp}}$. Then
\[
 \int_I\sup_{x\in K_{\mathrm{sp}}}|f_\delta(r,x)|\,dr
 \le \sum_{j=1}^{N}\int_I|f_\delta(r,x_j)|\,dr
       +L_{I,K_{\mathrm{sp}}}\eta\,|I| .
\]
Here $dr$ is Lebesgue measure and $|I|$ is the length of $I$. Letting $\delta\downarrow0$ at the finitely many points and then $\eta\downarrow0$ proves convergence in $L^1(I;C(K_{\mathrm{sp}},\mathbb R))$. The spatial derivatives recover locally uniformly; for stopped stochastic integrals use the isometry.
We have $\mathcal Z_{t-\epsilon,t} f\to f$ uniformly. Indeed, replace the covariance $Q_{t-\epsilon,t}(y)$ by $Q_{t-\epsilon,t}(x)$ and differentiate the Gaussian along the line joining the two matrices. The derivative bound is a constant times $\epsilon^{-1}(1+|y-x|^2/\epsilon)g_{\kappa_0'}$, and the matrix difference is at most $L\epsilon|y-x|^\alpha$, so the $dy$-integrated error is $O(\epsilon^\beta)$. For fixed $x$, the error after replacing the covariance is bounded by $\|\nabla f\|_\infty\sqrt{d\Lambda\epsilon}$ uniformly in $x$.

We verify that iteration does not require a measurable selection of solutions as a function of the initial point. Let $(\mathcal F_u)$ be the filtration of the fixed solution and let $\Psi$ be a bounded $\mathcal F_s$-measurable real variable. Define
\[
 \nu^\Psi_u(f)=\mathbb E[\Psi f(X_u)]\qquad(s\le u\le t).
\]
For $X_s=x$ and $\Psi=1$ this will be denoted by $(P_{s,u}f)(x)$ once independence of the solution has been established.
Multiply the increment in the preceding It\^o formula by $\Psi$ and take expectations. For fixed $\epsilon$ the spatial gradient is bounded, so the stochastic integral has zero contribution. The earlier $L^1$ estimate also covers mollification near the initial time. Recover the terminal value using continuity of $X$ and uniform approximation; for the residual use $C_R(t-u)^{\beta-1}\|f\|_\infty$. This yields
\begin{equation}\label{eq:REFC_duhamel}
 \nu^\Psi_t(f)=\nu^\Psi_s(\mathcal Z_{s,t}f)
 +\int_s^t\nu^\Psi_u(\mathcal R_{u,t}f)\,du .
\end{equation}
The right-hand side is an integral of finite signed measures, since the total mass of the absolute residual is at most
$C_R\mathbb E|\Psi|(t-s)^\beta/\beta$. Thus equality for smooth compactly supported test functions is equality of measures, valid for all $f\in B_b(\mathbb R^d)$.

In \eqref{eq:fact109:pde:kernel-convolution} complete the square in the spatial integral and set $u=hv$ in the time integral. The required identities are
\begin{equation}\label{eq93:H-convolution-identities}
\begin{aligned}
 \int_{\mathbb R^d}g_\kappa(u,z-x)g_\kappa(v,y-z)\,dz
 &=g_\kappa(u+v,y-x), &&u,v>0,\\
 \int_{(0,h)}u^{a-1}(h-u)^{b-1}\,du
 &=h^{a+b-1}\frac{\Gamma(a)\Gamma(b)}{\Gamma(a+b)},
 &&h,a,b>0 .
\end{aligned}
\end{equation}
{\small\noindent(In the first equation $x,y\in\mathbb R^d,\ \kappa>0$; $dz$ is $d$-dimensional and $du$ one-dimensional Lebesgue measure.)}\par
Set $C_{\mathrm{conv}}=C_R\Gamma(\beta)$. Iterating these identities yields, for $n\ge1$, $0\le s<t\le T$, $x,y\in\mathbb R^d$,
\begin{align*}
 |R^{\otimes n}(s,x;t,y)|
 &\le\frac{C_{\mathrm{conv}}^n h^{n\beta-1}}{\Gamma(n\beta)}g_\kappa(h,y-x),\\
 |(Z\otimes R^{\otimes n})(s,x;t,y)|
 &\le\frac{C C_{\mathrm{conv}}^n h^{n\beta}}{\Gamma(1+n\beta)}g_\kappa(h,y-x).
\end{align*}
{\small\noindent($h=t-s>0,\ n\in\mathbb N,\ 0\le s<t\le T,\ x,y\in\mathbb R^d$.)}\par
Apply \eqref{eq:REFC_duhamel} repeatedly on the shorter interval $[s,u]$. After $n$ iterations the kernel acting on $\nu^\Psi_s$ is the sum of $Z$ and $Z\otimes R^{\otimes j}$ ($1\le j<n$), and the remainder satisfies
\[
 \left|\int_s^t\nu^\Psi_u(\mathcal R^{\otimes n}_{u,t}f)\,du\right|
 \le \mathbb E|\Psi|\,\|f\|_\infty
       \frac{C_{\mathrm{conv}}^n h^{n\beta}}{\Gamma(1+n\beta)}
 \longrightarrow0 .
\]
Here $\mathcal R^{\otimes n}$ is the operator of $R^{\otimes n}$. The norm in \eqref{eq:fact109:pde:operator-norm} has been used only for the known residual kernel. In each iteration the outer time is fixed and bounded Borel test functions may be substituted. Measurability before integration follows from measurability of $(u,\omega)\mapsto X_u(\omega)$ and of the kernels; Fubini's theorem follows from the absolute convolution estimates. The limit follows from growth of the Gamma function.
Define
\begin{equation}\label{eq:REFC_parametrix_series}
 p(s,x;t,y)=Z(s,x;t,y)+\sum_{n\ge1}(Z\otimes R^{\otimes n})(s,x;t,y).
\end{equation}
{\small\noindent($0\le s<t\le T,\ x,y\in\mathbb R^d$; each intermediate variable in the convolutions is integrated over the ordered time simplex and $\mathbb R^d$ with Lebesgue measure.)}\par
For this Borel kernel,
\begin{equation}\label{bm93:cond}
 \mathbb E[\Psi f(X_t)]
 =\mathbb E\left[\Psi\int_{\mathbb R^d}p(s,X_s;t,y)f(y)\,dy\right].
\end{equation}
The absolute series is bounded by $C g_\kappa(h,y-x)$. The density is determined for deterministic initial points; applying \eqref{bm93:cond} successively from later times determines every finite-dimensional distribution. Uniqueness of the continuous-path law follows. Thus $P_{s,t}$ is a measurable transition kernel; no Markov property has been assumed up to this point.

\emph{Continuity in the outer variables and initial-point differentiation.}
The variation of $Q_{s,t}(y)$ is bounded using the symmetric difference of time intervals and $Lh|y-y'|^\alpha$, so it is jointly continuous. In term $n\ge1$, write $r_0=s<r_1<\cdots<r_n<r_{n+1}=t$ and $u_j=r_{j+1}-r_j$. The initial point $x$ appears only in the first $Z$.
For $k=0,1$, replace it by $D_x^kZ$ and integrate the absolute product over all intermediate positions. The result is bounded by
\[
 C C_R^n g_\kappa(h,y-x)\,u_0^{-k/2}\prod_{j=1}^n u_j^{\beta-1}.
\]
Time integration thus gives
\begin{equation}\label{bm93:seriesbound}
 C g_\kappa(h,y-x)
 \frac{\Gamma(1-k/2)C_{\mathrm{conv}}^n h^{n\beta-k/2}}
      {\Gamma(1-k/2+n\beta)} .
\end{equation}
First restrict every $u_j$ to be at least $\delta>0$. Integrate over $[0,T]^n$ with indicator functions, keeping the physical times $r_1,\ldots,r_n$ fixed. The cutoff faces are null sets; at fixed intermediate times and positions $b(r_j,z_j)$ does not vary. The last factor $A(r_n,y)$ is spatially continuous. Restricting the outer variables to a compact set gives the integrable bound $C_{\delta,n}\exp(-c_n\sum_j|z_j|^2)$ for both the truncated product and its initial-point derivative, using the sum of squared differences of adjacent positions. Thus differentiation under the integral is valid and both functions are jointly continuous.

Next estimate the part removed when $h\ge h_*>0$. Use $u_j/h$ only in the bound, integrating over those parts of the simplex where a coordinate is below $\delta/h_*$. The exponents have parameters $1-k/2,\beta,\ldots,\beta$, all positive, hence the error vanishes uniformly for fixed $n$. Each untruncated term is differentiable in the initial point, and \eqref{bm93:seriesbound} gives local uniform convergence of both series. This proves joint continuity and \eqref{eq:REFC_free_gradient}. Pointwise convergence of $b$ after time rescaling is not used.
For every initial point, nonnegativity of the density holds at all terminal points by continuity. The composition identity obtained from \eqref{bm93:cond} also holds pointwise, since both sides are continuous in the terminal position by dominated convergence with Gaussian bounds.

Restarting at stopping times $\tau\le T$ also holds. For bounded continuous $f$ and $a>0$, take terminal time $(u+a)\wedge T$.
The map $(u,z)\mapsto P_{u,(u+a)\wedge T}f(z)$ is continuous for $u<T$ by the continuity above and dominated convergence, and at $u=T$ with $P_{T,T}f=f$ by the Gaussian tail bound. Approximate $\tau$ from above on finite grids, multiply by bounded $\mathcal F_\tau$-measurable variables, apply \eqref{bm93:cond} at the grid points and pass to the limit by continuity. Iterating at finitely many time lags and applying a monotone class theorem gives the path-law version.

\emph{Lower bound by a chain of small balls.}
The series gives $|p(s,x;t,y)-Z(s,x;t,y)|\le C h^\beta g_\kappa(h,y-x)$ for $h\le1$.
Since $Z(s,x;t,y)\ge c h^{-d/2}$ for $|y-x|\le\sqrt h$, there is $h_0>0$ such that $p(s,x;t,y)\ge c_0h^{-d/2}$ for $h\le h_0$ in that region.
Take $N=\lceil1+h/h_0+16|y-x|^2/h\rceil$, $q=h/N$ and bound the semigroup integral from below over balls of radius $\sqrt q/8$ about the interior subdivision points of the line segment. Adjacent points are within $\sqrt q$, and the product lower bound is $c_0^N q^{-dN/2}(v_d8^{-d}q^{d/2})^{N-1}\ge c h^{-d/2}e^{-CN}$. This gives the lower bound of \eqref{eq:REFC_free_gaussian}.
\end{proof}
\par\smallskip\noindent\refstepcounter{theorem}\label{bm93:local}\textbf{Auxiliary Lemma~\thetheorem\quad Local approximation by free transitions and initial-point gradients}\par\nobreak
Use the free transitions $P_{s,t}$ with the upper bound in \eqref{eq:REFC_free_gaussian}, \eqref{eq:REFC_free_gradient}, and joint continuity of $p,D_xp$. Let $0<v\le T$ and $U:(0,v)\times\R^d\to\R$ be Borel with $|U|\le B$. Suppose on every compact subset of an open set $O\subset(0,v)\times\R^d$, uniformly for small $h>0$,
\begin{equation}\label{bm93:defect}
 |U(s,x)-P_{s,s+h}U(s+h,\cdot)(x)|\le B\,\omega(h),
\end{equation}
where the nondecreasing function $\omega:(0,h_0]\to[0,\infty)$ may depend on the compact set and satisfies
$\int_0^{h_0}\omega(u)u^{-3/2}du<\infty$. Then $U,\nabla_xU$ are continuous in $O$ and $\sup_K|\nabla_xU|\le C_K B$ for each $K\Subset O$. The constant depends on the free-kernel bounds, the neighborhood size, and $h_0,\omega$ there.
\begin{proof}
Work in a slightly larger compact neighborhood of $K$ and decrease $a,h_0$ so that spatial balls of radius $a>0$ and future time intervals of length $2h_0$ fit around each point. Apply \eqref{bm93:defect} on the enlarged set.
Set $F_h(s,x)=P_{s,s+h}U(s+h,\cdot)(x)$. By kernel composition,
\[
 F_{h/2}-F_h=P_{s,s+h/2}
 \big[U(s+h/2,\cdot)-P_{s+h/2,s+h}U(s+h,\cdot)\big](x).
\]
The bracket is bounded in absolute value by $B\omega(h/2)$ inside $B(x,a)$ and by $2B$ outside. Only the outer kernel is differentiated in the initial point; the ball serves to split the integral after differentiation. Thus
\[
 |\nabla_x(F_{h/2}-F_h)|\le CB h^{-1/2}\{\omega(h)+e^{-ca^2/h}\}.
\]
For $0<h\le h_0/2$, sum the right-hand side over $h_j=2^{-j}h$. Comparison with integrals on $[h_j,2h_j]$ bounds the sum by
\begin{equation}\label{bm93:sum}
 CB\int_0^{2h}\{\omega(u)+e^{-ca^2/u}\}u^{-3/2}du.
\end{equation}
Since $F_{h_j}\to U$ and the derivatives converge uniformly, the fundamental theorem of calculus on spatial line segments gives existence of $\nabla_xU$ and bounds $|\nabla_x U-\nabla_x F_h|$ by \eqref{bm93:sum}. For fixed $h$, $|\nabla_xF_h|\le CB/\sqrt h$, giving the asserted bound.

For time continuity, fix $t=s_0+\epsilon$ at $(s_0,x_0)\in K$. If $|s-s_0|<\epsilon/2$, both preceding error bounds apply with $h=t-s$. For fixed $\epsilon$, $P_{s,t}U(t,\cdot)$ and its initial-point gradient are jointly continuous by dominated convergence. Thus the limiting oscillation as $(s,x)\to(s_0,x_0)$ is bounded by twice the sum of the right-hand sides of \eqref{bm93:defect} and \eqref{bm93:sum} with $h=3\epsilon/2$. Let $\epsilon\downarrow0$.
\end{proof}

\par\smallskip\noindent\refstepcounter{theorem}\label{bm68:grad}\textbf{Auxiliary Lemma~\thetheorem\quad Recovering interior gradients from future position measures}\par\nobreak
Use the free laws $P_{s,x}$ and continuous density $p$ of Lemma~\ref{fact109:pde:free-kernel}. Let $\mathcal D_G=\{(s,x):0\le s\le T,\ x\in G(s)\}$ be relatively open. Define $k_G(s,x;r,y)$ as $p(s,x;r,y)$ times the probability that the free bridge from $x$ to $y$ stays in $G$ on $[s,r]$. Use a continuous-path version of the bridge with density $p(v,X_v;r,y)/p(s,x;r,y)$ relative to $P_{s,x}$ up to each $s<v<r$. Fix $0<r\le T$ and, for a finite signed measure $\eta$ on $G(r)$, set
\[
 U_\eta(s,x)=\int_{G(r)}k_G(s,x;r,y)\eta(dy)\quad(s<r,\ x\in G(s)).
\]
On $K\Subset\mathcal D_G\cap((0,r)\times\R^d)$, $U_\eta,\nabla_xU_\eta$ are continuous and
\begin{equation}\label{bm68:gradbound}
 \sup_K(|U_\eta|+|\nabla_xU_\eta|)\le C_{K,r}\|\eta\|_{\rm TV}.
\end{equation}
Consequently, total variation convergence $\eta_n\to\eta$ implies local uniform convergence of both functions, and on the interior where $U_\eta>0$ also of their logarithmic gradients (defined for sufficiently large $n$ on each compact set).
If $\eta(dy)=f(y)dy$ for a bounded Borel function $f$, the same continuity and bound \eqref{bm68:gradbound} hold with right-hand side $C_{K,r}\|f\|_\infty$, without assuming finite total mass.
\begin{proof}
Cover $K$ by finitely many slightly larger interior ball cylinders and choose a common time $v$ between their closures and $r$. The free upper bound gives $g(z)=\int_{G(r)} k_G(v,z;r,y)\eta(dy)$ with
$\|g\|_\infty\le C(r-v)^{-d/2}\|\eta\|_{\rm TV}$. For each fixed $y$, apply the bridge density to products of cylinder functions before and after $v$. Divide the numerator $p(w,X_w;r,y)$ at the last observation time $w\in(v,r)$ by $p(v,X_v;r,y)$ and take this latter factor outside the conditional expectation. The Markov property gives the bridge integral from $X_v$ to $y$ for the latter segment. Since the terminal position is fixed, the monotone class theorem permits survival events on both segments. Absolute convergence against the total variation of a finite signed measure permits decomposition at $v$ even for $\eta$ containing point masses. Thus
\[
 U_\eta(s,x)=E_{s,x}[\mathbf1_{\{X_u\in G(u),\ s\le u\le v\}}g(X_v)] .
\]
For bounded densities, $\int_{G(r)} k_G(v,z;r,y)|f(y)|dy\le\|f\|_\infty$, permitting the same composition by absolute convergence, with $\|g\|_\infty\le\|f\|_\infty$.
Extend $U=U_\eta$ by zero outside each cross-section; for $0<s<v$, $|U|\le B=\|g\|_\infty$. The integral representation and kernel measurability imply Borel measurability. On each interior compact set we may choose common $a,h_0$ such that $[s,s+h_0]\times\overline B(x,a)\subset\mathcal D_G$, $s+h_0<v$. Splitting at $s+h$, the difference between $U(s,x)$ and $P_{s,s+h}U(s+h,\cdot)(x)$ arises only from paths exiting by $s+h$. For small $h$ the bounded drift contributes displacement at most $a/2$. The coordinate martingale increments have diagonal quadratic covariations bounded by $\Lambda h$, so the maximal inequality for positive and negative exponential martingales bounds the exit probability by $2d\exp\{-a^2/(8d\Lambda h)\}$, where $\Lambda$ bounds the covariance. Thus \eqref{bm93:defect} holds with $\omega(h)=C e^{-ca^2/h}$, integrable in \eqref{bm93:sum}. Auxiliary Lemma~\ref{bm93:local} gives the required continuity and bound. Apply this to $\eta_n-\eta$ for convergence and use $\min_K U_\eta>0$ for the logarithmic gradients.
\end{proof}

\par\smallskip\noindent\refstepcounter{theorem}\label{j203:cov}\textbf{General Lemma~\thetheorem\quad Covariation from first-order spatial regularity}\par\nobreak
Let $0\le s<T<\infty$, and on a usual stochastic basis let $X$ be an $\mathbb R^d$-valued continuous semimartingale and $M$ a real continuous local martingale. Suppose deterministic $f:[s,T]\times\mathbb R^d\to\mathbb R$ is once differentiable in space and $f,\nabla_xf$ are jointly continuous. If $Y_t=f(t,X_t)$ is a continuous semimartingale, then on $[s,T]$,
\begin{equation}\label{eq:j203:cov}
 [Y,M]_t-[Y,M]_s
 =\sum_{i=1}^d\int_s^t\partial_i f(r,X_r)\,d[X^i,M]_r .
\end{equation}
The right-hand side consists of pathwise Stieltjes integrals against finite variation covariation measures. If $f$ is defined only on an open spacetime set $U$ and $Y=f(\cdot,X)$ holds there locally, the same identity holds on stopped intervals where the spacetime path lies in $U$.
\begin{proof}
By spatial cutoffs and stopping, assume that $f,\nabla f$ are bounded and uniformly continuous and that the total variation of the finite variation part in $X=X_s+V+N$ and $\sum_i[N^i]_T+[M]_T$ are integrable. Exhaust bounded spatial sets and these clocks in the general case. For $h\ge0$ define
\[
 \begin{aligned}
 \omega_f^t(h)
 &=\sup_{\substack{s\le u,v\le T,\ |u-v|\le h\\x\in\mathbb R^d}}
        |f(u,x)-f(v,x)|,\\
 \omega_{\nabla f}(h)
 &=\sup_{\substack{s\le u,v\le T\\|u-v|+|x-y|\le h}}
        |\nabla f(u,x)-\nabla f(v,y)|
 \quad(x,y\in\mathbb R^d).
 \end{aligned}
\]
For a deterministic partition $s=t_0<\cdots<t_l=T$ of mesh $|\pi|$, denote increments by $\Delta_j$. Then
\[
 \Delta_jY=a_j+\nabla f(t_j,X_{t_j})\cdot\Delta_jX+e_j,
 \qquad a_j=f(t_{j+1},X_{t_j})-f(t_j,X_{t_j}) .
\]
The variable $a_j$ is $\mathcal F_{t_j}$-measurable and $|a_j|\le\omega_f^t(|\pi|)$. By the It\^o isometry and the $L^2$ maximal inequality,
\[
 E\max_{0\le k\le l}\left|\sum_{j<k}a_j\Delta_jM\right|^2
 \le4\omega_f^t(|\pi|)^2 E([M]_T-[M]_s)\longrightarrow0 .
\]
The first-order remainder satisfies
\[
 \sum_j|e_j\Delta_jM|
 \le\omega_{\nabla f}(|\pi|+\max_j|\Delta_jX|)
       \left(\sum_j|\Delta_jX|^2\right)^{1/2}
       \left(\sum_j|\Delta_jM|^2\right)^{1/2}\longrightarrow0
\]
in probability. The last two factors are bounded in probability by quadratic variation, while the first tends to zero by continuity.
The remaining weighted product sums converge uniformly in time in probability to $\sum_i\int_s^t\partial_i f(r,X_r)\,d[X^i,M]_r$. Indeed, applying the product formula to each $\Delta_jX^i\Delta_jM$, besides the covariation increment there are
$\int_{t_j}^{t_{j+1}}(X^i_r-X^i_{t_j})dM_r$ and $\int_{t_j}^{t_{j+1}}(M_r-M_{t_j})dX^i_r$.
With bounded left-endpoint weights, the martingale terms vanish by the isometry and maximal inequality; the finite variation term vanishes by the bound
$\max_j\sup_{r\in[t_j,t_{j+1}]}|M_r-M_{t_j}|\operatorname{Var}_{[s,T]}V$.
For covariation terms use Riemann--Stieltjes sums with continuous weights. The final partial subinterval is negligible by uniform continuity of paths.
Since the product sums on the left converge uniformly in time in probability to $[Y,M]_t-[Y,M]_s$, \eqref{eq:j203:cov} follows.
For the local version, multiply $f$ by a smooth cutoff near a compact spacetime subset of $U$, extend to the whole space, and stop the product sums upon exit. The error on the subinterval containing the stopping time also vanishes by continuity.
\end{proof}

\par\smallskip\noindent\refstepcounter{theorem}\label{bm68:pair}\textbf{General Lemma~\thetheorem\quad Finite endpoint measures and a bounded middle kernel}\par\nobreak
Let $E_-,E_+,S$ be measurable spaces and $J(x,y;d\omega)$ a finite positive kernel from $E_-\times E_+$ to $S$ with $j(x,y)=J(x,y;S)\le L<\infty$. For finite positive measures $\alpha,\beta$, set
\[
 M_J(\alpha,\beta)=\iint_{E_-\times E_+} J(x,y;\cdot)\,\alpha(dx)\beta(dy),\qquad
 H_\beta(x)=\int_{E_+} j(x,y)\beta(dy).
\]
Take the total mass of the variation measure as its norm. Then
\[
 \begin{aligned}
 \|M_J(\alpha_n,\beta_n)-M_J(\alpha,\beta)\|_{\rm TV}
 &\le L\{\|\alpha_n-\alpha\|_{\rm TV}\|\beta_n\|_{\rm TV}
       +\|\alpha\|_{\rm TV}\|\beta_n-\beta\|_{\rm TV}\},\\
 \sup_x|H_{\beta_n}(x)-H_\beta(x)|&\le L\|\beta_n-\beta\|_{\rm TV}.
 \end{aligned}
\]
In particular, under total variation convergence at both ends and $Z=M_J(\alpha,\beta)(S)>0$, the difference after normalization is bounded by $2/Z$ times the first right-hand side (when the approximating mass is positive).
\begin{proof}
Split the product difference as $(\alpha_n-\alpha)\otimes\beta_n+\alpha\otimes(\beta_n-\beta)$ and test with measurable functions bounded by $1$. The second inequality is the same calculation for one side. For $M_n=M_J(\alpha_n,\beta_n)$ and $Z_n=M_n(S)$, the norm of the difference between $M_n/Z_n$ and $M_n/Z$ is $|Z_n-Z|/Z$.
\end{proof}

\par\smallskip\noindent\refstepcounter{theorem}\label{bm91:density}\textbf{Auxiliary Lemma~\thetheorem\quad Stopped densities from random initial values}\par\nobreak
Let $0<s<t<T$ and let $B$ be an $m$-dimensional Brownian motion in a filtration satisfying the usual conditions. Start the free solution $Y$, with bounded coefficients $b,\sigma$ Borel in time and uniformly Lipschitz in space, from an $\mathcal F_s$-measurable $Y_s$. On an open set $D\subset(0,T)\times\R^d$, let $H,\nabla_x H$ be continuous with $H>0$, and let $E_{u,v}$ be the event that the spacetime path on $[u,v]$ lies in $D$. Suppose $(s,Y_s)\in D$ almost surely and
\[
 H(u,y)=\E_{u,y}[\mathbf1_{E_{u,t}}H(t,Y_t)]
 \quad(s\le u<t,\ (u,y)\in D).
\]
Products are zero outside the domain. Put $D_n=\{p=(v,y)\in D:d(p,D^c)>1/n,\ |y|<n\}$ and
\[
 \tau_n=t\wedge\inf\{v\in[s,t]:(v,Y_v)\notin D_n\},\qquad
 U_v=\mathbf1_{\{s<v\le\tau_n\}}\sigma(v,Y_v)^\top\nabla_x\log H(v,Y_v)
\]
(with zero value when the indicator vanishes). Then there is a version for which, simultaneously for $s\le u\le t$,
\begin{equation}\label{bm91:exp}
 \E\left[\left.\frac{\mathbf1_{E_{s,t}}H(t,Y_t)}{H(s,Y_s)}
                  \right|\mathcal F_{u\wedge\tau_n}\right]
 =\frac{H(u\wedge\tau_n,Y_{u\wedge\tau_n})}{H(s,Y_s)}
 =\exp\left\{\int_s^u U_v\cdot dB_v-\tfrac12\int_s^u |U_v|^2dv\right\}.
\end{equation}
\begin{proof}
At deterministic time $u$, given $Y_u$, the joint kernel of the future free solution and Brownian increments remains the same when the past is given. For simple initial values this follows from independent increments and strong solution construction. In general, use countably valued approximations to $Y_u$ within $1/k$. With the same increments, the expected squared supremum of the solution difference is at most $C/k^2$ by Lipschitz estimates (first partition the initial values into bounded parts, then sum). Pass to the limit for bounded continuous functions and apply the monotone class theorem. No moment of $Y_u$ is required.

Hence the variable conditioned on the left has mean $1$, and its conditional expectation given $\mathcal F_u$ is $\mathbf1_{E_{s,u}}H(u,Y_u)/H(s,Y_s)$. Denote the right-continuous version with left limits of this closed martingale by $L$. For $s\le u<t$,
\[
 \{\tau_n>u\}=\left\{\min_{s\le v\le u}d((v,Y_v),D_n^c)>0\right\}
\]
is measurable (the minimum is the infimum over a countable dense subset). If the initial point is in $D_n$, the exit point is also in $\overline D_n\subset D$, and the path up to $t$ stays locally in $D$ until just after $\tau_n$. Thus equality at rational times and at $s,t$ extends by right continuity to the stopping time. Otherwise $\tau_n=s$. Optional sampling gives the first equality.

The process $U$ is predictable and bounded: the pair of time and a continuous adapted process is predictable, and $\mathbf1_{(s,\tau_n]}$ is left-continuous and adapted. Write $L^{(n)}_v=L_{v\wedge\tau_n}$, a continuous martingale. Apply General Lemma~\ref{j203:cov} first to each $B^j$, then to $L^{(n)}$ itself, factoring out the $\mathcal F_s$-measurable multiplier $1/H(s,Y_s)$ by localization. This yields
\[
 d[L^{(n)},B^j]_v=L^{(n)}_v U_v^j\,dv,\qquad
 d[L^{(n)}]_v=\frac{\nabla_x H(v,Y_v)^\top}{H(s,Y_s)}d[Y,L^{(n)}]_v
       =(L^{(n)}_v)^2|U_v|^2dv
\]
(the middle equality holds until stopping). Hence $L^{(n)}-1-\int_s^\cdot L^{(n)}_v U_v\cdot dB_v$ is a continuous local martingale of zero quadratic variation and is zero. This proves the second equality.
\end{proof}

\par\smallskip\noindent\refstepcounter{theorem}\label{bm91:close}\textbf{General Lemma~\thetheorem\quad From interior increments to martingales on the closed interval}\par\nobreak
Let $M$ be a continuous adapted vector process and $C$ a continuous adapted symmetric matrix process on $[0,T]$, with $M_0=C_0=0$, $C$ increasing in the positive semidefinite order, and $\E\operatorname{tr} C_T<\infty$. If for every $0<s<t<T$, $M_v-M_s$ is a local martingale on $[s,t]$ with quadratic covariation $C_v-C_s$, then even after usual augmentation $M$ is a square-integrable martingale on the closed interval with $[M]=C$.
\begin{proof}
In the interior apply the isometry to localized increments. Differences of two stopped increments are bounded in squared mean by the expected trace of the corresponding covariation, and dominated convergence gives an $L^2$ Cauchy sequence. Removing stopping gives
$\E|M_v-M_u|^2=\E\operatorname{tr}(C_v-C_u)$. Differences from a fixed interior time have $L^2$ limits at both endpoints, identified by continuity. Since $M_0=0$, the interior values themselves are in $L^2$. For $0\le u<v\le T$ take interior $u_j\downarrow u$, $v_j\uparrow v$. Bounded test variables in $\mathcal F_{u+}$ are admissible at each $\mathcal F_{u_j}$. The increments and
\[
 (M_{v_j}-M_{u_j})(M_{v_j}-M_{u_j})^\top-(C_{v_j}-C_{u_j})
\]
have conditional mean zero, which passes to their $L^1$ limits. The first increment also has zero expected product with $M_u$, hence $MM^\top-C$ is a martingale. Completion preserves the identities.
\end{proof}

\begin{cor}[From stopped densities to the full-time weak equation]\label{bm87:stop}
Let $b,\sigma$ on the whole space be Borel in time, bounded and spatially Lipschitz uniformly in time, with $\sigma\in\R^{d\times m}$ and $0<\lambda I_d\le A=\sigma\sigma^\top\le\Lambda I_d$. Let $\mathcal D_G$ be relatively open and $k_G$ the killed density of this diffusion. Suppose a continuous path law $Q_G$ almost surely satisfies simultaneously $X_0=a$, $X_v\in G(v)\ (0<v<T)$, with $X_T=e$ for a fixed endpoint and $X_T\in G(T)$ for a free endpoint. The positive future function $H_G$ satisfies $H_G(s,x)=\int_{G(t)}k_G(s,x;t,y)H_G(t,y)dy$ for $0<s<t<T$, and $H_G,\nabla_xH_G$ are continuous in the interior. For $0<s<t<T$, suppose the finite initial-end measure $\alpha_{G,s}$, constant $Z_G>0$, and middle conditional law satisfy the following identities, with $\mathcal F_s^X=\sigma(X_u:0\le u\le s)$ and $Q_{G,s,x}$ the conditional path law on $[s,t]$ given $\mathcal F_s^X$ at $X_s=x$:
\begin{equation}\label{bm76:law}
 \begin{aligned}
 \pi_{G,s}(dx)&=Z_G^{-1}H_G(s,x)\alpha_{G,s}(dx),\\
 Q_{G,s,x}(d\omega)&=L_t\,P_{s,x}(d\omega),\qquad x=X_s,\\
 L_v&=\mathbf1_{\{X_u\in G(u),\ s\le u\le v\}}
             H_G(v,X_v)/H_G(s,x),\qquad s\le v\le t.
 \end{aligned}
\end{equation}
Here $P_{s,x}$ denotes the free path law on $[s,t]$ and the product defining $L_v$ is zero off the indicated survival event.

\emph{Interior intervals.} Assume $U_{G,t}=\sup_{G(t)}H_G(t,\cdot)<\infty$ for every $0<t<T$. Then on each $[s,t]\subset(0,T)$ the coordinate drift is $b+A\nabla_x\log H_G$, the covariation rate is $A$, and \eqref{bm76:energy} holds.

\emph{Extension to both endpoints.} Suppose additionally that for some $C>0$, $N,N'\ge0$,
\[
 \|\alpha_{G,s}\|\le Cs^{-N},\qquad
 U_{G,t}\le C(T-t)^{-N'}.
\]
These bounds imply the construction of a weak solution on the closed interval of
\[dX_v=(b+A\nabla_x\log H_G)(v,X_v)dv+\sigma(v,X_v)dW_v,\] expressed with the specified factor $\sigma$, expected integrability of the correction to powers $1\le q<2$, and almost sure divergence of its squared integral on $[s,T]$ for each $0<s<T$ when the terminal endpoint is fixed. If both bounds are uniform, the expected squared integral is also finite.
\end{cor}
\begin{proof}
We use \eqref{bm76:law} as a hypothesis, independently of the construction of the entrance laws.

\emph{Stopped densities and covariation.}
Fix $x\in G(s)$ and take the strong solution of the free equation with an $m$-dimensional Brownian motion $B$ and usual filtration. Apply Auxiliary Lemma~\ref{bm91:density} with $D=\mathcal D_G\cap((0,T)\times\R^d)$ and $H=H_G$. Use its $D_n,\tau_n$, starting with $(s,x)\in D_n$.
Set $\theta_v=\sigma(v,X_v)^\top\nabla_x\log H_G(v,X_v)$. By \eqref{bm91:exp}, until stopping $dL_v=L_v\theta_v\cdot dB_v$, and $L_{\tau_n}\le U_{G,t}/H_G(s,x)$ by the conditional expectation of the terminal value.

Under the probability with density $L_{\tau_n}$, $\widetilde B=B-\int_s^{\cdot\wedge\tau_n}\theta_v\,dv$ is Brownian motion. The probability with density $L_t$ agrees with it on $\mathcal F_{\tau_n}^B$, transferring the stopped martingale identities: the stopped increment after $u$ vanishes on $\{\tau_n\le u\}$, and an $\mathcal F_u^B$ test variable multiplied by $\mathbf1_{\{u<\tau_n\}}$ is $\mathcal F_{\tau_n}^B$-measurable. Thus the coordinate drift is $b+\sigma\theta$, the covariation rate is $A$, and
\[
 \log L_{\tau_n}=\int_s^{\tau_n}\theta_v\cdot d\widetilde B_v+
                   \tfrac12\int_s^{\tau_n}|\theta_v|^2dv .
\]
The left-hand side is bounded above by $\log(U_{G,t}/H_G(s,x))$. Under the weighted law, the graph on $[s,t]$ is a compact subset of $D$, so pathwise $\tau_n=t$ for all sufficiently large $n$. The stopped stochastic integral has mean zero under the stopped-density law because its integrand is bounded. Taking expectations, applying monotone convergence, and integrating by \eqref{bm76:law} gives
\begin{equation}\label{bm76:energy}
 \begin{aligned}
 \tfrac12\E_{Q_G}\int_s^t|\theta_v|^2dv
 &\le\int\log\frac{U_{G,t}}{H_G(s,x)}\,\pi_{G,s}(dx)\\
 &\le\log\frac{U_{G,t}\|\alpha_{G,s}\|}{Z_G}.
 \end{aligned}
\end{equation}
The last inequality is Jensen's, with the mean of the ratio inside the logarithm equal to the displayed finite quantity. There is no need to integrate the post-exit logarithm under the free law.

\emph{Integrals at both endpoints.}
Define $c_G=A\nabla_x\log H_G$. Then $|c_G(v,X_v)|^2=|\sigma\theta_v|^2\le\Lambda|\theta_v|^2$.
Let $l=2^{-j}T$, $j\ge2$, and $I=[l,2l]$ or $[T-2l,T-l]$.
The bounds $\|\alpha_{G,s}\|\le Cs^{-N}$ and the above estimate on $U_{G,t}$ bound the right-hand side of \eqref{bm76:energy} by $C(1+j)$ on each band. H\"older's inequality for the product of time and probability gives
\[
 \E_{Q_G}\int_I|c_G(v,X_v)|^q\,dv
 \le l^{1-q/2}\left(\Lambda\E_{Q_G}\int_I|\theta_v|^2dv\right)^{q/2}
 \le C_q l^{1-q/2}(1+j)^{q/2}.
\]
The two sequences cover $(0,T)$, and the sum is finite for $1\le q<2$. Whenever both bounds are uniform, not merely for interior initial points and free endpoints, we may let both endpoints approach directly in \eqref{bm76:energy}.

\emph{Full-time martingale.}
With the correction defined as zero at endpoints, put
\[
 M_u=X_u-a-\int_0^u(b+c_G)(v,X_v)\,dv.
\]
This is continuous including the endpoints. For fixed $x$ above, $M_u-M_s$ remains a square-integrable martingale on $[s,t]$ after removal of stopping, because the covariation rate is bounded. Restrict to the coordinate filtration and recover the past using \eqref{bm76:law}: for $s\le u<v\le t$, the increment has zero expectation against products of bounded test variables up to $s$ and bounded path functions on $[s,u]$, and similarly for the product martingale identities. The monotone class theorem extends these to the entire past. In particular,
\[
 \E_{Q_G}|M_v-M_u|^2\le d\Lambda(v-u)\qquad(0<u<v<T).
\]
The process $C_u=\int_0^u A(v,X_v)dv$ satisfies $\E\operatorname{tr} C_T\le d\Lambda T$. General Lemma~\ref{bm91:close} gives $[M]=C$ over the full interval.

\emph{Recovering the specified factor.}
Adjoin an independent $m$-dimensional Brownian motion $B'$ on a product space. Evaluating coefficients at $(v,X_v)$, set
\begin{equation}\label{bm76:noise}
 J_v=\sigma^\top A^{-1},\quad P_v=J_v\sigma,\qquad
 W_u=\int_0^u J_v\,dM_v+\int_0^u(I_m-P_v)\,dB'_v.
\end{equation}
Borel measurability in time and continuous adaptedness of $X$ imply predictability of the integrands, and $J_v\in\R^{m\times d}$ satisfies
\[
 J_v^\top J_v=A^{-1}\sigma\sigma^\top A^{-1}=A^{-1},
 \qquad \|J_v\|_{\rm op}\le\lambda^{-1/2}.
\]
On the independent product space, products of components of $M$ and $B'$ are martingales by testing with product events in their respective pasts. Since $P_v=P_v^\top=P_v^2$, $J_v A J_v^\top=P_v$ and the cross-covariations vanish under the independent extension,
\[
 [W]_u=\int_0^u\{P_v+(I_m-P_v)^2\}\,dv=uI_m.
\]
L\'evy's characterization and $\sigma J_v=I_d$, $\sigma(I_m-P_v)=0$ give the desired Brownian motion $W$ and $\int_0^\cdot\sigma\,dW=M$.

\emph{Limiting integrability exponent at a fixed endpoint.}
Fix interior $s>0$. Then $\lambda|\theta|^2\le|c_G|^2$. Let $\zeta_n$ be the first time $\int_s^u|\theta_v|^2dv$ reaches $n$, or $T$ if it does not. For $s\le u<T$, $\{\zeta_n\le u\}=\{\int_s^u|\theta_v|^2dv\ge n\}$. Local boundedness in the interior makes the cumulative integral continuous before $T$; even if $\zeta_n=T$, the stopped integral is at most $n$ by monotone convergence. The stochastic exponential of $-\mathbf1_{(s,\zeta_n]}\theta$ against $W$ defines an equivalent probability since the integrated square is at most $n$. Under it, $W+\int_s^{\cdot\wedge\zeta_n}\theta_vdv$ (equal to $W$ before $s$) is Brownian motion. Use it to solve the free equation from $X_s$ until $T$. By pathwise uniqueness and continuity, on $\{\zeta_n=T\}$ its endpoint equals $X_T=e$. But the free endpoint has a density even given $X_s$, so this event is null. Take the union over $n$ to obtain the claim. Rational $s$ and monotonicity of the integrals give the conclusion simultaneously for all $s$.
\end{proof}

\begin{externalresult}[Boundary initial points, bridges to points, and local comparison]\label{bm88:lit}
The following extracts are for comparison of settings and conclusions; the proofs here do not assume these theorems.
\begin{enumerate}
\item Riabov~\cite[Theorem 1.1]{Ria88}. For a fixed open convex set $D$ whose boundary near $a\in\partial D$ is $C^2$, using the Brownian survival probability $h(s,x)=P_{s,x}\{X_v\in D,\ s\le v\le T\}$, the boundary-initial problem $dX_s=dW_s+\nabla\log h(s,X_s)ds$ has a unique strong solution, with $X_0=a$, $X_t\in D$ for Lebesgue-a.e. $t\in(0,T)$, and law equal to the conditional law in that paper. We do not infer pathwise uniqueness from our uniqueness in law.
\item \c{C}etin--Danilova~\cite[Theorem 2.2]{CD88}. Under all the hypotheses of their time-homogeneous Theorem 2.2 (including the additional potential-density conditions when Assumption 2.3 is used), suppose the reference measure has no atom at the terminal point $z$, $p(T,x,z)>0$, and $h(s,y)=p(T-s,y,z)$ satisfies its $C^{1,2}$ conditions. A weak solution for the bridge with correction $A\nabla\log h$ reaches $z$, and weak uniqueness holds under $h(s,\cdot)>0$ for $s<T$. Here $p$ is the transition density in that paper.
\item De Silva--Savin~\cite[Theorem 1.1]{DS88}. In their graph cylinder $\mathcal C_1$, suppose the boundary is spatially Lipschitz and temporally $1/2$-H\"older. For positive solutions of $\partial_t u=Lu,\ \partial_t v=Lv$ for $L=\operatorname{tr}(A(x)D^2)$ or $L=\operatorname{div}(A(x)\nabla)$ with uniformly elliptic $A(x)$, if $u$ vanishes continuously on the graph, then $u/v\le C u(E_+)/v(E_-)$ on $\mathcal C_{1/2}$. Here $E_\pm$ are their comparison points at times $\pm1/2$. This local ratio estimate differs in conclusion from total variation convergence of surviving paths.
\end{enumerate}
\end{externalresult}
\begin{externalresult}[Starting from the vertex of a fixed cone]\label{bm97:free}
We recall the circular-cone case of the limit theorem of Garbit~\cite{Gar97}. Let $d\ge2$, $0<\theta<\pi/2$,
$C=\{x\in\R^d:x_d>|x|\cos\theta\}$, and let $P_x$ denote standard Brownian motion from $x$. For $\tau_C=\inf\{t\ge0:X_t\notin C\}$, there is a probability $Q_C$ on continuous paths such that
\[
 P_x(X_{[0,1]}\in\cdot\mid\tau_C>1)\Longrightarrow Q_C
 \qquad(C\ni x\to0).
\]
This is a special case of the smooth convex cones treated there.
\end{externalresult}

\begin{externalresult}[Bridges with positive densities and half-line endpoints]\label{bm97:bridges}
\begin{enumerate}
\item We state the continuous-density case of Chaumont--Uribe Bravo~\cite[Theorem 1, Corollary 1]{CU97}. Let a conservative Feller process on a locally compact separable complete metric space $S$ have jointly continuous transition density $p_t(x,y)$ with respect to a full-support $\sigma$-finite measure $\mu$, with
$p_t(x,y)=\int_S p_s(x,z)p_{t-s}(z,y)\mu(dz)$ for all points and $0<s<t$. If $p_t(x,y)>0$, the restriction of $P_x(\cdot\mid X_t\in B(y,\epsilon))$ to $[0,t]$ converges weakly to the bridge law as $\epsilon\downarrow0$. Bridge laws extended constantly after their terminal times are weakly continuous in $(x,y,t)$ on this positivity set in Skorokhod space.
\item Uribe Bravo~\cite[Theorem 1]{UB97}. Let a real L\'evy process $X$ satisfy $\int_\R|\E_0 e^{iuX_t}|du<\infty$ for all $t>0$, and suppose the first entrance times from zero into both open half-lines are almost surely zero. Bridges of duration $T>0$ of the process conditioned to stay positive (the transform of the process killed upon exit into the negative side by the renewal function of descending ladder heights) can be constructed for $x,y\ge0$, and they are weakly continuous in $(x,y)$.
\end{enumerate}
\end{externalresult}

\begin{example}[Why the two bridges coincide on a fixed half-line]\label{bm97:half}
Let $G(t)=(0,\infty)$, and let $n_t$ be the normal density with mean zero and variance $t$. By the reflection principle, the killed density of standard Brownian motion is $k_t(x,y)=n_t(y-x)-n_t(y+x)$. The transform by $h(x)=x$ (Brownian motion conditioned to stay positive) has density $p_t^\uparrow(x,y)=yk_t(x,y)/x$ for $x,y>0$. Let $0=t_0<\cdots<t_j=T$, $x_0=x,x_j=y$. For all $x_i>0$,
\[
 \frac{\prod_{i=1}^j p^\uparrow_{t_i-t_{i-1}}(x_{i-1},x_i)}{p_T^\uparrow(x,y)}
 =
 \frac{\prod_{i=1}^j k_{t_i-t_{i-1}}(x_{i-1},x_i)}{k_T(x,y)} .
\]
The right-hand side is the joint density of intermediate positions of the Brownian bridge conditioned to stay positive. The two laws coincide on continuous paths and also as both endpoints approach zero by uniqueness of the weak limit. The latter comparison uses that uniform convergence of continuous paths implies Skorokhod convergence.
\end{example}

\begin{externalresult}[Approximation from outside two curves]\label{bm97:moving}
We state the standard Brownian case common to Ishitani--Hatakenaka--Suzuki~\cite[Theorem 3.1]{BHM} and Ishitani--Nishino~\cite[Theorem 3.1]{DHM}. Let $g^\pm\in C^2([0,1])$, $g^-<g^+$, $g^-(0)=0$, $g^+(1)=b>0$, and let $B$ be a Brownian bridge of duration $1$ from $0$ to $b$. There exists a continuous Markov process $Y$ such that
\[
 \law\big(B\mid g^-(t)-\epsilon\le B_t\le g^+(t)+\epsilon
                  \ (0\le t\le1)\big)\Longrightarrow\law(Y)
 \qquad(\epsilon\downarrow0).
\]
The latter manuscript treats one-dimensional diffusions. Both endpoints of $B$ here are independent of $\epsilon$.
\end{externalresult}

\begin{externalresult}[Entrance laws and singularity of diffusion laws]\label{bm98:prior}
\begin{enumerate}
\item Dynkin \cite{Dyn98}, Section~10.1, equations (10.1)--(10.2). Let $p_{s,t}$ be transition kernels (possibly subprobability kernels) between standard Borel spaces $E_s,E_t$, and suppose on $E_s$
\[0<h_s<\infty,\qquad p_{s,t}h_t=h_s.\]
Entrance laws satisfying
\[\nu_s p_{s,t}=\nu_t,\qquad \nu_t(h_t)=1\]
are in affine bijection with Markov laws having transitions \[p^h_{s,t}(x,dy)=p_{s,t}(x,dy)h_t(y)/h_s(x),\] by taking the time-$t$ law as $h_t\nu_t$. The inverse divides the marginals by $h_t$. In this paper, at interior times, \[p_{s,t}(x,dy)=k_G(s,x;t,y)dy,\qquad h_t=H_G(t,\cdot)\text{ on }E_t=G(t),\] The constructed law corresponds to $\nu_t=\alpha_{G,t}/Z_G$.
\item We state the nonexplosive case of Criens~\cite[Proposition 2.6]{Cri98}. Consider time-homogeneous diffusions on the whole space with covariance $a$ and drifts $b,b+ac$. Assume the coefficients are Borel, $a$ is symmetric positive semidefinite, $a,b,ac,c^\top ac$ are locally bounded, and both martingale problems are well posed (on the path space allowing explosion) and their unique solutions from every initial point are nonexplosive. Denote their laws from the same point by $P,Q$, respectively. If $I=\int_0^\infty(c^\top ac)(X_t)dt$, then the following equivalences hold: \[P\ll Q\ \Longleftrightarrow\ P(I<\infty)=1,\qquad P\perp Q\ \Longleftrightarrow\ P(I=\infty)=1.\]
\end{enumerate}
\end{externalresult}

\begin{externalresult}[Free kernels, thin walls, and square-root boundaries]\label{bm102:prior}
The following results serve only for comparison.
\begin{enumerate}
\item Pascucci--Pesce~\cite[Theorems 4.6, 4.7]{PP102}. Under their Assumptions 4.1 and 4.2, the fundamental solution $\Gamma$ of a deterministic parabolic equation satisfies two-sided Gaussian estimates and the first spatial derivative bound $|\partial_{x_j}\Gamma(t,x;s,y)|\le C(t-s)^{-1/2}g_\kappa(t-s,x-y)$. Their Assumption 4.2 requires spatial H\"older regularity of the bounded lower-order coefficients locally, in addition to that of the covariance globally. Lemma~\ref{fact109:pde:free-kernel} has a direct proof for bounded Borel drift. Here we apply Auxiliary Lemmas~\ref{bm93:local} and \ref{bm68:grad} when passing from the free kernel to the interior killed kernel.
\item Petrosyan--Shi~\cite[Theorems 5.3, 5.6]{PS102}. In their thin complement $E_f=\{x_n=0,\ x_{n-1}\le f(x'',t)\}$, let $f$ be spatially Lipschitz and $1/2$-H\"older in time. At points outside the edge $G_f=\{x_n=0,\ x_{n-1}= f(x'',t)\}$, kernel functions of the heat equation normalized at their reference point admit the representation $\alpha K^++(1-\alpha)K^-$, $0\le\alpha\le1$. Here $K^\pm$ are linearly independent. This representation concerns solutions of the heat equation.
\item Breiman~\cite[Theorem 1 and its proof]{Br102}. For the Brownian exit problem from a square-root boundary, he uses the logarithmic time transformation $Y(u)=e^{-u}B(e^{2u})$ to study power asymptotics of the survival probability. Our Auxiliary Lemma~\ref{bm85:ou} fixes the clock as $\log(v/u)$ and treats $(0,A)$ and $(A,\infty)$ separately.
\end{enumerate}
\end{externalresult}

\end{document}